\documentclass[a4paper, 12pt]{article}

\usepackage[english]{babel}

\usepackage[T1]{fontenc} 
\usepackage{csquotes} 

\usepackage{upgreek} 

\usepackage[backend=biber]{biblatex}
\usepackage{anyfontsize} 
\usepackage[top=2.3cm,bottom=2.3cm,right=2.3cm,left=2.3cm]{geometry}
\usepackage{titling}
\usepackage{setspace} 
\usepackage{float} 

\usepackage{physics} 

\usepackage{amsmath}
\allowdisplaybreaks

\usepackage{mathtools} 
\usepackage{amsthm} 
\usepackage{amssymb} 
\usepackage{mathrsfs} 
\usepackage{bbm} 
\usepackage{array} 
\usepackage{upgreek} 

\usepackage{appendix}

\usepackage[dvipsnames]{xcolor} 

\usepackage[pdfpagelabels,hypertexnames=false,pdfencoding=auto]{hyperref}

\definecolor{mylinkcolor}{named}{magenta}
\definecolor{myurlcolor}{named}{Blue}
\definecolor{mycitecolor}{named}{RoyalBlue}
\hypersetup{
colorlinks=true,citecolor=mycitecolor,linkcolor=mylinkcolor,urlcolor=Blue
}

\renewcommand{\eqref}[1]{%
 \textup{\textcolor{mylinkcolor}{\hyperref[#1]{(\ref*{#1})}}}%
}

\numberwithin{equation}{section}

\newtheorem{dref}{Definition}[section] \newtheorem{lemma}[dref]{Lemma}
\newtheorem{theo}[dref]{Theorem} \newtheorem{prop}[dref]{Proposition}
\newtheorem{remark}[dref]{Remark}

\newcounter{hypo}

\newcommand\rmi{\mathrm{i}}
\newcommand\e{\mathrm{e}}

\def\dbar{\overline{\partial}}

\def\pmtwo#1#2#3#4{\left( \begin{array}{cc}#1&#2\\#3&#4\end{array}\right)}

\usepackage{appendix}
\usepackage{chngcntr}

\makeatletter
 \renewcommand{\@fnsymbol}[1]{%
  \ifcase#1\or
  \,a\or
  \,b\or
  \,c\else
  \@arabic{#1}%
  \fi
 }
\makeatother

\begin{document}

\title{Stationary phase with Cauchy singularity and a non-degenerate
  critical point}


\author{Christian~\textsc{Klein}\thanks{Universit\'e Bourgogne Europe,   CNRS, IMB UMR 5584, F-21000 Dijon, France.\href{mailto:Christian.Klein@u-bourgogne.fr}{Christian.Klein@u-bourgogne.fr}}\;,
Johannes~\textsc{Sj\"ostrand}\thanks{Universit\'e Bourgogne Europe,   
CNRS, IMB UMR 5584, F-21000 Dijon, France.
\href{mailto:johannes.sjostrand@u-bourgogne.fr}{johannes.sjostrand@u-bourgogne.fr}}\;, 
Maher~\textsc{Zerzeri}\thanks{Université Sorbonne Paris Nord, Laboratoire Analyse, Géométrie et Applications, LAGA,
(CNRS, UMR 7539), 99 avenue Jean Baptiste Clément, 93430 Villetaneuse, France. \href{mailto:zerzeri@math.univ-paris13.fr}{zerzeri@math.univ-paris13.fr}}}

\date{\today}

\maketitle

\abstract{
 
We present asymptotic expansions for a class of singular oscillatory integrals arising from the $\bar{\partial}$ problem associated with the Lax pair derived from the Davey-Stewartson II (DS-II) integrable equation, for example. The underlying integrand exhibits a Cauchy singularity coupled with a rapidly oscillating phase governed by a semiclassical parameter $h \in (0, 1)$ in the limit as $h \to 0^+$.

Extending the framework established in \cite{KlSjZe26_01}, this work considers the general case where the Hessian matrix of the phase function has an arbitrary signature. In the localized neighborhood of a non-degenerate stationary point $\omega_k$, corresponding to the regime $|\zeta - \omega_k| = \mathcal{O}(h^{1/2})$, where $\zeta$ is the singular point, we introduce a polarization approach; more precisely, by treating $\widetilde{\omega} := \overline{\omega}$ as an independent variable in $\mathbb{C}^2$, the integration contours are systematically deformed along those associated with the steepest descent method.

}

  

\smallskip\noindent  
\textit{\small This work is partially supported by 
the ANR project ISAAC-ANR-23-CE40-0015-01 and  the EIPHI Graduate School (contract ANR-17-EURE-0002)}

\tableofcontents

\section{Introduction}\label{int}
\setcounter{equation}{0}

We  study  the asymptotic behaviour for small $h$  of the integral:
\begin{equation}\label{int.1}
I(a,\phi,\zeta;h)=-\dfrac{1}{\pi}\iint_{\mathbb{C}}\dfrac{1}{\omega-\zeta} \, 
a(\omega;h) 
\e^{\frac{\rmi}{h}\phi(\omega)}\,\, L(\mathrm{d}\omega)\, ,\quad h\rightarrow 0\, ,
\end{equation}
where $\displaystyle L(\mathrm{d}\omega)=\mathrm{d}\Re(\omega) \wedge\mathrm{d}\Im(\omega)=\dfrac{\mathrm{d}\overline{\omega}\wedge\mathrm{d}\omega}{2\rmi}$ is the Lebesgue measure on the complex plane. Here
$\zeta\in\mathbb{C}$ and $a,\phi$ are real-analytic in
neigh$(\zeta;\mathbb{C})$\footnote{Let $U$ be a topological space. Let $A$ be a subset of $U$. The set neigh$(A;U)$ denotes some neighborhood of $A$ in $U$.}. The function $a$
is assumed to be a symbol, the function $\phi$ to have a finite 
number of stationary points $\omega_{k}$, $k=1,\ldots,N$ with 
non-degenerate Hessian. In \cite{KlSjZe26_01} we treated the case where the Hessian of $\phi$ at a critical is of signature $(+, -)$. Here we extend the study to critical points where the Hessian has any non-degenerate signature $(+, +)$, $(-, -)$, or $(+, -)$, corresponding to a local minimum, a local maximum, or a saddle point.

\subsection{Background and motivation}\label{sec1.1}

Integrals of the form (\ref{int.1}) appear wherever solutions to
d-bar problems are discussed since the solid Cauchy transform
(\ref{int.1}) gives a solution of the d-bar equation,
$$
\dfrac{\partial I}{\partial\overline{\zeta}}(a,\phi,\zeta;h)=
a(\zeta,\overline{\zeta};h) \,
\e^{\frac{\mathrm{i}}{h}\phi(\zeta,\overline{\zeta})}\,.
$$
Such d-bar problems appear in the theory of integrable equations in
2D as the Davey-Stewartson (DS) equation, the Kadomtsev-Petviashvili
equation and the Novikov-Veselov equation, see e.g. \cite{KlSa21_01},  and in
\emph{electrical impedance tomography}  (EIT), see
\cite{BrUh97_01,  MuSi12_01, Na96_01, Uh09_01}, in the theory of 2D
orthogonal polynomials (see for instance \cite{KnMuSi04_01}), and for Normal
Matrix Models in Random Matrix Theory, see e.g.\ \cite{KlMcL17_01}.

\medskip
Introduced by Peter Lax in 1968, the Lax method provides a systematic approach for deriving an integrable nonlinear partial differential equation associated with a given linear ordinary differential equation \cite{La68_01}. More precisely, it constructs a pair of linear operators known as a Lax pair whose mutual consistency condition generates the target nonlinear equation. This operator representation subsequently enables the resolution of the corresponding initial value problem via the inverse scattering transform.

\medskip
Integrals of the
form (\ref{int.1}) are considered for all values of
$\zeta\in\mathbb{C}$ and can be seen consequently as a nonlinear variant of the
Fourier transform.
In general these integrals can only be computed numerically, see
\cite{KlMcLSt20_01, KlMcLSt19_01, KlMcL17_01,KlSt19_01} for spectral
approaches and references.
Except for Schwartz class potentials $a$, numerical  approaches cannot be
applied for all values of $h$ since the integrand in (\ref{int.1}) will be too
oscillatory for small $h$ to be computed numerically. Thus
asymptotic formulae for small $h$ were presented in
\cite{KlSjSt23_02,KlSjSt23_01} for functions $a$ with compact support on
domains with a strictly convex smooth boundary, and in
\cite{KlSjZe26_01} for more general functions $a$, but with a Hessian
with signature $+ -$ at the critical points of $\phi$. This allows for a
hybrid approach, the numerical computation for $h>h_{\min}$ and
the asymptotic expressions \cite{KlSjSt23_02,KlSjSt23_01} for $h<h_{\min}$
with some suitably chosen $h_{\min}$ such that in both domains the
numerical respectively asymptotic expressions are of similar accuracy.
In the present paper we extend the results of
\cite{KlSjZe26_01} to general signature of the Hessian at the critical
points of $\phi$.

The application of d-bar equations we are in particular interested in is the inverse scattering approach to completely integrable equations in 2D as
the Davey-Stewartson II (DS II) equation
\begin{equation}
\begin{split}
\mathrm{i} q_t + (q_{xx}-q_{yy}) + 2\sigma(\Phi + |q|^2)q&=0\\
\Phi_{xx}+\Phi_{yy} +2(|q|^2)_{xx}&=0\,,
\end{split}
    \label{eq:DSII}
\end{equation}
where  indices denote partial derivatives, and $q=q(x,y)$ is a
complex-valued field. Thus equation (\ref{eq:DSII}) is  a two-dimensional nonlinear Schr\"odinger equation; the equation is \emph{defocusing}
for  $\sigma=1$, and \emph{focusing} for $\sigma=-1$. Here $\Phi$ denotes a mean field.

Both the scattering and the inverse scattering problem for the DS
II equation are given by the Dirac system
\begin{equation}\label{dbarphi}
  \begin{cases}
    \overline{\partial}\upphi_{1}=\frac{1}{2}q\mathrm{e}^{\overline{k}\overline{z}-k z}\upphi_{2}\\
    \partial\upphi_{2}=\sigma\frac{1}{2}\overline{q}\mathrm{e}^{k z-\overline{k}\overline{z}}\upphi_{1}\,,\qquad \sigma=\pm1\,,
\end{cases}
\end{equation}
subject to the asymptotic conditions
\begin{equation}
    \lim_{|z|\to +\infty}\upphi_{1}(z)=1\,,\qquad \lim_{|z|\to +\infty}\upphi_{2}(z)=0\,,
    \label{Phisasym}
\end{equation}
where the \emph{spectral parameter} $k\in\mathbb{C}$ is independent of $z=x+\mathrm{i} y$,
$(x,y)\in \mathbb{R}^{2}$, and
where
\begin{equation*}
\partial:=\frac{1}{2}\left(\dfrac{\partial}{\partial x}-\mathrm{i}\dfrac{\partial}{\partial y}\right)\quad\text{and}\quad
\bar{\partial}:=\frac{1}{2}\left(\dfrac{\partial}{\partial
x}+\mathrm{i}\dfrac{\partial}{\partial y}\right)\,.
\end{equation*}
This corresponds to the first part of the Lax pair of the DS II
system (for the second part, see Section \ref{cc}).

The scattering data for DS, the so-called  \emph{reflection
coefficient} $R$ are defined by
\begin{equation}\label{reflc}
    \overline{R} =
    \dfrac{2\sigma}{\pi}\int_{\mathbb{C}}^{}\e^{k
	z-\overline{k}\overline{z}}\,\,\overline{q}(z)\,\upphi_{1}(z;k)\,\,L(\mathrm{d}z)\,,
\end{equation}
which can be seen as a nonlinear Fourier transform of the initial
data for the DS II solution.

\medskip
We assume in this paper that the phase $\phi$ in
(\ref{int.1}) is a Morse function, i.e. has
a finite number $N$ of stationary points $\omega_{k}$ for
$k=1,\ldots,N$ with non-degenerate Hessian. This allows in the
following to concentrate on the case of a single such stationary
point that we can assume without loss of generality at the origin.
After a rotation, the Hessian matrix at this point can be chosen to be
diagonal. Denote the eigenvalues of the Hessian matrix at this point by
$\lambda$ and $\mu$ with a precise order based on the signature of the phase $\phi$, see \eqref{1,5.fid1} and \eqref{2.fid1}. 

\bigskip
In \cite{KlSjZe26_01} we concentrated on the case $\lambda >0$ and
$\mu<0$. In the present paper, we address the general case. For
completeness, we also recall the results of \cite{KlSjZe26_01} here. The
simplest case there and also in the general case is when
$|\zeta|\gg\mathcal{O}\big({h^{1/2}}\big)$, i.e., when the singularity of the
integrand of (\ref{int.1}) is well separated from the stationary
point of $\phi$.   In this case, we proved in \cite{KlSjZe26_01}
a proposition which also holds in the general case, see Proposition \ref{1le5}.

\subsection{Main results of the paper}

Let $V\subset \mathbb{R}^2\simeq \mathbb{C}$ be an open neighborhood of $0$, let $\phi\in C^\infty(V;\mathbb{R})$ satisfy
\begin{equation}\label{1.le1}
 \phi(0)=0,\qquad \phi'(0)=0\,,
\end{equation}
\begin{equation}\label{2.le1}
 \mathrm{det}\Big(\phi''(0)\Big)\not=0\,,
\end{equation}
\begin{equation}\label{2,5.le1}
\phi'(\omega)\not=0 \hbox{ when }  \omega\in V\setminus\{0\}\,.
\end{equation}
We are interested in the asymptotic behaviour of
\begin{equation}\label{3.le1}
 I(a\chi, \phi,\zeta;h)=-\dfrac{1}{\pi}\iint \dfrac{1}{\omega-\zeta}\, a(\omega;h)\chi(\omega)\, \e^{\frac{\rmi}{h}\phi(\omega)}\, L(\mathrm{d}\omega)\,,
\end{equation}
where $a(\omega;h)\in C^\infty(V\times ]0,h_0])$ is a classical symbol of order $h^0$, i.e., such that
\begin{equation}\label{4.le1}
 a(\omega;h)\sim a_0(\omega)+h a_1(\omega)+\ldots\hbox{ in
 }C^\infty(V),\ h\longrightarrow 0\,,
\end{equation}
and $\chi(\omega)\in C_0^\infty(V)$ is a fixed cutoff function, equal
to 1 near $\omega=0$.

\par\noindent
The main contribution to the integral comes from a small neighborhood
of $\{0,\zeta  \}\subset \mathbb{C}_\omega $, where $0$ is the critical
point of the exponent and $\zeta $ is the locus of the pole
singularity of the integrand.

\subsubsection{Direct approach when \texorpdfstring{$\dfrac{|\zeta|}{\sqrt{h}}\gg 1$}{|zeta|/sqrt(h)  1}{}.}\label{le}

\par
In this sub-subsection we study the simple case when
\begin{equation}\label{5.le1}
 \varepsilon     :=\dfrac{|\zeta|}{\sqrt{h}} \gg 1\,.
\end{equation}
In this case it is possible to separate the contributions from $\omega
=0$ and from $\omega =\zeta $ by means of a partition of unity.

\par 
We start with the even easier case when
\begin{equation}\label{6.le1}
 |\zeta|\geq \dfrac{1}{\mathcal{O}(1)}\,.\footnotemark
\end{equation}
\footnotetext{Here we follow the convention that an expression ${\mathcal O}(1)$ in a denominator denotes a bounded positive quantity.}
Let $\chi_0\in C_0^\infty(V)$ have support in a small neighborhood of
$\omega=0$ and be equal to 1 in another such neighborhood of 0. Then $\chi=\chi_0+\chi_1$, where $\chi_1\in C_0^\infty(V)$, $0\not\in \mathrm{supp}(\chi_1)$, $\zeta\not\in\mathrm{supp}(\chi_0)$. Write
\begin{equation}\label{7.le1}
 I(a\chi, \phi,\zeta;h)=I(a\chi_0, \phi,\zeta;h)+I(a\chi_1, \phi,\zeta;h)\,.
\end{equation}
The function $\omega\longmapsto \dfrac{1}{\omega-\zeta}\, a(\omega;h)\chi_0(\omega)$
vanishes for $\omega$ close to $\zeta$ and is therefore a classical
symbol of order $h^0$. The first term in  (\ref{7.le1}) can
be developed by stationary phase. The integral $I(a\chi _1,\phi ;h)$ 
can be viewed as the solution of a
$\overline{\partial }$ equation and developed asymptotically.

\par\medskip\noindent
This simple decomposition still works when \eqref{6.le1} is weakened to $\vert \zeta\vert\geq h^{\frac12-\delta}/\mathcal{O}(1)$ for some fixed $\delta>0$ and we have the following proposition,
see \cite{KlSjZe26_01} for more details.

\begin{prop}\label{1le5}
  Let $V\subset{\mathbb{R}}^2\simeq{\mathbb{C}}$ be an open neighborhood of $0$,
  $\phi \in C^\infty (V;{\mathbb{R}})$. Assume (\ref{1.le1}),
  (\ref{2.le1}), (\ref{2,5.le1}). For $\zeta ={\mathcal O}(1)$, define
  $I(a\chi ,\phi ,\zeta ;h)$ as in (\ref{3.le1}) with the classical
  symbol $a$ as in (\ref{4.le1}) and $\chi \in C_0^\infty (V)$ equal
  to 1 near $0$.

\par
In any open set where $|\zeta |\asymp 1$\footnote{We write $X \asymp Y$ for $X, Y \in \mathbb{R}$ if $X, Y$ have the same sign (or
vanish) and $X = \mathcal{O}(Y )$ and $Y = \mathcal{O}(X)$.}, we have
\begin{equation}\label{5.le2}
I(a\chi,\phi,\zeta;h)=c(\zeta;h)\, \e^{\frac{\rmi}{h}\phi(\zeta)}+
b(\zeta;h)+\mathcal{O}(h^\infty),
\end{equation}
where $c$, $b$ are classical symbols of order $h$,
satisfying
\begin{equation}\label{9.le1}
 b\sim h\big(b_1+h b_2+\ldots \big)\,,
\end{equation}
\begin{equation}\label{1.le2}
 b_1(\zeta)=\dfrac{2}{\zeta} a_0(0)
 \dfrac{\e^{\rmi\frac{\pi}{4}\mathrm{sgn}\phi''(0)}}{|\mathrm{det}\phi''(0)|^{\frac{1}{2}}}\,,
\end{equation}
\begin{equation}\label{2,5.le2}
c\sim h\big(c_1(\omega)+hc_2(\omega)+\ldots\big)\,,
\end{equation}
\begin{equation}\label{3.le2}
 c_1(\omega)=\dfrac{a_0(\omega)\chi_1(\omega)}{\rmi\partial_{\overline{\omega}}\phi(\omega)}\,.
\end{equation}
Here the signature sgn$(\phi''(0))$ is equal to the number of eigenvalues $>0$ minus the number of eigenvalues $<0$.

\par\smallskip
  Assume now (\ref{5.le1}), let the parameter $\lambda $ be
  $\asymp |\zeta |$ and put
  $\widetilde{h}=h/\lambda ^2\asymp\varepsilon ^{-2}$, so that
  $\widetilde{h}\ll 1$. Define the rescaled variable
  $\widetilde{\omega }$ by $\omega =\lambda \widetilde{\omega }$ and
  the rescaled functions $\widetilde{\phi }(\widetilde{\omega })$,
  $\vartheta(\widetilde{\omega };\widetilde{h})$ by
\begin{equation}\label{3.le4}
\widetilde h=\dfrac{h}{\lambda^2}\asymp\dfrac{1}{\varepsilon ^2}\ll 1, \quad
\widetilde\phi(\widetilde\omega)=\dfrac{1}{\lambda^2}\phi(\lambda\widetilde \omega),
\end{equation}
\begin{equation}\label{5.le4}
\widetilde a(\widetilde\omega;\widetilde h)=a(\omega;h)=a(\lambda\widetilde\omega;\lambda^2\widetilde h).
\end{equation}

Put $\zeta =\lambda \widetilde{\zeta }$. Then we have
\begin{equation}\label{6.le4}
 I(a\chi,\phi,\zeta;h)=\mathcal{O}\big(\widetilde h^\infty\big)+\lambda \Big(\widetilde c(\widetilde\zeta;\widetilde h)\, \e^{{\rmi}\tilde\phi(\widetilde\omega)/\widetilde h}+\widetilde b(\widetilde\zeta;\widetilde h)+\mathcal{O}\big(\widetilde h^\infty\big)\Big),
\end{equation}
where
  $\widetilde c(\widetilde\zeta;\widetilde h), \widetilde
  b(\widetilde\zeta;\widetilde h)$ are classical symbols of order
  $\widetilde h$, satisfying
  \begin{equation}\label{7.le4}
\left \{
 \begin{array}{cc}
    \widetilde c(\widetilde\zeta;\widetilde h)\sim
    \widetilde h\big(\widetilde c_1(\widetilde\zeta)+\widetilde h\widetilde c_2(\widetilde\zeta)+\ldots\,\big)\,,\\[7pt]
     \widetilde b(\widetilde\zeta;\widetilde h) \sim
    \widetilde h\big(\widetilde b_1(\widetilde\zeta)+\widetilde h\widetilde b_2(\widetilde\zeta)+\ldots\,\big)\,,
\end{array}
\right.
\end{equation}
 \begin{equation}\label{1.le5}
\widetilde b_1(\widetilde\zeta)=\dfrac{2}{\widetilde\zeta}\,\, \widetilde a_0(0)\,\,
 \dfrac{\e^{\rmi\frac{\pi}{4}\mathrm{sgn}\phi''(0)}}{|\mathrm{det}\phi''(0)|^{{1}/{2}}}\,,
\end{equation}

\begin{equation}\label{2.le5}
 \widetilde c_1(\widetilde\zeta)=\dfrac{\widetilde a_0(\widetilde\zeta)}{\rmi\partial_{\overline{\tilde\zeta}}\tilde\phi(\tilde\zeta)}\, .
\end{equation}
If
  $ \widetilde h\leq \mathcal{O}(1) h^{\widetilde \delta}$, for some
  $\widetilde\delta >0$, then the remainders
  $\mathcal{O}\big(\widetilde h^\infty\big)$ and
  $\lambda\mathcal{O}\big(\widetilde h^\infty\big)$ are
  $\mathcal{O}(h^\infty)$.  (\ref{6.le4}) coincides with (\ref{5.le2})
  in the sense of formal asymptotic expansions and is therefore
  independent of the choice of $\lambda \asymp |\zeta |$.
\end{prop}

\noindent
For the complete proof, the reader is referred to Section 2 of \cite{KlSjZe26_01}.

\subsubsection{The case when the singularity lies very close to a critical point.}

The main part of this work is devoted to the case when 
$$
|\zeta |\le h^{\frac{1}{2}-\delta }, \, \hbox{ for some fixed }
\, \delta \in ]0,1/6[
$$
which corresponds to 
\begin{equation}\label{3.mr2}
\varepsilon \le h^{-\delta }
\end{equation}
for some fixed $\delta \in ]0,1/6[$. We then need to go out
to the complex domain and assume that $a(\xi ,\eta ;h)$ and $\phi (\xi
,\eta )$ extend to
holomorphic functions in a neighborhood of $0$ in ${\mathbb{C}}^2_{\xi
  ,\eta }$ that is independent of $h$. We assume that
$\mathrm{supp}\chi $ is contained in that neighborhood.

\medskip
We will use the method of polarization and start by
  identifying $\mathbb{R}^2_{\xi ,\eta }$ with the antidiagonal in ${\mathbb
    C}^2_{\omega ,\widetilde{\omega }}$ as in (\ref{2.sto3}),
  \begin{equation*}
    \mathrm{adiag\,}(\mathbb{C}_{\omega ,\tilde{\omega }}^2)=
    \{ (\omega ,\widetilde{\omega })\in \mathbb{C}^2_{\omega
      ,\tilde{\omega }};\,\,\, \widetilde{\omega }=\overline{\omega } \}\,.
  \end{equation*}
  Here we put
  \begin{equation*}
  \omega =\xi +\mathrm{i}\eta\,, \hbox{ and also }
  \widetilde{\omega}=\xi -\mathrm{i}\eta\,. 
  \end{equation*} 
Since
$$
\mathrm{d}\xi \wedge \mathrm{d}\eta = \dfrac{\mathrm{d}\widetilde
  {\omega}\wedge \mathrm{d}\omega}{2\mathrm{i}}\,, 
$$
the integral in (\ref{3.le1}) can be written as in (\ref{3.sto3})
\begin{equation*}
I(a\chi ,\phi ,\zeta ;h)=-\dfrac{1}{\pi}\iint_{\mathrm{adiag\,}({\mathbb{C}}^2)}\dfrac{1}{\omega-\zeta} \, a(\omega ,\widetilde{\omega };h)\chi (\omega
,\widetilde{\omega })\, \e^{\frac{\mathrm{i}}{h}\phi (\omega ,\widetilde{\omega })} \, \dfrac{\mathrm{d}\widetilde{\omega }\wedge \mathrm{d}\omega}{2\mathrm{i}}\,, 
\end{equation*}
abusing slightly the notation, letting $a$, $\chi$, $\phi $ denote
``the same'' functions on $\mathrm{adiag\,}(\mathbb{C}^2)$ using
(\ref{2,5.sto3}) and the inverse relations (\ref{4.sto3})
\begin{equation*}
\xi =\dfrac{\omega +\widetilde{\omega}}{2}\,,\quad \eta =\dfrac{\omega
  -\widetilde{\omega }}{2\mathrm{i}}\,.
\end{equation*}

\par
The idea is then to deform the contour
$\mathrm{adiag}({\mathbb{C}}^2_{\omega ,\tilde{\omega }})$ to a new contour in
${\mathbb{C}}^2_{\omega ,\tilde{\omega }}$ which is a Cartesian product
$\gamma _1\times \gamma _2$, where $\gamma _1\subset {\mathbb{C}}_\omega $ and
$\gamma _2\subset {\mathbb{C}}_{\tilde{\omega }}$ are curves. Stokes' formula
will then produce several terms to be analyzed, in particular the
integral along $\gamma _1\times \gamma _2$ which reduces to 1D
integrals (see (\ref{1.sto4})):
\begin{equation}\label{fub}
\iint_{\gamma _1\times \gamma _2}(...) \, \mathrm{d}\widetilde{\omega} \wedge
\mathrm{d}\omega =\pm\int_{\gamma _1}\left(\int_{\gamma _2}(...) \,
\mathrm{d}\widetilde{\omega } \right) \mathrm{d}\omega\,,
\end{equation}
where the sign $\pm$ depends on the signature of the phase function $\phi$.

\medskip
We introduce a suitable smooth family of contours $\Gamma_\theta$, $\theta \in [0,1]$ of real dimension $2$ in $\mathbb{C}^2_{\xi, \eta}$ or, equivalently, in $\mathbb{C}^2_{\omega, \tilde{\omega}}$, chosen according to the signature of the phase $\phi$.

In the $\mathbb{C}_{\omega,\widetilde{\omega}}$ representation, it is given by (\ref{pm0++}), (\ref{pm0--}), and (\ref{pm0+-}), according to each of the three cases.
The suitable parametrization of $\Gamma_\theta$, $\theta \in [0,1]$ 
is given by $K_\theta$, $\theta\in [0,1]$, see (\ref{1.mod1})--(\ref{2+.mod1}). 

\medskip
As in \cite[Section 3, (3.27)]{KlSjZe26_01} (see also (\ref{5.mod1})) and the subsequent identities we
establish a Stokes' formula for the transformation of (\ref{2.mod1})
and get as in (\ref{6.mod1})---(\ref{9.mod1}):

\begin{equation*}
 \begin{split}
  I(0)=&I(\theta )+\int_0^\theta \mathrm{d}\widetilde{\theta }
\,\,  \dfrac{1}{\pi }\iint_{\Gamma (\widetilde{\theta })}\nu (\widetilde \theta
  ;\omega ,\widetilde{\omega })\rfloor \mathrm{d}_{\omega ,\widetilde{\omega }}
  \left(\dfrac{1}
{\omega-\zeta}\, a(\omega,\widetilde
\omega;h)\,\chi(\omega,\widetilde\omega)\,
\e^{\frac{\mathrm{i}}{h}\phi(\omega,\widetilde \omega)}
\dfrac{\mathrm{d}\widetilde \omega\wedge
  \mathrm{d}\omega}{2\mathrm{i}}\right)\\
=:&\mathrm{I}(\zeta ,\theta )+\mathrm{II}(\zeta ,\theta )+\mathrm{III}(\zeta ,\theta )\,,
\end{split}
\end{equation*}

where
\begin{equation*}
\mathrm{I}(\zeta,\theta):=I(\theta)= -\dfrac{1}{\pi}
\iint_{\Gamma (\theta)}
\dfrac{1}{\omega-\zeta} \, a(\omega,\widetilde
w;h)\,\chi(\omega,\widetilde\omega)\,
\e^{\frac{\mathrm{i}}{h}\phi(\omega,\widetilde \omega)
}\, \dfrac{\mathrm{d}\widetilde\omega\wedge \mathrm{d}\omega}{2\mathrm{i}}\,,
\end{equation*}
\begin{equation*}
\begin{split}
  \mathrm{II}(\zeta ,\theta )=
  \int_0^\theta \mathrm{d}\widetilde{\theta }\int_{\Gamma (\widetilde{\theta })}
  \delta _{\zeta }(\omega )a(\omega ,\widetilde{\omega };h)\chi
  (\omega ,\widetilde{\omega })\e^{\frac{\rmi}{h}\phi (\omega,
    \widetilde{\omega })}\nu (\widetilde{\theta },\omega
  ,\widetilde{\omega }) \rfloor \dfrac{\mathrm{d}\overline{\omega }\wedge
    \mathrm{d}\widetilde{\omega }\wedge \mathrm{d}\omega }{2\rmi}
\end{split}
\end{equation*}
and
\begin{equation*}
\begin{split}
  \mathrm{III}(\zeta ,\theta )=
  \int_0^\theta \hskip-3pt\mathrm{d}\widetilde{\theta}\hskip-3pt\int_{\Gamma (\widetilde{\theta })}
  \dfrac{1}{\omega -\zeta }a(\omega ,\widetilde{\omega };h)\e^{\frac{\rmi}{h}\phi (\omega,
    \widetilde{\omega })} \nu (\widetilde{\theta },\omega
  ,\widetilde{\omega }) \rfloor \mathrm{d}_{\omega ,\widetilde{\omega }}
    \Big(\chi (\omega ,\widetilde{\omega })
    \dfrac{\mathrm{d}\widetilde{\omega }\wedge \mathrm{d}\omega }{2\rmi}\Big)\,,
\end{split}
\end{equation*}

\noindent
where $\widetilde{\nu }$ is a deformation vector field  adapted to the signature of the phase $\phi$
as explained in (\ref{3.mod1})--(\ref{4,5.mod1}).  Here $\nu\rfloor \Omega$ denotes the contraction of the differential form $\Omega$ by the vector field $\nu$.

In the applications we will be able to pass to
the limit $\theta =1$, see (\ref{nyII.1}).

\par\medskip
We now assume that $\phi$ is holomorphic in
$\mathrm{neigh}((0,0);\mathbb{C}^2)$ (either in $\mathbb{C}^2_{\xi ,\eta
}$ or in $\mathbb{C}^2_{\omega ,\tilde{\omega }}$, depending on
which coordinates we use). Assume (\ref{1.le1})
\begin{equation*}
\phi (0,0)=0,\ \ \nabla \phi (0,0)=0\,.
\end{equation*}
Let $\phi_2(\xi ,\eta )$ be the 2nd order Taylor polynomial of $\phi
$ at $(0,0)$, then as in (\ref{0.fid1})
\begin{equation*}
\phi (\xi,\eta )=\phi_2(\xi ,\eta )+{\mathcal  O}(|(\xi ,\eta )|^3)\,.
\end{equation*}
We use the same notations for functions in the variables $\omega
,\widetilde{\omega }$,
\begin{equation*}
  \phi (\omega ,\widetilde{\omega } )=\phi_2(\omega ,\widetilde{\omega
  })+{\mathcal  O}(|(\omega ,\widetilde{\omega })|^3)\,.
\end{equation*}
Assume that $\phi_2$ is real-valued on $\mathbb{R}^2_{\xi ,\eta }$,
hence as in (\ref{1.fid1})
\begin{equation*}
\phi_2(\xi ,\eta )=\dfrac{\lambda }{2}\xi ^2+\dfrac{\mu }{2}\eta
^2,\ \ \lambda ,\mu  \in \mathbb{R}\,.
\end{equation*}
Assume (\ref{1,5.fid1})-(\ref{2.fid1}):
\begin{equation*}
\begin{matrix}
&\hbox{Case}++:\,\, \lambda , \, \mu >0,  \, &\hbox{ i.e. }\
   \mathrm{sgn}\, \phi_2=2
\\[3pt]
&\hbox{Case}--:\,\, \lambda ,\, \mu <0, \,\, &\hbox{i.e. }\ 
  \mathrm{sgn}\, \phi_2=-2\\[3pt]
&\hbox{Case}+-:\,\, \lambda >0, \,  \mu <0,  \, &\hbox{ i.e. }\
  \mathrm{sgn}\, \phi_2=0
\end{matrix}\, .
\end{equation*}
Here $\mathrm{sgn}\, \phi_2$ is the signature of the quadratic form $\phi_2$.
We shall further assume that
\begin{equation*}
\lambda >\mu \hbox{ in case}++\quad \mathrm{and}\quad -\lambda >-\mu \hbox{ in case}--\,.
\end{equation*}
We assume also (\ref{5.ft7}):
\begin{equation*}
a(\omega ,\widetilde{\omega })={\mathcal  O}(1)\hbox{ is holomorphic in }\mathrm{neigh}\big((0,0);\mathbb{C}^2\big)\,.
\end{equation*}
We allow $a$ to depend on $h$ and then assume that $a(\omega
,\widetilde{\omega };h)$ is a classical symbol of order
$h^0$, holomorphic in $(\omega ,\widetilde{\omega})$, in the sense that 
\begin{equation}\label{1.mr4}
a(\omega ,\widetilde{\omega }; h) \sim \sum_{j=0}^{+\infty} a_j(\omega ,\widetilde{\omega }) h^j \hbox{ in }  \, C^\infty\Big(\mathrm{neigh}\big((0,0);\mathbb{C}^2\big); \mathbb{C}\Big)\,,
\end{equation}
where $a, a_j$ are holomorphic in the same $\mathrm{neigh}\big((0,0);\mathbb{C}^2\big)$.
We will call such a symbol a  \textit{holomorphic classical symbol.}

\medskip
Henceforth, we adopt the framework of classical holomorphic symbols, an intermediate setting between classical and analytic symbols. This choice is adequate here because our main goal is to analyze the asymptotic behavior of the integral \eqref{int.1} via complex contour deformation, which tolerates error terms of order $\mathcal{O}(h^\infty)$.
We will not use the more elaborate notion of analytic symbols.
For comprehensive details on classical and analytic symbol spaces, see \cite{DiSj99_01, Sj82_01} (see also \cite{Bo76_01, BoKr67_01, Sj80_01, Sj80_02}).

\par\medskip
We assume that $\chi $ is supported in the neighborhood in
(\ref{5.ft7}) and that (\ref{6.ft7}) holds,
\begin{equation*}
\chi =1\hbox{ in }\mathrm{neigh}\big((0,0);\mathbb{C}^2_{\omega
  ,\tilde{\omega }}\big)\,.
\end{equation*}
Assume (\ref{3.mr2}):
$$
|\zeta |\le h^{\frac{1}{2}-\delta }\hbox{ for some fixed }\delta \in ]0,1/6[\,.
$$
Let $\theta_0\in \mathbb{R}$ such that $\displaystyle -\dfrac{\lambda\mu}{\lambda-\mu}\mathrm{Im}(\e^{2 \rmi \theta_0})<0$.
Assume that 
\begin{equation}\label{1.mr5}
\begin{split}
&\zeta \ne 0\hbox{ and that }
\zeta \, \hbox{ is not in some fixed  conic}\\ &\hbox{neighborhood of }
\e^{\mathrm{i}\theta_0}\left( {\mathbb R}\setminus \{ 0 \}
\right)\hbox{ in }{\mathbb{C}}\setminus \{0 \}\,.
\end{split}
\end{equation}

\begin{prop}\label{1mr6}
Under the above assumptions the integrals $\mathrm{I}(\zeta ,1)$, $\mathrm{II}(\zeta
,1)$, $\mathrm{III}(\zeta ,1)$ are well defined and respectively equal to 
$\underset{\theta \to 1}{\lim}\, \mathrm{I}(\zeta , \theta )$, $\underset{\theta \to 1}{\lim} \, \mathrm{II}(\zeta , \theta )$, $\underset{\theta \to 1}{\lim} \, \mathrm{III}(\zeta , \theta )$, so by (\ref{6.mod1}),
$$
I(a\chi ,\phi ,\zeta ;h)=\mathrm{I}(\zeta ,1)+\mathrm{II}(\zeta
,1)+\mathrm{III}(\zeta ,1)\,.
$$
\end{prop}

\noindent
To analyze the asymptotic behavior of $I(a\chi, \phi, \zeta; h)$, we will study $\mathrm{I}(\zeta, 1)$, $\mathrm{II}(\zeta, 1)$
and $\mathrm{III}(\zeta, 1)$.

\par\bigskip\noindent
\textbf{\large 1.} {\bf The term $\mathrm{ I } (\zeta ,1)$} is studied in Section \ref{ft}. Since
$\Gamma_1$ is a Cartesian product, we can apply Fubini and study the $\widetilde \omega$-integral
in \eqref{fub} with stationary phase. This
leads to (\ref{1.ft9})
\begin{equation*}
\mathrm{I}(\zeta ,1)=\dfrac{-\iota}{2\pi \mathrm{i}}\int_{\e^{\mathrm{i}\theta_0}\mathbb{R}}
\dfrac{1}{\zeta -\omega }h^{\frac{1}{2}}b(\omega ;h)\, \e^{\frac{\mathrm{i}}{h}\psi (\omega)} \, \mathrm{d}\omega\,,
\end{equation*}
where $\iota =\iota(\mathrm{sgn}(\phi_2))$ is $=1$ in Case $+ +$ and $=-1$ in Cases $- -$ and $+ -$ and
up to an exponentially small term $b$ is a holomorphic classical symbol
truncated to a neighborhood of $\omega =0$ and $\psi (\omega )$ is
holomorphic near $0$ with Taylor expansion
$$
\psi (\omega )=\psi _2(\omega )+{\mathcal O}(\omega ^3)\,,\quad \psi _2(\omega
)=\uppsi_{\mathrm{coeff}}\, \dfrac{\omega^2}{2}\,,
$$
where $\uppsi_{\mathrm{coeff}}$ is given by (\ref{4,5.ft10}):
\begin{equation*}
\uppsi_{\mathrm{coeff}}=-\dfrac{\lambda \mu }{\lambda -\mu }\,.
\end{equation*}

\noindent
In and around (\ref{1.ft12})--(\ref{5'.ft13}) we discuss entire
special functions related to  Dawson's integral. In the result below, these
functions are used only in regions where they are not exponentially
large. Our main result for the term $\mathrm{I}(\zeta ,1)$ is given in
Proposition \ref{1ft15}:

\medskip\noindent
{\it Assume that $|\zeta |\le h^{\frac{1}{2}-\delta }$ and that
(\ref{1.mr5}) holds. Define $\widehat\zeta$ and $\zeta ^\dagger$ with $|\widehat\zeta|, \, |\zeta ^\dagger|\le {\mathcal O}(h^{-\delta })$, by $\widehat{\zeta}:=h^{-1/2}\zeta =:(\mathrm{i}/\uppsi_{\mathrm{coeff}})^{1/2}\zeta
^\dagger$. Then there exists an asymptotic series
$c(\widehat{\omega };h)\sim c_0(\widehat{\omega
})+h c_1(\widehat{\omega })+...$, where $c_j(\widehat{\omega })$ is a
polynomial of degree $\le 3j$ (independent of $\zeta $) such that
(\ref{3.ft15}) holds,
\begin{equation*}
  \begin{split}
\mathrm{I}(\zeta ,1)  
&=-\iota \, h^{\frac{1}{2}}c(\uppsi_{\mathrm{coeff}}^{-1}D_{\widehat{\zeta
  }};h)\left(G_{\mathrm{i}\psi_2}(\widehat{\zeta}) \right)
+{\mathcal O}(h^\infty )\\
&=-\iota \, h^{1/2}c((\mathrm{i}/\uppsi_{\mathrm{coeff}})^{1/2}\partial _{\zeta^\dagger} ;h)\big(G^{l/r}_{-\frac{\omega^2}{2}}
(\zeta^\dagger )\big)+{\mathcal O}(h^\infty )\,.
  \end{split}
\end{equation*}
The functions $G_\rho =G_\rho ^{l/r}$ are defined by the line integrals in
(\ref{8.ft10}), (\ref{2.ft12}) and we take $G_{..}=G_{..}^l$ when $\mathrm{Im}
(\e^{-\mathrm{i}\theta_0}\widehat{\zeta })>0$ and
$G_{..}=G_{..}^r$ when $\mathrm{Im}
(\e^{-\mathrm{i}\theta_0}\widehat{\zeta })<0$.}

\par\medskip
Assume that $|\zeta |\le h^{\frac{1}{2}-\delta }$. Then, cf. \eqref{9.ft7}, \eqref{1,5.ft7}, the leading term of  $\mathrm{I}(\zeta ,1)$ is given by:
\begin{equation*}
-\iota \, h^{\frac{1}{2}}\,\dfrac{2\sqrt{2\pi} \,  \e^{\mathrm{i}\frac{\pi}{4}} a(0,0)}{\sqrt{\vert \lambda-\mu\vert}}\,  \, G_{-\frac{\omega^2}{2}} \Big(h^{-\frac{1}{2}}\big(\dfrac{\uppsi_{\mathrm{coeff}}}{\mathrm{i}}\big)^{\frac{1}{2}}\zeta\Big) \,, 
\end{equation*}
where 
\begin{equation*}
 G_{-\frac{\omega^2}{2}}(\zeta)=\begin{cases}
  G_{-\frac{\omega^2}{2}}^l(\zeta) \quad \mathrm{ when } \quad \mathrm{Im}
(\e^{-\mathrm{i}\theta_0}\zeta)>0\\
G_{-\frac{\omega^2}{2}}^r(\zeta) \quad \mathrm{ when } \quad \mathrm{Im}
(\e^{-\mathrm{i}\theta_0}{\zeta})<0
 \end{cases} \,.  
\end{equation*}

\par\bigskip\noindent
\textbf{\large 2.} {\bf We next discuss $\mathrm{II}(\zeta ,1)$.}
Proposition \ref{nyInte1} gives a representation of $\mathrm{II}(\zeta ,1)$:

\medskip\noindent
{\it Let $\zeta\in \mathbb{C}\setminus \e^{\mathrm{i}\theta_0}\mathbb{R}$. Then
 $\widetilde{\zeta}(t):=\widetilde{\zeta}(\zeta ,
t)$, given by (\ref{ny3.nonq1}), tends to $\infty $ 
 when $t\to +\infty $
and $\mathrm{II}(\zeta ,1)$ is well defined and as in (\ref{nyII.8}) it
is equal to
$$
\dfrac{1}{2\rmi} \int_1^{+\infty}b(t,\zeta;h)\e^{\frac{1}{h}\varphi (\zeta
    ,t)} \, {\ensuremath{\mathrm{d}t}}\,, 
$$
where
$$
  b(t,\zeta;h):=b(t,f,g;h)=a(t,f,g;h)\,\chi(t,f,g)\,
    \dfrac{J(t,f,g)}{t^2}\,,
$$
$$
\varphi (\zeta ,t)=\mathrm{i}\phi (\zeta ,\widetilde{\zeta }(\zeta ,t))\,,
$$
and
$\dfrac{J(t,f,g)}{t^2}$ satisfy \eqref{nyII.9}, \eqref{nyII.0} and \eqref{nyII.5} respectively. Here $\chi \in C_0^\infty (\mathbb{C}^2)$ is equal to 1 near $(0,0)$ and with support contained in the domains of
  definition of $\varphi$ and $a$.
We also have as in \eqref{ny3.add1}
\begin{equation*}
|\partial_t\varphi(\zeta ,t)|\asymp |\zeta |^2t,\hbox{ when }t\in
[T_0,+\infty [ \hbox{ and } (\zeta ,\widetilde{\zeta }(\zeta ,t))\in
\mathrm{supp}(\chi )\,,
\end{equation*}
when $T_0>0$ is large enough, allowing us to define as in (\ref{ny2.add2}),
\begin{equation*}
 c^{(N)}=\sum_{k=0}^{N}\Big(-\dfrac{h}{|\zeta|^2\partial_t\varphi_2}\partial_t\Big)^{k} \dfrac{h}{|\zeta|^2\partial_t\varphi_2} b =: \sum_{k=0}^{N} c_k,\quad t\geq T_0\,.
\end{equation*}
Here $\varphi_2(\zeta,t):=\mathrm{i} \phi_2(\zeta,\widetilde{\zeta}(\zeta,t))$, see \eqref{nyII.6}.
}

\medskip\noindent
Recalling that $\varepsilon \le h^{-\delta }$ we split this region into
two and start with the case of {\bf intermediate values of $\varepsilon $}
(cf.\ (\ref{ny1add4})), i.e.
\begin{equation*}
h^\delta \le \varepsilon \,    \le h^{-\delta }\,.
\end{equation*}
In this case we have Proposition \ref{ny1add4}:

\noindent
{\it
  Assume that $\chi $ in (\ref{6.ft7}) has sufficiently small support.
For $T\ge T_0$, $T\gg \dfrac{\sqrt{h}}{|\zeta|}=\varepsilon^{-1}$, we have for every $b\in
|\zeta |\mathbb{S}^0([0,+\infty [)$ and $N\in \mathbb{N}$:
 \begin{equation*}
   \int_T^{+\infty} b(t) \e^{\frac{|\zeta|^2}{h}\varphi (\sigma ,t)}\,
   {\ensuremath{\mathrm{d}t}}=-\e^{\frac{|\zeta|^2}{h}\varphi (\sigma ,T)} \left(
     c^{(N)}(T)+\mathcal{O}(1)\left(\dfrac{h}{(T|\zeta|)^2}\right)^{N+1}\dfrac{h}{T|\zeta
       |}\right)\,.
 \end{equation*}
 Here $c^{(N)}$ is defined as in (\ref{ny2.add2}), but with $\varphi_2$
 replaced by $\varphi$,  (\ref{ny4.add3}) remains valid. Here $\mathbb{S}^0([0,+\infty [)$ is a symbol space given by \eqref{4.add2}, see definition \ref{1add1}. 
}

\noindent
The integral $\displaystyle\int_1^T b(t) 
\e^{\frac{|\zeta|^2}{h}\varphi (\sigma ,t)}\, 
{\ensuremath{\mathrm{d}t}}$ can be computed with standard numerical 
techniques for the values of $\varepsilon$ and $T$ considered here.

\medskip\noindent
We next turn to the {\bf the small $\varepsilon$ limit:}
$$
\varepsilon \le h^\delta\,.
$$
We can perform asymptotic expansions in $\varepsilon$  and get as in
(\ref{ny1.gt8}), (\ref{ny2.gt8}), with $M\geq 2L$,
\begin{multline*}
  \dfrac{1}{h^{\frac{1}{2}}\varepsilon}\int_1^{+\infty} b(\zeta ,t;h)\, \e^{\frac{1}{h}\varphi (\zeta
    ,t)}\,{\ensuremath{\mathrm{d}t}}\\ ={\mathcal
    O}(\dfrac1\varepsilon )\left(h^{\frac{N}{2}-1}+\varepsilon ^{2L}\right)+
  \mathrm{an}(\varepsilon ) + \hbox{a linear
    combination of terms}\\
  \sum_{j=0}^{K} h^{\frac{j}{2}+\frac{\widetilde
      K}{2}-n}\varepsilon ^{2\nu}\left(\sum_{\mu =0}^{ j+\widetilde
      K} \varepsilon ^{j+\widetilde K-\mu} \dfrac{\widetilde
      d_\mu}{\varepsilon }+ \sum_{\mu=-M-1}^{ -1}
    \varepsilon ^{j+\widetilde K} \widetilde d_\mu
    \varepsilon ^{-\mu-1}\ln(\dfrac1\varepsilon )\right)
\end{multline*}
with as in \eqref{ny2.gt8},
\begin{equation*}
 K,\widetilde K, N, \nu\in \mathbb{N},\ \nu<L, \ \dfrac{\widetilde K}{2}-\left[\dfrac{\widetilde K}{3}\right]<\frac{N}{2}-1,\ n\leq \left[\dfrac{\widetilde K}{3}\right]\,.
\end{equation*}
Here $\widetilde d_\mu$ also depends on $j,\widetilde K,\nu$ and
$\sigma $. We also have (\ref{3.gt8}),
\begin{align*}
  \dfrac{1}{h^{\frac{1}{2}}\varepsilon}&\int_0^{+\infty}  b(\zeta ,t;h)\,\e^{\frac{1}{h}\varphi (\zeta
    ,t)}\,{\ensuremath{\mathrm{d}t}} ={\mathcal
    O}(\dfrac1\varepsilon )\left(h^{\frac{N}{2}-1}+\varepsilon ^{2L}\right)
  +\mathrm{an}(\varepsilon ) + \hbox{a linear
    } \nonumber\\
  &\hbox{ combination of terms } \varepsilon ^{2\nu} h^{\dfrac{\widetilde K}{2}-n} \sum_{j=0}^K
  h^{\frac{j}{2}}\left(p_j(\varepsilon )\dfrac{1}{\varepsilon }+\varepsilon ^{j+\widetilde
      K}q_j(\varepsilon )\ln(\dfrac1\varepsilon )\right),
\end{align*}
where $p_j$, $q_j$ are polynomials in $\varepsilon $
still with \eqref{ny2.gt8} valid. 
Here $\mathrm{an}(\varepsilon)$ is at most $\mathcal{O}(1)$ 
with respect to the two parameters $h$ and $\varepsilon$, and analytic in $\varepsilon$. 

\medskip\noindent
To leading order $\mathrm{II}(\zeta ,1)$  is given by
(\ref{ny9.lt1}):


\begin{equation*}
\begin{split}
\mathrm{II}(\zeta,1)=& \dfrac{1}{2\rmi}  \int_1^{+\infty}  b(\zeta ,t;h) \, \e^{\frac{1}{h}\varphi (\zeta ,t)} \, \mathrm{d}t\\[5pt]
=  {\mathcal O}(h^{\frac{1}{2}}\varepsilon)+&{\mathcal O}(h)+{\mathcal O}(\varepsilon^2)\\ 
& +h^{\frac{1}{2}}
 \dfrac{\sqrt{2\pi } \, }{\sqrt{\vert\lambda -\mu\vert}} \, a(0,0) \,\mathrm{sign}\big(\mathrm{Im}(\sigma \e^{-\rmi \theta_0})\big)\times
 \begin{cases}
-\e^{\rmi \pi/4}   &\, \hbox{ in Case } + +\\[10pt]
\e^{-\rmi \pi/4}  &\, \hbox{ in Case } - -\\[10pt]
\e^{\rmi \pi/4}    &\, \hbox{ in Case } + -\\
 \end{cases}\,.
\end{split}
\end{equation*}
The remainder ${\mathcal O}(h^{\frac{1}{2}}\varepsilon)+{\mathcal O}(h)+{\mathcal O}(\varepsilon^2)$ depends on the specific case.

\par\medskip\noindent
\textbf{\large 3.} {\bf As for $\mathrm{III}(\zeta ,1)$,} we show  in Section
\ref{tt} that
$\mathrm{III}(\zeta ,1)={\mathcal O}(h^\infty ).$

\par\medskip
We can now sum up our results for the integral $I(a\chi,\phi;h)$ in \eqref{3.le1}. For $\vert \zeta\vert\in [h^{\frac12-\delta},\frac{1}{\mathcal{O}(1)}]$ for some fixed $\delta>0$ we have Proposition \ref{1le5}. For $\vert\zeta\vert\in ]0,h^{\frac12+\delta}]$ we have

\begin{theo}\label{main1}
 Let $V\subset{\mathbb{R}}^2\simeq{\mathbb{C}}$ be an open neighborhood of $0$,
  $\phi \in C^\infty (V;{\mathbb{R}})$. Assume (\ref{1.le1}),
  (\ref{2.le1}), (\ref{2,5.le1}), \eqref{1,5.fid1} and \eqref{2.fid1}. For $|\zeta|\in ]0,h^{\frac{1}{2}+\delta}[$ with $\delta\in ]0,\frac{1}{6}[$ satisfying \eqref{1.mr5}, define
  $I(a\chi ,\phi ,\zeta ;h)$ as in \eqref{3.le1} with $a$ a holomorphic classical symbol, and $\chi \in C_0^\infty (V)$ equal
  to 1 near $0$. Then, the leading term $\big($modulo $\mathcal{O}(h^{\frac{1}{2}+\delta})\big)$ of $ I(a\chi, \phi,\zeta;h)$ is given by: 

 \begin{equation*}
 \begin{split}
&I(a\chi,\phi,\zeta;h)=\mathcal{O}(h^{\frac{1}{2}+\delta})\\[10pt]
+h^{\frac{1}{2}}\,
 &\dfrac{2\sqrt{2\pi}\, a(0,0)}{\sqrt{\vert\lambda -\mu\vert}}\times
 \begin{cases}
 -\e^{\mathrm{i} \frac{\pi}{4}} \Big(G_{{-\frac{\omega^2}{2}}}^l\big(h^{-\frac{1}{2}}\big(\frac{\uppsi_{\mathrm{coeff}}}{\mathrm{i}}\big)^{\frac{1}{2}}\zeta\big)+\frac{1}{2}\Big) \, &\mathrm{if} \, \mathrm{Im}\big(\zeta\e^{-\mathrm{i}\theta_0}\big)>0
  \quad \hbox{ in Case } + +\\[10pt]
-\e^{\mathrm{i} \frac{\pi}{4}} \Big(G_{-\frac{\omega^2}{2}}^r\big(h^{-\frac{1}{2}}\big(\frac{\uppsi_{\mathrm{coeff}}}{\mathrm{i}}\big)^{\frac{1}{2}}\zeta\big)-\frac{1}{2}\Big) \, &\mathrm{if}  
\, \mathrm{Im}\big(\zeta\e^{-\mathrm{i}\theta_0}\big)<0 \quad \hbox{ in Case } + +\\[10pt]
\e^{\mathrm{i} \frac{\pi}{4}} \Big(G_{-\frac{\omega^2}{2}}^l\big(h^{-\frac{1}{2}}\big(\frac{\uppsi_{\mathrm{coeff}}}{\mathrm{i}}\big)^{\frac{1}{2}}\zeta\big)+\frac12\Big)\, &\mathrm{if} \, \mathrm{Im}\big(\zeta\e^{-\mathrm{i}\theta_0}\big)>0
  \quad \hbox{ in Case } + -\\[10pt]
\e^{\mathrm{i} \frac{\pi}{4}} \Big(G_{-\frac{\omega^2}{2}}^r\big(h^{-\frac{1}{2}}\big(\frac{\uppsi_{\mathrm{coeff}}}{\mathrm{i}}\big)^{\frac{1}{2}}\zeta\big)-\frac{1}{2}\Big)\, &\mathrm{if} \, \mathrm{Im}\big(\zeta\e^{-\mathrm{i}\theta_0}\big)<0
  \quad \hbox{ in Case } + -\\[10pt]
 \e^{-\mathrm{i} \frac{\pi}{4}} \Big(G_{-\frac{\omega^2}{2}}^l\big(h^{-\frac{1}{2}}\big(\frac{\uppsi_{\mathrm{coeff}}}{\mathrm{i}}\big)^{\frac{1}{2}}\zeta\big)+\frac{1}{2}\Big)\, &\mathrm{if} \, \mathrm{Im}\big(\zeta\e^{-\mathrm{i}\theta_0}\big)>0
  \quad \hbox{ in Case } - -\\[10pt]
\e^{-\mathrm{i} \frac{\pi}{4}} \Big(G_{-\frac{\omega^2}{2}}^r\big(h^{-\frac{1}{2}}\big(\frac{\uppsi_{\mathrm{coeff}}}{\mathrm{i}}\big)^{\frac{1}{2}}\zeta\big)-\frac{1}{2}\Big)\, &\mathrm{if} \, \mathrm{Im}\big(\zeta\e^{-\mathrm{i}\theta_0}\big)<0
  \quad \hbox{ in Case } - - \\
 \end{cases}\,.
  \end{split}
\end{equation*}

where $\uppsi_{\mathrm{coeff}}$ is given by \eqref{4,5.ft10}.
\end{theo}

\bigskip
In the intermediate regime, that is, when $h^{\frac{1}{2}+\delta}\leq |\zeta|\leq h^{\frac{1}{2}-\delta}$, recalling Propositions \ref{1ft15} and \ref{ny1add4}, and the estimate \eqref{8.tt2}, the asymptotic behavior of the integral \eqref{int.1}, we obtain the following result:

\begin{theo}\label{main2}
Let $V\subset{\mathbb{R}}^2\simeq{\mathbb{C}}$ be an open neighborhood of $0$,
  $\phi \in C^\infty (V;{\mathbb{R}})$. Assume (\ref{1.le1}),
  (\ref{2.le1}), (\ref{2,5.le1}), \eqref{1,5.fid1} and \eqref{2.fid1}. For $|\zeta|\in ]h^{\frac{1}{2}+\delta},h^{\frac{1}{2}-\delta}[$ with $0<\delta<\frac{1}{6}$ satisfying \eqref{1.mr5}, define
  $I(a\chi ,\phi ,\zeta ;h)$ as in \eqref{3.le1} with $a$ a holomorphic classical symbol, and $\chi $ having sufficiently small support.
For $T\gg \frac{\sqrt{h}}{|\zeta|}$, we have modulo $\mathcal{O}(h^\infty)$, for every $N\in \mathbb{N}$:
 \begin{equation*}
 \begin{aligned}
  I(a\chi ,\phi ,\zeta ;h)=&-\iota  h^{1/2}c((\rmi/\uppsi_{\mathrm{coeff}})^{1/2}\partial _{\zeta^\dagger} ;h)(G^{l/r}_{-\omega^2/2}(\zeta^\dagger ))+\frac{1}{2\rmi}\int_1^T b(t) 
 \e^{\frac{|\zeta|^2}{h}\varphi (\frac{\zeta}{|\zeta|} ,t)}\, 
 \mathrm{d}t\\[5pt]
 &-\e^{\frac{|\zeta|^2}{h}\varphi (\frac{\zeta}{|\zeta|} ,T)} \left(c^{(N)}(T)+\mathcal{O}(1)\left(\dfrac{h}{(T|\zeta|)^2}\right)^{N+1}\dfrac{h}{T|\zeta|}\right) \,,
 \end{aligned}
  \end{equation*}
  where ${\zeta}^\dagger:={h}^{-\frac12}(\rmi/\uppsi_{\mathrm{coeff}})^{-1/2}\zeta$ with $\uppsi_{\mathrm{coeff}}$ is given by \eqref{4,5.ft10}.
The functions $G_\rho =G_\rho ^{l/r}$ are defined by line integrals in
(\ref{8.ft10}), (\ref{2.ft12}) and we take $G_{..}=G_{..}^l$ when $\Im
(\e^{-\rmi\theta_0}{\zeta })>0$ and
$G_{..}=G_{..}^r$ when $\Im(\e^{-\rmi\theta_0}{\zeta })<0$.
Here $c^{(N)}$ is defined as in (\ref{ny2.add2}), but with $\varphi_2$
  replaced by $\varphi$,  (\ref{ny4.add3}) remains valid, and the symbol $b(t):=b(t,\zeta;h)\in |\zeta|\mathbb{S}^0([0,+\infty [)$ is given by \eqref{nyII.9}. The symbol space $\mathbb{S}^0([0,+\infty [)$ is  given by \eqref{4.add2}, see definition \ref{1add1}. 
 The number $\iota$ is $1$ in Case $+ +$ and $-1$ in Cases $+ -$ and $- -$.
\end{theo}

\subsection{Some comments}

\textbf{(i) Invariance under parameterization:}

\noindent
If we further assume that
$|\zeta |\ge \exp(-\exp (1/{\mathcal O}(h)))$, 
then we prove that the three terms
$\mathrm{I}(\zeta,1)$, $\mathrm{II}(\zeta,1)$ and  $\mathrm{III}(\zeta,1)$ obtained via Stokes' formula are invariant under rotations modulo an exponentially small error. As a result, the dominant term of the integral \eqref{int.1} is then independent of the choice of parametrization of the deformation contours, see \cite[Appendix C]{KlSjZe26_01}.

\medskip\noindent
\textbf{(ii) Correspondence between the case $+ +$ and case $- -$:}

Let $\widetilde{a}, \widetilde{\phi}, \widetilde{\zeta}, \widetilde{\chi}$ be as in Case $- -$ in Theorem \ref{main1}. Write 
\begin{equation}\label{com5}
    I(\widetilde{a}\widetilde{\chi}, \widetilde{\phi}, \widetilde{\zeta};h)=-
    \frac{1}{\pi}\iint \dfrac{(\widetilde{a}\widetilde{\chi})(\xi,\eta)}{\widetilde{\zeta}-(\xi+\rmi \eta)} \, \e^{\frac{\rmi}{h}\widetilde{\phi}(\xi,\eta)} \, \mathrm{d}\xi\mathrm{d}\eta
\end{equation}
\begin{equation}\label{com6}
\widetilde{\phi}=\widetilde{\phi}_2+\mathcal{O}\big((\xi,\eta)^3\big), \quad
\widetilde{\phi}_2=-\frac{\lambda}{2}\xi^2-\frac{\mu}{2}\eta^2,\quad \lambda,\mu>0\,.
\end{equation}

Complex conjugation and the change of variable $\eta\longmapsto -\eta$ give 
\begin{equation}\label{com7}
\overline{I(\widetilde{a}\widetilde{\chi}, \widetilde{\phi}, \widetilde{\zeta};h)}=-
    \frac{1}{\pi}\iint \dfrac{\overline{(\widetilde{a}\widetilde{\chi})}(\xi,-\eta)}{\overline{\widetilde{\zeta}}-(\xi-\rmi \eta)} \, \e^{\frac{\rmi}{h}\big(-\widetilde{\phi}(\xi,-\eta)\big)} \, \mathrm{d}\xi\mathrm{d}\eta=I({a}{\chi}, {\phi}, {\zeta};h)\,,
\end{equation}
where
\begin{equation}\label{com8}
a=\overline{\widetilde{a}}(\xi,-\eta),\quad \chi=\overline{\widetilde{\chi}}(\xi,-\eta),\quad \phi=-\widetilde{\phi}(\xi,-\eta)\quad \mathrm{and}\quad \zeta=\overline{\widetilde{\zeta}}\,.
\end{equation}

Here $\phi=\phi_2+\mathcal{O}\big((\xi,\eta)^3\big)$, $\phi_2=\frac{\lambda}{2}\xi^2+\frac{\mu}{2}\eta^2$, as in Case $+ +$. 

Complex conjugation of \eqref{com7} gives:
\begin{equation}\label{com13}
I(\widetilde{a}\widetilde{\chi}, \widetilde{\phi}, \widetilde{\zeta};h)=
   \overline{I({a}{\chi}, {\phi}, {\zeta};h)}\,.
\end{equation}

Similar symmetries for the terms $\mathrm{I}$, $\mathrm{II}$, $\mathrm{III}$ can be developed and  allow us to reduce the study in Case $- -$ to that in Case $+ +$ or conversely.

\medskip\noindent
\textbf{(iii) The degenerate case:} 

\noindent
The preceding expressions of the leading term in the main theorem break down in the exceptional case where $\lambda=\mu$. We can introduce standard polar
coordinates $\omega=r \, \e^{\rmi\theta}$ with $r\geq0$ and $0\leq\theta<2\pi$.
In these coordinates we get for (\ref{int.1}) in leading order of the
exponent
\begin{align}	\label{Ipol}
	I &=
	-\dfrac{1}{\pi}\int_{0}^{2\pi}\int_{0}^{+\infty}\dfrac{r}{r\, \e^{i\theta}-\zeta} \, a \, \e^{\rmi\frac{\lambda}{h}r^{2}} \, \mathrm{d}r \, \mathrm{d}\theta\nonumber\\
	&=-\dfrac{1}{\pi}\int_{0}^{2\pi}\int_{0}^{+\infty}\left(\e^{-\rmi\theta}+\dfrac{\zeta \e^{-\rmi\theta}}{r\e^{\rmi\theta}-\zeta}\right) \, a \, \e^{\rmi\frac{\lambda}{h}r^{2}}
	\, \mathrm{d}r \, \mathrm{d}\theta\,,
\end{align}
where the integral $\displaystyle\Big[\int_0^{+\infty} \hskip-10pt\cdots \,\,\, \mathrm{d} r\Big]$ can be computed with steepest descent and
where the second is proportional to $\zeta$ which is
$\mathcal{O}\big({h}^{1/2}\big)$.

\medskip\noindent
\textbf{(iv) Relation to our previous work \cite{KlSjZe26_01}:} 

\noindent
In \cite{KlSjZe26_01} we concentrated on the case $\lambda >0$ and
$\mu<0$. In the present paper, we address the general case. For
completeness, we also recall the results of \cite{KlSjZe26_01} here. The
simplest case there and also in the general case is when
$|\zeta|\gg\mathcal{O}\big({h^{1/2}}\big)$, i.e., when the singularity of the
integrand of (\ref{int.1}) is well separated from the stationary
point of $\phi$.   In this case, we proved in \cite{KlSjZe26_01}
the proposition \ref{1le5} which also holds in the general case.

\noindent
\begin{remark}
Please note that the negative eigenvalue $\mu$ in this paper corresponds to $-\mu > 0$ in the previous work.
\end{remark}

\begin{remark}
The properties of the special function $G^{\cdot}$ are described in Appendix B of \cite{KlSjZe26_01}; in particular, $G^l(0)-G^r(0)=-1$ hence  $G^l(0)+\frac{1}{2}=G^r(0)-\frac{1}{2}$. Moreover this quantity vanishes.   
\end{remark}

\bigskip\noindent
\textsl{The paper is organised as follows}: In
Section \ref{Sto} we present a decomposition of the integral (\ref{int.1})
via Stokes' formula. The first term $\mathrm{I}(\zeta,1)$  of this decomposition is discussed
in Section \ref{ft}, the second in Section \ref{II}, and we prove that the third term is $\mathcal{O}(h^\infty)$ in Section \ref{tt}.
We add some concluding remarks in Section \ref{cc}. A uniform estimate for the imaginary part of the phase function along deformed real two-dimensional planes in $\mathbb{C}^2$ is derived in Appendix \ref{imfi}.

\section{Decomposition by Stokes' formula}\label{Sto}
\setcounter{equation}{0}

We recall a contour deformation version of Stokes' formula (cf.\
\cite[lemme 12.2]{Sj82_01}). Let $0<k<n$ be integers. Let $f:\, I\times
W\ni (t,x)\longmapsto f(t,x)\in \mathbb{R}^n$ be a smooth map, where
$I\Subset \mathbb{R}$, $W\Subset \mathbb{R}^k$ are open and connected. We
introduce the integration contour
\begin{equation}\label{1.sto1}
W\ni x\longmapsto f(t,x)=:f_t(x)\in \mathbb{R}^n\,.
\end{equation}
When $f_t$ is injective with injective differential we can view
$\Gamma _t$ as a submanifold of $\mathbb{R}^n$, at least locally.

\par
Let $\Omega $ be a smooth differential $k$-form on some open
subset of $\mathbb{R}^n$ such that
\begin{equation}\label{2.sto1}
\pi _x(f^{-1}(\mathrm{supp\,}\Omega ))\Subset W\,,
\end{equation}
where $\pi _x:I\times W\to W$ is the natural projection. Let
\begin{equation}\label{3.sto1}
  \nu _t=\partial _tf(t,x)\in T_{f_t(x)}\mathbb{R}^n\,.
  \end{equation}
  \begin{lemma}\label{1sto1}
    $\displaystyle \int_{\Gamma_t}\hskip-3pt\Omega$ is a smooth function of $t$ and we have
    \begin{equation}\label{4.sto1}
\partial _t\int_{\Gamma _t}\hskip-3pt\Omega =\int_{\Gamma _t}\hskip-3pt\nu _t\rfloor \mathrm{d}\Omega\,.
    \end{equation}
Here $\nu_t\rfloor \mathrm{d}\Omega$ denotes the contraction of $\mathrm{d}\Omega$ with $\nu_t$.
  \end{lemma}
  \begin{proof}
With the differential form $\widetilde{\Omega }=f^*\Omega $ on
$I\times W$ and
$$
\widetilde{\Gamma }_t=\{ (t,x);\, x\in W \}
$$
(\ref{4.sto1}) amounts to
\begin{equation}\label{5.sto1}
\partial _t\int_{\widetilde{\Gamma } _t}\widetilde{\Omega}
=\int_{\widetilde{\Gamma} _t}\dfrac{\partial }{\partial t}\rfloor
\mathrm{d}\widetilde{\Omega }\,,
\end{equation}
which follows from a simple calculation.
  \end{proof}

  \begin{remark}\label{2sto1}
Assume that $f$ is injective with injective differential, so that
$f$ is a diffeomorphism (at least locally): $I\times W\to \Gamma $,
where $\Gamma $ is a smooth submanifold of dimension $k+1$. Then there is a
smooth vector field $\nu $ on $\Gamma $, such that $\nu (x)=\nu _t(x)$
when $x\in \Gamma _t$ and $\Gamma _t$ are $k$-dimensional smooth
submanifolds of $\Gamma $. Clearly,
\begin{equation}\label{1.sto2}
\Gamma_s=\big(\exp (s-t)\nu\big) \big(\Gamma_t\big),\quad s,t\in I\,.
\end{equation}
It follows that
\begin{equation}\label{2.sto2}
\int_{\Gamma_s}\Omega =\int_{\Gamma_t}(\exp (s-t)\nu )^*\Omega\,,
\end{equation}
and taking the derivative with respect to $s$ at $s=t$,
\begin{equation}\label{3.sto2}
\partial_t\int_{\Gamma _t}\Omega =\int_{\Gamma_t}{\mathcal  L}_\nu (\Omega )\,,
\end{equation}
where ${\mathcal  L}_\nu $ denotes Lie derivative with respect to $\nu
$. Using Cartan's identity, we recover (\ref{4.sto1}):
\begin{equation}\label{4.sto2}
\int_{\Gamma_t}{\mathcal  L}_\nu (\Omega )=\int_{\Gamma_t}\nu \rfloor
\mathrm{d}\Omega +\int_{\Gamma_t}\mathrm{d}(\nu \rfloor \Omega )\,.
\end{equation}
Here ${{\nu \rfloor \Omega }_\vert}_{\Gamma_t}$ has compact support
so the integral of its differential, i.e. the last term in
(\ref{4.sto2}) vanishes.
  \end{remark}

\begin{remark}\label{1sto2}
We make the same geometric assumptions as in Remark \ref{2sto1} and
relax the smoothness assumption on $\Omega $: Assume now that $\Omega
$ is a $k$-form with distribution coefficients satisfying
(\ref{2.sto1}) and
\begin{equation}\label{5.sto2}
\mathrm{WF}(\Omega )\cap N^*(\Gamma _t)=\emptyset,\quad t\in I\,,
\end{equation}
where $N^*(\Gamma _t)$ denotes the conormal bundle of $\Gamma
_t\subset \mathbb{R}^n$. Then ${{\Omega }_\vert}_{\Gamma _t}$ is a well
defined $k$-form on $\Gamma _t$ with distribution coefficients and
$$
I\ni t\longmapsto {{\Omega }_\vert}_{\Gamma _t}
$$ is smooth with values in
the distributional $k$-forms in the sense that $      I \ni t\longmapsto
\int_{\Gamma_t}\phi \Omega $ is smooth for all $\phi \in C^\infty
(\mathbb{R}^n)$ and (\ref{4.sto1}) holds. For a concise review of wavefront sets, see \cite[Appendix A]{KlSjZe26_01}.
For more details, we refer the reader to \cite[Chapter 8, Section 8.2]{Ho83_01} and \cite[Chapter 7]{GrSj94_01}.
\end{remark}

Let $\phi (\xi ,\eta )$ be analytic near $(0,0)\in \mathbb{R}^2$
  and let $a(\xi ,\eta ;h)$ be a holomorphic classical symbol defined
  near the same point. Let $\chi \in C_0^\infty (\mathbb{R}^2)$ be equal
  to 1 near $(0,0)$ and with support contained in the domains of
  definition of $\phi$ and $a$. We will continue the study of the integral
  \begin{equation}\label{1.sto3}
I(a\chi ,\phi ,\zeta ;h)=-\dfrac{1}{\pi}\iint_{\mathbb{R}^2}\dfrac{1}{
(\xi +\rmi\eta )-\zeta}\,a(\xi ,\eta ;h)\chi (\xi ,\eta )\,\e^{\frac{\rmi}{h}\phi (\xi
,\eta)}\,\mathrm{d}\xi \mathrm{d}\eta
  \end{equation}
  for $\zeta \in \mathbb{C}$.
  For this we will use the method of polarization and start by
  identifying $\mathbb{R}^2_{\xi ,\eta }$ with the antidiagonal
  \begin{equation}\label{2.sto3}
    \mathrm{adiag\,}(\mathbb{C}_{\omega ,\tilde{\omega }}^2)=
    \{ (\omega ,\widetilde{\omega })\in \mathbb{C}^2_{\omega
      ,\tilde{\omega }};\,\,\, \widetilde{\omega }=\overline{\omega } \}\,.
  \end{equation}
  Here we put
  \begin{equation}\label{2,5.sto3}
  \omega =\xi +\rmi\eta , \hbox{ and also }
  \widetilde{\omega}=\xi -\rmi\eta\,.
  \end{equation}
Since
$$
\mathrm{d}\xi \wedge \mathrm{d}\eta = \dfrac{\mathrm{d}\widetilde
  {\omega}\wedge \mathrm{d}\omega}{2\rmi}\,,
$$
the integral in (\ref{1.sto3}) can be written
\begin{equation}\label{3.sto3}
I(a\chi ,\phi ,\zeta ;h)=-\dfrac{1}{\pi}\iint_{\mathrm{adiag\,}({\mathbb C}^2)}\dfrac{1}{\omega-\zeta} \, a(\omega ,\widetilde{\omega };h)\chi (\omega
,\widetilde{\omega })\, \e^{\frac{\rmi}{h}\phi (\omega ,\widetilde{\omega })} \, \dfrac{\mathrm{d}\widetilde{\omega }\wedge \mathrm{d}\omega}{2\rmi} \,,
\end{equation}
abusing slightly the notation, letting $a$, $\chi$, $\phi $ denote
``the same'' functions on $\mathrm{adiag\,}(\mathbb{C}^2)$ using
(\ref{2,5.sto3}) and the inverse relations
\begin{equation}\label{4.sto3}
\xi =\dfrac{\omega +\widetilde{\omega}}{2},\qquad \eta =\dfrac{\omega
  -\widetilde{\omega }}{2\rmi}\,.
\end{equation}

\par Later we will assume that $\phi (\xi ,\eta )$ is real valued on the
real domain with $(0,0)$ as a non-degenerate critical point and such
that this is the only critical point of $\phi $ on the real domain.
One would like to apply the method of stationary phase, but the
singularity at $\omega =\zeta $ poses an obstacle for that, especially
when $|\zeta |\le {\mathcal  O}(\sqrt{h})$. (When $|\zeta |\gg \sqrt{h}$,
we separate the contributions from
the critical point at $\omega =0$ and from the singularity at $\omega
=\zeta $. See Section \ref{le}.)

\par
The idea is then to deform the contour $\mathrm{adiag}({\mathbb C}^2_{\omega ,\tilde{\omega }})$ to a new contour in ${\mathbb C}^2_{\omega ,\tilde{\omega }}$ which is a Cartesian product
$\gamma _1\times \gamma _2$, where $\gamma _1\subset {\mathbb C}_\omega $
and $\gamma _2\subset {\mathbb C}_{\tilde{\omega }}$ are
curves. Stokes' formula will then produce several terms to be
analyzed, in particular the integral along $\gamma _1\times \gamma _2$ which
reduces to 1D integrals:
\begin{equation}\label{1.sto4}
\iint_{\gamma _1\times \gamma _2}(...) \,\, \mathrm{d}\widetilde{\omega} \wedge
\mathrm{d}\omega =\pm \int_{\gamma _1}\left(\int_{\gamma _2}(...) \,\,
\mathrm{d}\widetilde{\omega } \right) \mathrm{d}\omega\,,
\end{equation}
where the sign $\pm$ depends on the signature of the phase function $\phi$.

\par\medskip
We will apply Lemma \ref{1sto1} with
\begin{equation}\label{Sto.2}
 \Omega=-\dfrac{1}{\pi}\dfrac{1}{\omega-\zeta} \,\,a(\omega,\widetilde \omega;h)\,\chi(\omega,\widetilde\omega)\, \e^{\frac{\rmi}{h}\phi(\omega,\widetilde \omega)}\, \dfrac{\mathrm{d}\widetilde\omega\wedge \mathrm{d}\omega}{2\rmi}\,,
\end{equation}
where $\chi\in C^\infty_0\big(\mathbb{C}^2;[0,1]\big)$ is a
smooth cutoff function equal to $1$ near (0,0) with support inside the
domains where $a$, $\phi $ are holomorphic.

\par
We have in mind the case when $\phi$  is real and
\begin{equation}\label{0.fid1}
    \phi (\xi ,\eta )=\phi _2(\xi
,\eta )+{\mathcal O}\big((\xi ,\eta )^3\big),\quad  (\xi ,\eta )\to 0
\end{equation}
and $\phi _2(\xi,\eta )$ is a non-degenerate quadratic form. After a
rotation, we may assume that
\begin{equation}\label{1.fid1}
\phi _2(\xi ,\eta )=\dfrac{\lambda }{2}\xi ^2 + \dfrac{\mu }{2}\eta ^2,
\end{equation}
where $\lambda ,\, \mu\in \dot{{\mathbb R}} $.
There are three cases:
\begin{equation}\label{1,5.fid1}
\begin{matrix}
&\hbox{Case}++:\,\, \lambda , \, \mu >0,  \, &\hbox{ i.e. }\
   \mathrm{sgn}\, \phi_2=2
\\[3pt]
&\hbox{Case}--:\,\, \lambda ,\, \mu <0, \,\, &\hbox{i.e. }\ 
  \mathrm{sgn}\, \phi_2=-2 \\[3pt]
&\hbox{Case}+-:\,\, \lambda >0, \,  \mu <0,  \, &\hbox{ i.e. }\
  \mathrm{sgn}\, \phi_2=0
\end{matrix}\,.
\end{equation}
Here $\mathrm{sgn}\, \phi_2$ is the signature of the quadratic form $\phi_2$.
We shall further assume that
\begin{equation}\label{2.fid1}
\lambda >\mu \hbox{ in case}++\quad \mathrm{and}\quad -\lambda >-\mu \hbox{ in case}--\,.
\end{equation}
Define $\omega $, $\widetilde{\omega }$ as in (\ref{2,5.sto3}) and
recall the inverse relations (\ref{4.sto3}). We obtain, with the same notation,
\begin{equation}\label{3.fid1}\begin{split}
\phi _2&=\dfrac{1}{8}\left( \lambda (\omega +\widetilde{\omega })^2-\mu
  (\omega -\widetilde{\omega })^2\right)\\ &=
\dfrac{1}{8}\left((\lambda -\mu )\omega ^2+2(\lambda +\mu )\omega
  \widetilde{\omega }+(\lambda -\mu )\widetilde{\omega }^2 \right)\,.
\end{split}
\end{equation}
Let $\widetilde{\omega }_c^0=\widetilde{\omega }_c^0(\omega )$ denote the
critical point of $\phi _2(\omega ,\cdot )$: $(\partial
_{\widetilde{\omega }}\phi _2)(\omega ,\widetilde{\omega }_c^0)=0$. Then

$$
(\lambda +\mu )\omega +(\lambda -\mu )\widetilde{\omega }_c^0=0,
$$
\begin{equation}\label{4.fid1}
\widetilde{\omega }_c^0=-\dfrac{\lambda +\mu }{\lambda -\mu }\omega .
\end{equation}
This gives
\begin{equation}\label{5.fid1}
\omega +\widetilde{\omega }_c^0=-\dfrac{2\mu }{\lambda -\mu }\omega ,\qquad
\omega -\widetilde{\omega }_c^0=\dfrac{2\lambda }{\lambda -\mu }\omega
\end{equation}
and
\begin{equation}\label{6.fid1}\begin{split}
\phi _2(\omega ,\widetilde{\omega }_c^0)&=\dfrac{1}{8}\left( \lambda\dfrac{4\mu ^2}{(\lambda -\mu )^2}-\mu \dfrac{4\lambda ^2}{(\lambda-\mu )^2} \right)\, \omega ^2\\
&=\dfrac{\lambda \mu (\mu -\lambda)}{2(\lambda -\mu )^2}\, \omega ^2\\
&=-\dfrac{\lambda \mu }{2(\lambda -\mu)}\, \omega ^2.
\end{split}
\end{equation}
It follows that
\begin{equation}\label{7.fid1}
  \begin{split}
    \phi _2(\omega ,\widetilde{\omega })&=
\phi _2(\omega ,\widetilde{\omega }_c^0)+\dfrac{\lambda -\mu
}{8}(\widetilde{\omega }-\widetilde{\omega }_c^0)^2\\
&=
-\dfrac{\lambda \mu }{2(\lambda -\mu )}\omega ^2+
\dfrac{\lambda -\mu
}{8}(\widetilde{\omega }-\widetilde{\omega }_c^0)^2
\\ &=
-\dfrac{\lambda \mu }{2(\lambda -\mu )}\omega ^2+
\dfrac{\lambda -\mu
}{8}\left(\widetilde{\omega }+\dfrac{\lambda +\mu }{\lambda -\mu }\omega \right)^2.
  \end{split}
\end{equation}
The last expression can be obtained more directly by completing the square in (\ref{3.fid1}).

\par\medskip
We choose some suitable real coordinates: Put
\begin{equation}\label{1.fid2}
  \begin{cases}
    \omega =s_+\e^{\rmi\pi /4}+s_-\e^{-\rmi\pi /4}\\
    \widetilde{\omega }=\widetilde{s}_+\e^{\rmi\pi /4}+\widetilde{ s}_-\e^{-\rmi\pi /4}
  \end{cases},\quad s_{\pm},\,\, \widetilde{s}_\pm\in {\mathbb R}\,.
\end{equation}
In particular, the term $(\widetilde{\omega }-\widetilde{\omega }_c^0)$ is given by
\begin{equation}\label{1,2.fid2}
    \widetilde{\omega }-\widetilde{\omega }_c^0=\widetilde{\omega }+\dfrac{\lambda +\mu }{\lambda -\mu }\omega
    =
    \left(\widetilde{s}_++\dfrac{\lambda +\mu }{\lambda -\mu }s_+
    \right) \e^{\rmi\pi /4}+
  \left(\widetilde{s}_-+\dfrac{\lambda +\mu }{\lambda -\mu }s_-
    \right) \e^{-\rmi\pi /4}\,.
  \end{equation}
Notice that $\e^{\rmi\pi /4}$, $\e^{-\rmi\pi /4}$ form an orthonormal basis in ${\mathbb C}\simeq {\mathbb R}^2$.

\par\medskip
We have
\begin{equation}\label{1,5.fid2}
\begin{cases}
\omega ^2=2s_+s_-+\rmi (s_+^2-s_-^2)\\
\widetilde{\omega}^2=2\widetilde{ s}_+\widetilde{ s}_-+\rmi (\widetilde{ s}_+^2-\widetilde{s}_-^2)\\
\widetilde{\omega}\omega=\widetilde{s}_+s_-+\widetilde{s}_-s_+ +\rmi(\widetilde{s}_+s_+-\widetilde{s}_-s_-)
\end{cases}\,,
\end{equation}
\begin{equation}\label{2.fid2}
\begin{split}
    \Im \phi_2=&
    \dfrac{1}{8}\Big( (\lambda -\mu )(s_+^2-s_-^2)+2(\lambda +\mu
      )(s_+\widetilde{s}_+-s_-\widetilde{s}_-)+(\lambda -\mu
      )(\widetilde{s}_+^2-\widetilde{s}_-^2) \Big)\\
    =&\dfrac{1}{8}\Big( (\lambda -\mu )s_+^2+2(\lambda +\mu
      )s_+\widetilde{s}_++(\lambda -\mu
      )\widetilde{s}_+^2 \Big)\\
    &-
    \dfrac{1}{8}\Big( (\lambda -\mu )s_-^2+2(\lambda +\mu
      )s_-\widetilde{s}_-+(\lambda -\mu
      )\widetilde{s}_-^2 \Big)\,.
  \end{split}
  \end{equation}
  By Cauchy-Riemann's equations, we know that
  $$
\widetilde{\omega }_c^0(\omega )=\widetilde{s}_+^c\e^{\rmi\pi
  /4}+\widetilde{s}_-^c\e^{-\rmi\pi /4},
$$
where $(\widetilde{s}_+^c,\widetilde{s}_-^c)$ is the critical point of
$(\widetilde{s}_+,\widetilde{s}_-)\longmapsto \Im \phi _2(\omega
,\widetilde{\omega })$. From this, or equivalently from (\ref{4.fid1}), we get
\begin{equation}\label{3.fid2}
\widetilde{s}_\pm^c=-\dfrac{\lambda +\mu }{\lambda -\mu }s_\pm\,.
\end{equation}
It follows that
$$
\widetilde{\omega }-\widetilde{\omega }_c^0(\omega
)=\left(\widetilde{s}_++\dfrac{\lambda +\mu }{\lambda -\mu }s_+
\right)\e^{\rmi\pi /4}+
\left(\widetilde{s}_-+\dfrac{\lambda +\mu }{\lambda -\mu }s_-
\right)\e^{-\rmi\pi /4}\, .
$$
Hence
\begin{equation}\label{4.fid2}
\Im \Big(\big(\widetilde{\omega }-\widetilde{\omega }_c^0(\omega)\big)^2 \Big)=\left(\widetilde{s}_++\dfrac{\lambda +\mu }{\lambda
    -\mu }s_+\right)^2
-
\left(\widetilde{s}_-+\dfrac{\lambda +\mu }{\lambda
    -\mu }s_-\right)^2\,.
\end{equation}
Also, by \eqref{6.fid1},
\begin{equation}\label{5.fid2}
\Im \phi _2(\omega ,\widetilde{\omega }_c^0)=-\dfrac{\lambda \mu
}{2(\lambda -\mu )}\big(s_+^2-s_-^2\big)\,.
\end{equation}
Hence by (\ref{7.fid1}),
\begin{equation}\label{1.fid3}\begin{split}
  \Im \phi_2 (\omega ,\widetilde{\omega })=&
  \dfrac{\lambda \mu }{2(\lambda -\mu )}\left(s_-^2-s_+^2 \right)\\
  &+
  \dfrac{\lambda -\mu }{8}\left( \left(\widetilde{s}_++\dfrac{\lambda +\mu }{\lambda
    -\mu }s_+\right)^2
-
\left(\widetilde{s}_-+\dfrac{\lambda +\mu }{\lambda
    -\mu }s_-\right)^2 \right)\,.
\end{split}
\end{equation}

\par\noindent
We write this as a difference of two non-negative terms
\[\begin{split}
  \Im \phi _2=
\begin{cases}
\dfrac{\lambda \mu }{2(\lambda -\mu )}s_-^2+\dfrac{\lambda -\mu
}{8}\left(\widetilde{s}_++\dfrac{\lambda +\mu }{\lambda -\mu }s_+
\right)^2
-
\left(\dfrac{\lambda \mu }{2(\lambda -\mu )}s_+^2+\dfrac{\lambda -\mu
}{8}\left(\widetilde{s}_-+\dfrac{\lambda +\mu }{\lambda -\mu }s_-
\right)^2 \right)\\
-\dfrac{\lambda \mu }{2(\lambda -\mu )}s_+^2+\dfrac{\lambda -\mu
}{8}\left(\widetilde{s}_++\dfrac{\lambda +\mu }{\lambda -\mu }s_+
\right)^2
-
\left(-\dfrac{\lambda \mu }{2(\lambda -\mu )}s_-^2+\dfrac{\lambda -\mu
}{8}\left(\widetilde{s}_-+\dfrac{\lambda +\mu }{\lambda -\mu }s_-
\right)^2 \right)\\
-\dfrac{\lambda \mu }{2(\lambda -\mu )}s_+^2-\dfrac{\lambda -\mu
}{8}\left(\widetilde{s}_-+\dfrac{\lambda +\mu }{\lambda -\mu }s_-
\right)^2
-
\left(-\dfrac{\lambda \mu }{2(\lambda -\mu )}s_-^2-\dfrac{\lambda -\mu
}{8}\left(\widetilde{s}_++\dfrac{\lambda +\mu }{\lambda -\mu }s_+
\right)^2 \right)
\end{cases},
\end{split}
\]
respectively in the cases $+ +$, $+ -$ and $- -$.
This can be written more uniformly as
\begin{equation}\label{1,5.fid4}
\Im \phi _2=\big\|(f,\widetilde{f})\big\|_*^2-\big\| (g,\widetilde{g})\big\|_*^2\,,
\end{equation}
where the norm $\big\| (f,\widetilde{f})\big\|_*$ on ${\mathbb R}^2$ is defined by
\begin{equation}\label{2,5.fid4}
\big\|(f,\widetilde{f})\big\|_*^2=\dfrac{|\lambda \mu |}{2|\lambda -\mu|}|f|^2+\dfrac{|\lambda -\mu |}{8}|\widetilde{f}|^2,\quad
(f,\widetilde{f})\in {\mathbb R}^2,
\end{equation}
and we have put
\begin{equation}\label{1.fid4}
  (f,\widetilde{f};g,\widetilde{g})=
  \begin{cases}
\left( s_-,\widetilde{s}_++\dfrac{\lambda +\mu }{\lambda -\mu }s_+;
  s_+,\widetilde{s}_- +\dfrac{\lambda +\mu }{\lambda -\mu }s_-
\right)\hbox{ in Case }+ +\\
\left( s_+,\widetilde{s}_++\dfrac{\lambda +\mu }{\lambda -\mu }s_+;
  s_-,\widetilde{s}_- +\dfrac{\lambda +\mu }{\lambda -\mu }s_-
\right)\hbox{ in Case }+ -\\
\left( s_+,\widetilde{s}_-+\dfrac{\lambda +\mu }{\lambda -\mu }s_-;
  s_-,\widetilde{s}_+ +\dfrac{\lambda +\mu }{\lambda -\mu }s_+
\right)\hbox{ in Case }- -
  \end{cases}.
\end{equation}
In particular,
\begin{equation}\label{2.fid4}
  \Im \phi _2>0 \quad \Longleftrightarrow\quad
  \| (f,\widetilde{f})\|_*>
  \| (g,\widetilde{g})\|_*\,.
\end{equation}

\par\noindent
The initial contour $\Gamma (0)$ is given by $\widetilde{\omega
}=\overline{\omega }$, i.e.,
\begin{equation}\label{2.fid3}
\widetilde{s}_+=s_-\quad \mathrm{and}\quad \widetilde{s}_-=s_+\,.
\end{equation}

\begin{remark}\label{Leb}
On $\mathbb{C}_\omega=\mathbb{C}_{\xi+\rmi \eta}$ we identify the Lebesgue measure $L(\mathrm{d}\omega)$ with  
\begin{equation}\label{1.leb1}
\begin{split}
 \mathrm{d}\xi\wedge \mathrm{d}\eta=\frac{\mathrm{d}\overline{\omega}\wedge \mathrm{d}\omega}{2\rmi}
 &=\frac{1}{2\rmi}(\e^{\rmi \frac{\pi}{4}}\mathrm{d}s_+ +\e^{-\rmi \frac{\pi}{4}}\mathrm{d}s_-)\wedge (\e^{-\rmi \frac{\pi}{4}}\mathrm{d}s_+ +\e^{\rmi \frac{\pi}{4}}\mathrm{d}s_-)\\
 &=\mathrm{d}s_+\wedge \mathrm{d}s_-\\
 &=\begin{cases}
    \mathrm{d}g\wedge \mathrm{d}f \, &\mathrm{ in \, Case} \, + +\\
    \mathrm{d}f\wedge \mathrm{d}g \, &\mathrm{ in \, Case} \, - - \,, + -\\
   \end{cases}\,.
\end{split}
\end{equation}
Notice that $\dfrac{\mathrm{d}\widetilde{\omega}\wedge \mathrm{d}\omega}{2\rmi}_{\big\vert \Gamma(0)}=\dfrac{\mathrm{d}\overline{\omega}\wedge \mathrm{d}\omega}{2\rmi}$.
\end{remark}

\par\noindent
The deformed contour $\Gamma (1)$ should have a 1-dimensional
projection in ${\mathbb C}_\omega$, that we choose to be the line $\omega=\e^{\rmi\theta_0}s$, $s\in {\mathbb R}$ and we write $\e^{\rmi\theta_0}=s_+^0\e^{\rmi\pi /4}+s_-^0\e^{-\rmi\pi /4}$. Choose $\theta_0$ so that (cf. \eqref{7.fid1})
$$
-\frac{\lambda \mu }{\lambda -\mu }\Im \big(\e^{2\rmi\theta _0}\big)>0\,.
$$
Define,
\begin{equation}\label{2,5.fid3}
\Gamma (1):\,\, \omega \in \e^{\rmi\theta_0}{\mathbb R},\quad \widetilde{\omega}-\widetilde{\omega}_c^0(\omega )\in \e^{\rmi\widetilde{\theta }_0}{\mathbb R}\,,
\end{equation}
where we require (cf. \eqref{7.fid1})
$$
(\lambda -\mu )\Im \Big(\e^{2\rmi\widetilde{\theta}_0}\Big)>0\,.
$$

\medskip\noindent
It follows from (\ref{7.fid1}) that
$$
\Im \phi _2\asymp |\omega |^2+|\widetilde{\omega }|^2 \, \, \hbox{ on }\Gamma (1)\,.
$$

\noindent
Let $k,l\in \mathbb{R}$ be such that $|k|<1$ and $|l|<1$. 
In the coordinates $s_\pm,\, \widetilde{s}_\pm$ we get
\begin{equation}\label{3.fid3}
  \Gamma (1):\ \begin{cases}
    s_+=ks_-,\
    \widetilde{s}_-+\dfrac{\lambda +\mu }{\lambda -\mu }s_-=\ell
    \left(\widetilde{s}_++\dfrac{\lambda +\mu }{\lambda -\mu }s_+
    \right)\hbox{ in Case }+ +\\
        s_-=ks_+,\
    \widetilde{s}_-+\dfrac{\lambda +\mu }{\lambda -\mu }s_-=\ell
    \left(\widetilde{s}_++\dfrac{\lambda +\mu }{\lambda -\mu }s_+
    \right)\hbox{ in Case }+ -\\
        s_-=ks_+,\
    \widetilde{s}_++\dfrac{\lambda +\mu }{\lambda -\mu }s_+=\ell
    \left(\widetilde{s}_-+\dfrac{\lambda +\mu }{\lambda -\mu }s_-
    \right)\hbox{ in Case }- -
  \end{cases}\,.
\end{equation}
In view of (\ref{1.fid4}) this reduces to
\begin{equation}\label{3,5.fid3}
\Gamma (1):\,\, g=kf\quad \mathrm{and}\quad \widetilde{g}=\ell \widetilde{f}\,,
\end{equation}
in the three cases.

\begin{remark}\label{theta_0}
In the following, we choose $\e^{\rmi \theta_0}$ in the 4th quadrant in Case $+ +$ and in the 1st quadrant in Case $+ -$, $- -$ (This determines $\e^{\rmi \theta_0}$).  In view of \eqref{1.fid4}, \eqref{3.fid3}, \eqref{3,5.fid3}, we get
\begin{equation}
    \e^{\rmi \theta_0}=\begin{cases}
    k\, f_0 \, \e^{\rmi \pi/4}+f_0 \, \e^{-\rmi \pi/4}\,, & \quad f_0>0\quad \,\, \mathrm{in  \,\, Case} \,\, + +\,, \\[7pt]
     f_0 \, \e^{\rmi \pi/4}+k\, f_0 \, \e^{-\rmi \pi/4}\,, & \quad f_0>0\quad \,\, \mathrm{in  \,\, Case} \,\, + -, --\,.
    \end{cases}
\end{equation}
\end{remark}

\par\smallskip
The sets $\Gamma (0)$, $\Gamma (1)$ are linear subspaces of real dimension
2 such that $\Gamma (1)\subset {\mathcal C}_+\cup\{0 \}$, $\Gamma
(0)\subset \overline{\mathcal{C}}_+$, where $\mathcal{C}_+\subset {\mathbb R}^2$
is the open conic set defined by the inequality in (\ref{2.fid4}),
hence of the form
\begin{equation}\label{4.fid4}
\begin{pmatrix}g\\ \widetilde{g}\end{pmatrix}=K^\theta
\begin{pmatrix}f\\ \widetilde{f}\end{pmatrix},\quad \theta =0,1\,,
\end{equation}
where $K^\theta $ is a $2\times 2$ matrix with $\|K^1\|_*<1$,
$\|K^0\|_*\le 1$, and $\|\cdot \|_*$ also denotes the operator norm
associated to the norm in (\ref{2,5.fid4}).

\par\medskip
For $\theta \in ]0,1[$, we define
\begin{equation}\label{4,5.fid4}K^\theta :=(1-\theta
)K^0+\theta K^1,\end{equation} so that $\|K^\theta \|_*<1$ for $0<\theta \le 1$ and
define
\begin{equation}\label{5.fid4}
\Gamma (\theta ):\ \
\begin{pmatrix}g\\ \widetilde{g}\end{pmatrix}=K^\theta
\begin{pmatrix}f\\ \widetilde{f}\end{pmatrix},\quad 0\le\theta\le 1\,.
\end{equation}
$\Gamma (\theta )$ is an analytic family of 2-dimensional subspaces
with $\Gamma (\theta )\subset \mathcal{C}_+\cup\{0 \}$, $0<\theta \le 1$,
uniformly for $\delta <\theta \le 1$ for every $0<\delta \ll 1$, hence
\begin{equation}\label{6.fid4}
  \Im \phi _2(\omega ,\widetilde{\omega })\asymp |\omega
  |^2+|\widetilde{\omega }| ^2\quad \hbox{on }\Gamma (\theta ),\,\,\, 0<\theta\le 1\,,
\end{equation}
uniformly for $\delta <\theta \le 1$, for every $\delta >0$.

\par\medskip
We compute $K^\theta $. From (\ref{3,5.fid3}) we first have
\begin{equation}\label{1.fid5}
K^1=\begin{pmatrix}
k &0\\ 0 & \ell
\end{pmatrix}\,.
\end{equation}

Next look at $K^0$. Keeping (\ref{2.fid3}) in mind, we obtain

\begin{itemize}

\item[\bf In Case]$++$, we have
\begin{equation}\label{fgs++}s_-=f,\quad s_+=g,\quad
\widetilde{s}_+=\widetilde{f}-\dfrac{\lambda +\mu }{\lambda -\mu }g\quad\mathrm{and}\quad
\widetilde{s}_-=\widetilde{g}-\dfrac{\lambda +\mu }{\lambda -\mu }f \end{equation}
and hence
$$
\Gamma (0):\ \begin{cases}
  \widetilde{f}-\dfrac{\lambda +\mu }{\lambda -\mu }g=f\\
  \widetilde{g}-\dfrac{\lambda +\mu }{\lambda -\mu }f=g
\end{cases},
$$
which we solve for $g$, $\widetilde{g}$ and get
$$
\Gamma (0):\begin{cases}g=\dfrac{\lambda -\mu }{\lambda +\mu
  }(\widetilde{f}-f)\\
  \widetilde{g}=\dfrac{4\lambda \mu }{\lambda ^2-\mu ^2}f+\dfrac{\lambda
  -\mu }{\lambda +\mu }\widetilde{f}
\end{cases}\,.
$$
Hence
$$
K^0=\begin{pmatrix}-\dfrac{\lambda -\mu }{\lambda +\mu } &
  \dfrac{\lambda -\mu }{\lambda +\mu }\\ \dfrac{4\lambda \mu }{\lambda
    ^2-\mu ^2} & \dfrac{\lambda -\mu }{\lambda +\mu
  } \end{pmatrix}\,\,\hbox{ in Case }++\,.
$$
By (\ref{4,5.fid4}), (\ref{1.fid5}) this gives more generally
\begin{equation}\label{Ktheta++}
K^\theta =\begin{pmatrix}-(1-\theta )\dfrac{\lambda -\mu }{\lambda +\mu
  }+\theta k &
  (1-\theta )\dfrac{\lambda -\mu }{\lambda +\mu }\\ (1-\theta )\dfrac{4\lambda \mu }{\lambda
    ^2-\mu ^2} & (1-\theta )\dfrac{\lambda -\mu }{\lambda +\mu
  }+\theta \ell \end{pmatrix}\hbox{ in Case }++\,.
\end{equation}

\item[\bf In Case]$+-$, we have
\begin{equation}\label{fgs+-}s_+=f,\quad s_-=g,\quad \widetilde{s}_+=\widetilde{f}-\dfrac{\lambda +\mu
}{\lambda -\mu }f\quad \hbox{and}\quad \widetilde{s}_-=\widetilde{g}-\dfrac{\lambda +\mu
}{\lambda -\mu }g\,.
\end{equation}
Thus
$$
\Gamma (0):\ \begin{cases}
  \widetilde{f}-\dfrac{\lambda +\mu }{\lambda -\mu }f=g\\
  \widetilde{g}-\dfrac{\lambda +\mu }{\lambda -\mu }g=f
\end{cases}\,,
$$
which we solve for $g,\widetilde{g}$ and get
$$
\Gamma (0):\ \begin{cases}g=-\dfrac{\lambda +\mu }{\lambda -\mu
  }f+\widetilde{f}\\
\widetilde{g}=-\dfrac{4\lambda \mu }{(\lambda -\mu )^2}f+\dfrac{\lambda
  +\mu }{\lambda -\mu }\widetilde{f}
\end{cases}\,.
$$
Thus
$$
K^0=\begin{pmatrix}
-\dfrac{\lambda +\mu }{\lambda -\mu
  } & 1\\
-\dfrac{4\lambda \mu }{(\lambda -\mu )^2} &\dfrac{\lambda
  +\mu }{\lambda -\mu }
\end{pmatrix} \hbox{ in Case }+-\,.
$$
By (\ref{4,5.fid4}), (\ref{1.fid5}) this gives
\begin{equation}\label{Ktheta+-}
K^\theta =\begin{pmatrix}
-(1-\theta )\dfrac{\lambda +\mu }{\lambda -\mu
  }+\theta k & 1-\theta \\
-(1-\theta )\dfrac{4\lambda \mu }{(\lambda -\mu )^2} &(1-\theta )\dfrac{\lambda
  +\mu }{\lambda -\mu }+\theta \ell
\end{pmatrix} \hbox{ in Case }+-\,.
\end{equation}

\item[\bf In Case]$--$, we have
\begin{equation}\label{fgs--}
s_+=f,\quad s_-=g,\quad \widetilde{s}_+=\widetilde{g}-\dfrac{\lambda +\mu }{\lambda -\mu }f\quad \hbox{and}\quad
\widetilde{s}_-=\widetilde{f}-\dfrac{\lambda +\mu }{\lambda -\mu }g\,.
\end{equation}
We get
$$
\Gamma (0):\ \begin{cases}
  \widetilde{g}-\dfrac{\lambda +\mu }{\lambda -\mu }f=g\\
  \widetilde{f}-\dfrac{\lambda +\mu }{\lambda -\mu }g=f
\end{cases}\,.
$$
These are the same equations as in Case $++$ but with different
definitions of $f,\widetilde{f},g$ and $\widetilde{g}$. The "solution" $g,\widetilde{g}$ is therefore (formally) the same as in Case $++$:
$$
\Gamma (0):\begin{cases}g=\dfrac{\lambda -\mu }{\lambda +\mu
  }(\widetilde{f}-f)\\
  \widetilde{g}=\dfrac{4\lambda \mu }{\lambda ^2-\mu ^2}f+\dfrac{\lambda
  -\mu }{\lambda +\mu }\widetilde{f}
\end{cases}\,.
$$
Hence
$$
K^0=\begin{pmatrix}-\dfrac{\lambda -\mu }{\lambda +\mu } &
  \dfrac{\lambda -\mu }{\lambda +\mu }\\ \dfrac{4\lambda \mu }{\lambda
    ^2-\mu ^2} & \dfrac{\lambda -\mu }{\lambda +\mu
  } \end{pmatrix}\hbox{ in Case }--
$$
and more generally,
\begin{equation}\label{Ktheta--}
K^\theta =\begin{pmatrix}-(1-\theta )\dfrac{\lambda -\mu }{\lambda +\mu
  }+\theta k &
  (1-\theta )\dfrac{\lambda -\mu }{\lambda +\mu }\\ (1-\theta )\dfrac{4\lambda \mu }{\lambda
    ^2-\mu ^2} & (1-\theta )\dfrac{\lambda -\mu }{\lambda +\mu
  }+\theta \ell \end{pmatrix}\hbox{ in Case }--\,.
\end{equation}

\end{itemize}

\par\medskip\noindent
For a general real $2\times  2$ matrix
$
K=\begin{pmatrix}a &b\\ c & d\end{pmatrix},
$
define the subspace of real dimension 2,
\begin{equation}\label{1.fid6}
  \Gamma _K:\ \
    \begin{pmatrix}g\\ \widetilde{g}\end{pmatrix}=K
\begin{pmatrix}f\\ \widetilde{f}\end{pmatrix}.
\end{equation}
We ask when $\Gamma _K\ni
(f,\widetilde{f}_+;g,\widetilde{g}_-)\longmapsto (f,g)\in \mathbb{R}^2$ is bijective, i.e.\ when for every $(f,g)$ there is a unique $(\widetilde{f},\widetilde{g})$ such that (\ref{1.fid6})
holds. Spell out (\ref{1.fid6}):
\begin{equation}\label{2.fid6}
  \begin{cases}
    g=af+b\widetilde{f}
    \\
    \widetilde{g}=cf+d\widetilde{f}
    \end{cases}\,.
\end{equation}
If $b\ne 0$ the first equation in (\ref{2.fid6}) has a unique solution
$\widetilde{f}$ and the second equation gives a unique
$\widetilde{g}$ such that (\ref{2.fid6}) holds. If $b=0$, there can
be no unique solution of the first equation, while the second equation
still has a unique solution $\widetilde{g}$ for every
$\widetilde{f}$. Thus the map
$\Gamma _K\ni
(f,\widetilde{f};g,\widetilde{g})\longmapsto (f,g)\in \mathbb{R}^2$ is bijective iff $b\ne 0$. When $b\ne 0$, the unique solution
$(\widetilde{f},\widetilde{g})$ of (\ref{2.fid6}) is given by
\begin{equation}\label{3.fid6}
  \begin{cases}
    \widetilde{f}=-\dfrac{a}{b}f+\dfrac{1}{b}g\\
    \widetilde{g}=-\left(\dfrac{ad-bc}{b} \right)f+\dfrac{d}{b}g
  \end{cases}\,.
\end{equation}
Back to $\Gamma (\theta )=\Gamma_{K^\theta} $ with $K^\theta $ as in
(\ref{Ktheta++}), (\ref{Ktheta--}), (\ref{Ktheta+-}) we conclude that
\begin{equation}\label{5.fid6}
\Gamma (\theta )\ni (f,\widetilde{f};g,\widetilde{g})\longmapsto (f,g)\in {\mathbb
  R}^2\hbox{ is bijective if and only if }\theta \ne 1\,,
\end{equation}
or equivalently,
\begin{equation}\label{6.fid6}
\Gamma (\theta )\ni (\omega ,\widetilde{\omega })\longmapsto \omega \in {\mathbb
  C}^2\hbox{ is bijective if and only if }\theta \ne 1\,.
\end{equation}

Since the wave front set of the integrand $=:\Omega $ in
(\ref{3.sto3}) is contained in the conormal bundle of $\{(\omega
,\widetilde{\omega })\in {\mathbb C}^2;\, \omega =\zeta  \}$, we conclude that Remark \ref{1sto2} is applicable when
$0\le \theta <1$.

\par\medskip
By (\ref{Ktheta++}), (\ref{Ktheta--}), (\ref{Ktheta+-}) we have for $K=K^\theta $,
\begin{equation}\label{1.fid7}
  \begin{split}
    \begin{cases}
a=-(1-\theta )\dfrac{\lambda -\mu }{\lambda +\mu }+\theta k\,,\quad
& b=(1-\theta )\dfrac{\lambda -\mu }{\lambda +\mu }\,,\\
c=(1-\theta )\dfrac{4\lambda \mu }{\lambda  ^2-\mu ^2}\,,\quad
& d=(1-\theta )\dfrac{\lambda -\mu }{\lambda +\mu }+\theta \ell
\end{cases}\quad\hbox{ in Cases }++,--\,,
\\
\begin{cases}
a=-(1-\theta )\dfrac{\lambda +\mu }{\lambda -\mu }+\theta k\,,\quad
& b=1-\theta\,,\\
c=-(1-\theta )\dfrac{4\lambda \mu }{(\lambda -\mu )^2}\,,\quad
&d=(1-\theta)\dfrac{\lambda +\mu }{\lambda -\mu }+\theta \ell
\end{cases}
\quad\qquad\hbox{ in Case }+-\,.
\end{split}
\end{equation}

\par\medskip
In the cases $++$ and $--$, we get from (\ref{3.fid6}) that
\begin{equation}\label{2.fid7}
  \begin{split}
\widetilde{f}&=-\dfrac{\theta k-(1-\theta )\dfrac{\lambda -\mu}{\lambda +\mu }}{(1-\theta )\dfrac{\lambda -\mu}{\lambda +\mu }}\,
f+\dfrac{1}{(1-\theta )\dfrac{\lambda -\mu}{\lambda +\mu }}\,g\\
&=\Big(1-\dfrac{\theta k}{1-\theta }\, \dfrac{\lambda +\mu }{\lambda -\mu
}\Big)\,f
+\dfrac{\lambda +\mu }{(1-\theta )(\lambda -\mu )}\,g \\
&=\dfrac{1}{1-\theta }\dfrac{\lambda +\mu }{\lambda -\mu }(g-kf)+\left(1
  +k\dfrac{\lambda +\mu }{\lambda -\mu } \right)f\,,
  \end{split}
\end{equation}

\begin{align}\label{3.fid7}
\widetilde{g}=&\left( (1-\theta )\dfrac{4\lambda \mu }{\lambda ^2-\mu^2}-\dfrac{\big(\theta \ell +(1-\theta )\dfrac{\lambda -\mu }{\lambda +\mu }\big)
\big(\theta k-(1-\theta )\dfrac{\lambda -\mu }{\lambda +\mu }\big)
  }{(1-\theta )\dfrac{\lambda -\mu }{\lambda +\mu }}
\right)f
+\left(1+\dfrac{\theta \ell}{1-\theta }\dfrac{\lambda +\mu }{\lambda-\mu } \right)g\nonumber\\
=&\left( (1-\theta )\dfrac{4\lambda \mu }{\lambda ^2-\mu
      ^2}-
    \dfrac{\lambda +\mu }{(1-\theta )(\lambda -\mu )}
    \Big(\theta \ell+(1-\theta )\dfrac{\lambda -\mu }{\lambda +\mu }\Big)
\Big(\theta k-(1-\theta )\dfrac{\lambda -\mu }{\lambda +\mu }\Big)
\right)f\nonumber\\
&+\left(1+\dfrac{\theta \ell}{1-\theta }\dfrac{\lambda +\mu }{\lambda-\mu } \right)g\,.
  \end{align}

When $\ell=0$ the last equation becomes
\begin{equation}\label{3,5.fid7}
\widetilde{g}=g-kf+(1-\theta )\left(\dfrac{\lambda +\mu }{\lambda -\mu }+k \right)f\,.
\end{equation}

\par\medskip
In the case $+-$, we get from (\ref{3.fid6}) and (\ref{1.fid7}),
\begin{equation}\label{4.fid7}
  \begin{split}
\widetilde{f}&=-\dfrac{\theta k-(1-\theta )\dfrac{\lambda +\mu
  }{\lambda -\mu }}{1-\theta }\, f+\dfrac{1}{1-\theta }\,g\\
&=\left(\dfrac{\lambda +\mu }{\lambda -\mu }-\dfrac{\theta k}{1-\theta }
\right)f
+\dfrac{1}{1-\theta }\,g\\
&=
\dfrac{1}{1-\theta }(g-kf)+\left(\dfrac{\lambda +\mu }{\lambda -\mu }+k\right)\,f\,,
  \end{split}
\end{equation}
\begin{equation}\label{5.fid7}
\widetilde{g}=\left(\dfrac{\big((1-\theta )\dfrac{\lambda +\mu }{\lambda-\mu }-\theta k\big)\big((1-\theta )\dfrac{\lambda +\mu }{\lambda -\mu}+\theta \ell \big)}{1-\theta }-\dfrac{(1-\theta )4\lambda \mu }{(\lambda
    -\mu )^2} \right)f
+\dfrac{\theta \ell +(1-\theta )\dfrac{\lambda +\mu }{\lambda -\mu}}{1-\theta }\,g.
\end{equation}
When $\ell =0$ the last equation becomes
  \begin{equation}\label{5,5.fid7}
    \widetilde{g}=\dfrac{\lambda +\mu }{\lambda -\mu }(g -kf)
    +(1-\theta )\left(1+k\dfrac{\lambda +\mu }{\lambda -\mu } \right)f\,.
  \end{equation}

The leading singularities at $1-\theta =0$ are in Cases $++$, $--$:
\begin{equation}\label{6.fid7}
  \begin{cases}
\widetilde{f}=\dfrac{1}{1-\theta }\dfrac{\lambda +\mu }{\lambda -\mu}\big(g-kf\big)+{\mathcal O}(1)f\\
\widetilde{g}=\dfrac{1}{1-\theta }\dfrac{\lambda +\mu }{\lambda -\mu
}\big(-\ell kf+\ell g\big)+{\mathcal O}(1)f+{\mathcal O}(1)g
  \end{cases}
\end{equation}
and in Case $+-$:
\begin{equation}\label{7.fid7}
  \begin{cases}
\widetilde{f}=\dfrac{1}{1-\theta }(-kf+g)+{\mathcal O}(1)f\\
\widetilde{g}=\dfrac{1}{1-\theta }(-\ell kf+\ell g)+{\mathcal O}(1)f+{\mathcal O}(1)g
  \end{cases}
\end{equation}

Notice that
$$
\dfrac{\theta }{1-\theta }=\dfrac{1}{1-\theta }-1,\hbox{ so }\partial
_\theta \left(\dfrac{\theta }{1-\theta } \right)=\dfrac{1}{(1-\theta )^2}.
$$

We compute the deformation field of the family $\Gamma (\theta )$ in
the coordinates $(f,\widetilde{f};g,\widetilde{g})$ in (\ref{1.fid4})
where $\Gamma (\theta )$ is given in (\ref{5.fid4}),
\begin{equation}\label{1.mod1}
\begin{pmatrix}g\\ \widetilde{g}\end{pmatrix}=K^\theta
\begin{pmatrix}f\\ \widetilde{f}
\end{pmatrix}.
\end{equation}
Writing
\begin{equation}\label{2.mod1}
  K^\theta =\begin{pmatrix}k_{11}^\theta &k_{12}^\theta\\
  k_{21}^\theta& k_{22}^\theta
  \end{pmatrix},
\end{equation}
we notice that
\begin{equation}\label{2+.mod1}
  |k_{12}^\theta |,\, |k_{21}^\theta |\asymp 1-\theta
  \end{equation}
in all the cases $++$, $+-$, $--$. Our deformation field is given by
\begin{equation}\label{3.mod1}
\nu =\left((\partial _\theta k_{11}^\theta) f+(\partial _\theta
  k_{12}^\theta) \widetilde{f} \right)\dfrac{\partial }{\partial
  g}+
\left((\partial _\theta k_{21}^\theta) f+(\partial _\theta
  k_{22}^\theta) \widetilde{f} \right)\dfrac{\partial }{\partial
  \widetilde{g}}\,.
\end{equation}
More explicitly, by (\ref{Ktheta++}) in Cases $++$, $--$:
\begin{equation}\label{4.mod1}
\nu =\left(( k+\dfrac{\lambda -\mu }{\lambda +\mu }) f-\dfrac{\lambda -\mu
  }{\lambda +\mu }\widetilde{f} \right)\dfrac{\partial }{\partial
  g}+
\left(-\dfrac{4\lambda \mu }{\lambda ^2-\mu ^2}f+(\ell-\dfrac{\lambda
    -\mu }{\lambda +\mu }) \widetilde{f} \right)\dfrac{\partial }{\partial
  \widetilde{g}}
\end{equation}
and by (\ref{Ktheta+-}) in Case $+-$:
\begin{equation}\label{4,5.mod1}
\nu =\left((k+\dfrac{\lambda +\mu }{\lambda -\mu })f-\widetilde{f}
\right)\dfrac{\partial }{\partial g}+\left(\dfrac{4\lambda \mu
  }{(\lambda -\mu )^2}f+(\ell -\dfrac{\lambda +\mu }{\lambda -\mu })\widetilde{f}
\right)\dfrac{\partial }{\partial \widetilde{g}}.
\end{equation}

\par
By \eqref{3.le1} we have $I(a\chi ,\phi ;h)=I(0)$, where as in \cite[Section 3, $(3.26)$ and $(3.25)$]{KlSjZe26_01},
\begin{equation}\label{Sto.9}
I(\zeta,\theta):=I(\theta)= -\dfrac{1}{\pi}
\iint_{\Gamma (\theta)}
\dfrac{1}{\omega-\zeta} \, a(\omega,\widetilde
w;h)\,\chi(\omega,\widetilde\omega)\,
\e^{\frac{\mathrm{i}}{h}\phi(\omega,\widetilde \omega)
}\, \dfrac{\mathrm{d}\widetilde\omega\wedge \mathrm{d}\omega}{2\mathrm{i}}\,,
\end{equation}
and
\begin{equation}\label{Sto.8}
\dfrac{\mathrm{d}I}{\mathrm{d}\theta}
 =-\dfrac{1}{\pi}\iint_{\Gamma(\theta )}\nu(\theta ;\omega,\widetilde\omega)\mathord{\rfloor}  \mathrm{d}_{\omega,\tilde\omega}\left(\dfrac{1}{\omega-\zeta} \, a(\omega,\widetilde \omega;h)\,\chi(\omega,\widetilde\omega)\, \e^{\frac{\mathrm{i}}{h}\phi(\omega,\widetilde \omega)}\, \dfrac{\mathrm{d}\widetilde\omega\wedge \mathrm{d}\omega}{2\mathrm{i}}\right),
\end{equation}
for $0\le \theta <1$.

\par\medskip
As in \cite[Section 3, $(3.27)$]{KlSjZe26_01} we have
\begin{equation}\label{5.mod1}\begin{split}
&\mathrm{d}_{\omega,\tilde\omega} \left(\dfrac{1}
{\omega-\zeta}\, a(\omega,\widetilde
\omega;h)\,\chi(\omega,\widetilde\omega)\,
\e^{\frac{\mathrm{i}}{h}\phi(\omega,\widetilde \omega)}
\dfrac{\mathrm{d}\widetilde \omega\wedge
  \mathrm{d}\omega}{2\mathrm{i}}\right)\\
 =&\pi \delta_{\zeta}(\omega)\, a(\omega,\widetilde \omega;h)\,\chi(\omega,\widetilde\omega)\, \e^{\frac{\mathrm{i}}{h}\phi(\omega,\widetilde \omega) }\, \dfrac{\mathrm{d}\overline{\omega}\wedge \mathrm{d}\widetilde\omega\wedge \mathrm{d}\omega}{2\mathrm{i}}\\
&+\dfrac{1}{\omega-\zeta} \, a(\omega,\widetilde \omega;h)\,
\e^{\frac{\mathrm{i}}{h}\phi(\omega,\widetilde \omega) }\,\,
\mathrm{d}_{\omega,\widetilde\omega}\Big(
\chi(\omega,\widetilde\omega)\, \dfrac{\mathrm{d}\widetilde\omega\wedge
  \mathrm{d}\omega}{2\mathrm{i}}\Big)\\
=&\pi \delta_{\zeta}(\omega) \, a(\omega,\widetilde \omega;h)\,\chi(\omega,\widetilde\omega)\, \e^{\frac{\mathrm{i}}{h}\phi(\omega,\widetilde \omega) }\, \dfrac{\mathrm{d}\overline{\omega}\wedge \mathrm{d}\widetilde\omega\wedge \mathrm{d}\omega}{2\mathrm{i}}\\
    &+\dfrac{1}{\omega-\zeta} \, a(\omega,\widetilde \omega;h)\, \e^{\frac{\mathrm{i}}{h}\phi(\omega,\widetilde \omega) }\,\dfrac{\partial\chi}{\partial\overline{\omega}}(\omega,\widetilde\omega)\, \dfrac{\mathrm{d}\overline{\omega}\wedge \mathrm{d}\widetilde\omega\wedge \mathrm{d}\omega}{2\mathrm{i}}\\
    &+ \dfrac{1}{\omega-\zeta} \, a(\omega,\widetilde
    w;h)\, \e^{\frac{\mathrm{i}}{h}\phi(\omega,\widetilde \omega)
    }\,\dfrac{\partial \chi}{\partial
      \overline{\widetilde\omega}}(\omega,\widetilde\omega)\,
    \dfrac{\mathrm{d}\overline{\widetilde\omega}\wedge \mathrm{d}\widetilde\omega\wedge \mathrm{d}\omega}{2\mathrm{i}}.
  \end{split}
  \end{equation}

\noindent
Here we use that $a$ and $\phi$ are holomorphic.
Using this in (\ref{Sto.8}) and integrating from $0$ to $\theta $ gives

\medskip
\begin{equation}\label{6.mod1}
 \begin{split}
  I(0)=&I(\theta )+\int_0^\theta \mathrm{d}\widetilde{\theta }
\,\,  \dfrac{1}{\pi }\iint_{\Gamma (\widetilde{\theta })}\nu (\widetilde \theta
  ;\omega ,\widetilde{\omega })\rfloor \mathrm{d}_{\omega ,\widetilde{\omega }}
  \left(\dfrac{1}
{\omega-\zeta}\, a(\omega,\widetilde
\omega;h)\,\chi(\omega,\widetilde\omega)\,
\e^{\frac{\mathrm{i}}{h}\phi(\omega,\widetilde \omega)}
\dfrac{\mathrm{d}\widetilde \omega\wedge
  \mathrm{d}\omega}{2\mathrm{i}}\right)\\
=:&\mathrm{I}(\zeta ,\theta )+\mathrm{II}(\zeta ,\theta )+\mathrm{III}(\zeta ,\theta )\,,  
 \end{split}
\end{equation}

where
\begin{equation}\label{7.mod1}
\mathrm{I}(\zeta,\theta):=I(\theta)= -\dfrac{1}{\pi}
\iint_{\Gamma (\theta)}
\dfrac{1}{\omega-\zeta} \, a(\omega,\widetilde
w;h)\,\chi(\omega,\widetilde\omega)\,
\e^{\frac{\mathrm{i}}{h}\phi(\omega,\widetilde \omega)
}\, \dfrac{\mathrm{d}\widetilde\omega\wedge \mathrm{d}\omega}{2\mathrm{i}}\,,
\end{equation}
\begin{equation}\label{8.mod1}
\begin{split}
  \mathrm{II}(\zeta ,\theta )=
  \int_0^\theta \mathrm{d}\widetilde{\theta }\int_{\Gamma (\widetilde{\theta })}
  \delta _{\zeta }(\omega )a(\omega ,\widetilde{\omega };h)\chi
  (\omega ,\widetilde{\omega })\e^{\frac{\rmi}{h}\phi (\omega,
    \widetilde{\omega })}\nu (\widetilde{\theta },\omega
  ,\widetilde{\omega }) \rfloor \dfrac{\mathrm{d}\overline{\omega }\wedge
    \mathrm{d}\widetilde{\omega }\wedge \mathrm{d}\omega }{2\rmi}
\end{split}
\end{equation}
and
\begin{equation}\label{9.mod1}
\begin{split}
  \mathrm{III}(\zeta ,\theta )=
  \int_0^\theta \hskip-3pt\mathrm{d}\widetilde{\theta}\hskip-3pt\int_{\Gamma (\widetilde{\theta })}
  \dfrac{1}{\omega -\zeta }a(\omega ,\widetilde{\omega };h)\e^{\frac{\rmi}{h}\phi (\omega,
    \widetilde{\omega })} \nu (\widetilde{\theta },\omega
  ,\widetilde{\omega }) \rfloor \mathrm{d}_{\omega ,\widetilde{\omega }}
    \Big(\chi (\omega ,\widetilde{\omega })
    \dfrac{\mathrm{d}\widetilde{\omega }\wedge \mathrm{d}\omega }{2\rmi}\Big)\,.
\end{split}
\end{equation}

\medskip
We express these quantities in the $(f,\widetilde{f})$
coordinates. From (\ref{fgs++}), (\ref{fgs+-}), (\ref{fgs--}), (\ref{1.fid2}) we obtain the following formulas and properties for the "Lebesgue" measure on
the complex plane $\Gamma(\theta)$ in the three cases $++, --$ and $+-$ examined below.

\par\medskip\noindent
\textbf{In Case $++$}, we get:
\begin{equation}\label{2.mod2}\begin{split}
    \dfrac{\mathrm{d}\widetilde{\omega }\wedge \mathrm{d}\omega}{2\rmi}
    =
    \dfrac{1}{2\rmi}&\big(\mathrm{d}\widetilde{s}_+\wedge
      \mathrm{d}s_-+\mathrm{d}\widetilde{s}_-\wedge \mathrm{d}s_+
    \big)+\frac{1}{2}\big(\mathrm{d}\widetilde{s}_+\wedge \mathrm{d}s_+ -
      \mathrm{d}\widetilde{s}_-\wedge \mathrm{d}s_- \big)\\
    =\dfrac{1}{2\rmi}&\Big(
\big(\mathrm{d}\widetilde{f}-\dfrac{\lambda +\mu }{\lambda -\mu }\mathrm{d}g\big)\wedge \mathrm{d}f
+
\big(\mathrm{d}\widetilde{g}-\dfrac{\lambda +\mu }{\lambda -\mu }\mathrm{d}f\big)\wedge \mathrm{d}g
\Big)\\
&+\frac{1}{2}\Big(
\big(\mathrm{d}\widetilde{f}-\dfrac{\lambda +\mu }{\lambda -\mu }\mathrm{d}g\big)\wedge \mathrm{d}g
-
\big(\mathrm{d}\widetilde{g}-\dfrac{\lambda +\mu }{\lambda -\mu }\mathrm{d}f\big)\wedge \mathrm{d}f
\Big)\\
=\dfrac{1}{2\rmi}&\Big(\mathrm{d}\widetilde{f}\wedge \mathrm{d}f +\mathrm{d}\widetilde{g}\wedge \mathrm{d}g
\Big)+\frac{1}{2}
\Big(\mathrm{d}\widetilde{f}\wedge \mathrm{d}g-\mathrm{d}\widetilde{g}\wedge \mathrm{d}f \Big)\,.
\end{split}\end{equation}
Using (\ref{1.mod1}), (\ref{2.mod1}), we get with
$k_{j,l}=k_{j,l}^\theta$:
\begin{equation*}
  \begin{split}
\dfrac{{\mathrm{d}\widetilde{\omega }\wedge \mathrm{d}\omega }}{2\rmi}{_\big\vert}_{\Gamma
  (\theta )} =\dfrac{1}{2\rmi}&\Big(\mathrm{d}\widetilde{f}\wedge \mathrm{d}f +\big(k_{21
  }\mathrm{d}f+k_{22}\mathrm{d}\widetilde{f} \, \big)\wedge
  \big(k_{11} \mathrm{d}f +k_{12}\mathrm{d}\widetilde{f}\,\big)\Big)\\
+&\frac{1}{2}\Big(\mathrm{d}\widetilde{f}\wedge k_{11}\mathrm{d}f -k_{22}\mathrm{d}\widetilde{f}\wedge \mathrm{d}f
\Big)\\
=\dfrac{1}{2\rmi}&\Big( \mathrm{d}\widetilde{f}\wedge \mathrm{d}f +\big(k_{22}k_{11}
  -k_{21}k_{12}\big)\mathrm{d}\widetilde{f}\wedge \mathrm{d}f \Big)
+\frac{1}{2}\big(k_{11}-k_{22}\big)\mathrm{d}\widetilde{f}\wedge \mathrm{d}f\,,
  \end{split}
\end{equation*}
\begin{equation}\label{3.mod2++}
\dfrac{{\mathrm{d}\widetilde{\omega }\wedge \mathrm{d}\omega }}{2\rmi}{_\big\vert}_{\Gamma
  (\theta )} =\Big(\frac{1}{2}\big(k^\theta _{22} - k^\theta _{11}\big)
+\dfrac{\rmi}{2}\big(1+\det K^\theta\big)
\Big)\mathrm{d}f \wedge \mathrm{d}\widetilde{f}\,.
\end{equation}

Here $f$, $\widetilde{f}$, $K^\theta $ are real. When $\theta =0$ we
get from (\ref{Ktheta++}),
$$
\det K^0=\det \begin{pmatrix}-\dfrac{\lambda -\mu }{\lambda +\mu }
  &\dfrac{\lambda -\mu }{\lambda +\mu }\\ \dfrac{4\lambda \mu }{\lambda
    ^2-\mu ^2} & \dfrac{\lambda -\mu }{\lambda +\mu }
    \end{pmatrix}
=-\dfrac{(\lambda -\mu )^2}{(\lambda +\mu )^2}-\dfrac{4\lambda \mu
}{(\lambda +\mu )^2}=-\dfrac{(\lambda +\mu )^2}{(\lambda +\mu )^2}=-1\,,
$$
\begin{equation}\label{1.rem1}
1+\det K^0=0
\end{equation}
and then
\begin{equation}\label{2.rem1++}
\dfrac{{\mathrm{d}\widetilde{\omega }\wedge \mathrm{d}\omega }}{2\rmi}{_\big\vert}_{\Gamma(0)}=\dfrac{\lambda -\mu }{\lambda +\mu }\, \mathrm{d}f \wedge  \mathrm{d}\widetilde{f}\,.
\end{equation}
Here the RHS can be identified with the Lebesgue measure on $\Gamma(0)\simeq\mathbb{C}_\omega$ by Remark \ref{Leb}, so $\mathrm{d}f\wedge \mathrm{d}\widetilde f$ can be identified with a positive density on $\Gamma(0)$ and hence on $\Gamma(\theta)$, $0\leq \theta<1$.

\par
For $0\le \theta \le 1 $ we have
\begin{equation}\label{k22-k11++}
k^\theta _{22}-k^\theta _{11}=\theta (\ell -k)+2(1-\theta
)\dfrac{\lambda -\mu }{\lambda +\mu }
\end{equation}
and
\begin{equation}\label{detk++}
\begin{split}
-\det K^\theta &= \left((1-\theta )\dfrac{\lambda -\mu }{\lambda +\mu
  }-\theta k \right)
\left((1-\theta )\dfrac{\lambda -\mu }{\lambda +\mu
  }+\theta \ell \right)+(1-\theta )^2\dfrac{4\lambda \mu }{(\lambda
  +\mu )^2}\\
&=(1-\theta )^2\left(\dfrac{(\lambda -\mu )^2}{(\lambda +\mu
    )^2}+\dfrac{4\lambda \mu }{(\lambda +\mu )^2} \right)
+\theta (1-\theta )(\ell -k)\dfrac{\lambda -\mu }{\lambda +\mu }-\theta
^2k\ell\\
&=(1-\theta )^2
+\theta (1-\theta )(\ell -k)\dfrac{\lambda -\mu }{\lambda +\mu }-\theta
^2k\ell
\\
&<(1-\theta )^2+2\theta (1-\theta )+\theta ^2=1\,,
\end{split}
\end{equation}
so
\begin{equation}\label{3.rem1}
1+\det K^\theta >0\quad \hbox{ for all }\, \, \theta\in]0,1]\,.
\end{equation}
(\ref{3.mod2++}) now implies that for $0<\theta \le 1$,
\begin{equation}\label{4.rem1}
\dfrac{{\mathrm{d}\widetilde{\omega }\wedge \mathrm{d}\omega }}{2\rmi}{_\big\vert}_{\Gamma
  (\theta )}=\kappa (\theta) \, \mathrm{d}f \wedge \mathrm{d}\widetilde{f},\hbox{ where }\Im
\kappa (\theta )>0\,.
\end{equation}
More explicitly,
\begin{equation}\label{kappa++}
\kappa (\theta )=(1-\theta)\dfrac{\lambda -\mu }{\lambda +\mu
}+\dfrac{\theta }{2}(\ell - k)+\dfrac{\rmi}{2}\Big(1-(1-\theta )^2+\theta (1-\theta )(k-\ell)\dfrac{\lambda -\mu }{\lambda +\mu }+\theta^2k\ell\Big)\,.
\end{equation}

\par\bigskip\noindent
\textbf{In Case $--$}, we get:
\begin{equation}\label{2.mod2--}\begin{split}
    \dfrac{\mathrm{d}\widetilde{\omega }\wedge \mathrm{d}\omega}{2\rmi}=&
    \dfrac{1}{2\rmi}\big(\mathrm{d}\widetilde{s}_+\wedge
      \mathrm{d}s_-+\mathrm{d}\widetilde{s}_-\wedge \mathrm{d}s_+\big)+\frac{1}{2}\big(\mathrm{d}\widetilde{s}_+\wedge \mathrm{d}s_+ -
      \mathrm{d}\widetilde{s}_-\wedge \mathrm{d}s_- \big)\\
    =&\dfrac{1}{2\rmi}\Big(
\big(\mathrm{d}\widetilde{f}-\dfrac{\lambda +\mu }{\lambda -\mu }\mathrm{d}g\big)\wedge \mathrm{d}f
+
\big(d\widetilde{g}-\dfrac{\lambda +\mu }{\lambda -\mu }\mathrm{d}f\big)\wedge \mathrm{d}g
\Big)\\
&+\frac{1}{2}\Big(
-\big(\mathrm{d}\widetilde{f}-\dfrac{\lambda +\mu }{\lambda -\mu }\mathrm{d}g\big)\wedge \mathrm{d}g
+\big(\mathrm{d}\widetilde{g}-\dfrac{\lambda +\mu }{\lambda -\mu }\mathrm{d}f\big)\wedge \mathrm{d}f\Big)\\
=&
\dfrac{1}{2\rmi}\Big(\mathrm{d}\widetilde{f}\wedge \mathrm{d}f +\mathrm{d} \widetilde{g}\wedge \mathrm{d}g
\Big)+\frac{1}{2}
\Big(-\mathrm{d}\widetilde{f}\wedge \mathrm{d}g+\mathrm{d}\widetilde{g}\wedge \mathrm{d}f \Big)\,.
\end{split}
\end{equation}

From (\ref{1.mod1}) and (\ref{2.mod1}), and writing
$k_{j,l}^\theta=k_{j,l}$, we obtain:
\begin{equation*}
  \begin{split}
\dfrac{{\mathrm{d}\widetilde{\omega }\wedge \mathrm{d}\omega }}{2\rmi}{_\big\vert}_{\Gamma
  (\theta )} =&\dfrac{1}{2\rmi}\Big(\mathrm{d}\widetilde{f}\wedge \mathrm{d}f +\big(k_{21
  }\mathrm{d}f+k_{22}\mathrm{d}\widetilde{f}\,\big)\wedge
  \big(k_{11} \mathrm{d}f +k_{12}\mathrm{d}\widetilde{f}\,\big)\Big)\\
&+\frac{1}{2}\Big(-\mathrm{d}\widetilde{f}\wedge k_{11} \mathrm{d}f +k_{22}\mathrm{d}\widetilde{f}\wedge \mathrm{d}f
\Big)\\
=& \dfrac{1}{2\rmi}\Big( \mathrm{d}\widetilde{f}\wedge \mathrm{d}f +\big(k_{22}k_{11}
  -k_{21}k_{12}\big)\mathrm{d}\widetilde{f}\wedge \mathrm{d}f \Big)
+\frac{1}{2}\big(-k_{11}+k_{22}\big)\mathrm{d}\widetilde{f}\wedge \mathrm{d}f\,,
  \end{split}
\end{equation*}
\begin{equation}\label{3.mod2--}
\dfrac{{\mathrm{d}\widetilde{\omega }\wedge \mathrm{d}\omega }}{2\rmi}{_\big\vert}_{\Gamma
  (\theta )} =\Big(\frac{1}{2}\big(k^\theta _{11} - k^\theta _{22}\big)
+\dfrac{\rmi}{2}\big(1+\det K^\theta\big)
\Big)\mathrm{d}f \wedge \mathrm{d}\widetilde{f}\,,
\end{equation}
where $K^\theta $ is formally the same as in Case $++$ and as in that case, we get (\ref{1.rem1}), (\ref{3.rem1}),
$$
1+\det K^\theta \ \begin{cases}=0 \, \hbox{ for } \theta =0\\
>0 \, \hbox{ for } 0<\theta \le 1
\end{cases}\,
$$
and (\ref{4.rem1}) holds, where now
\begin{equation}\label{kappa--}
  \kappa (\theta )=
  -(1-\theta )\dfrac{\lambda -\mu }{\lambda +\mu
}-\dfrac{\theta }{2}(\ell - k)+\dfrac{\rmi}{2}\Big(1-(1-\theta )^2+\theta (1-\theta )(k-\ell)\dfrac{\lambda -\mu }{\lambda +\mu }+\theta^2k\ell\Big)\,.
\end{equation}
We have $k_{11}^0-k_{22}^0=0$, hence by \eqref{3.mod2--}
\begin{equation}\label{2.rem1--}
\dfrac{{\mathrm{d}\widetilde{\omega }\wedge \mathrm{d}\omega }}{2\rmi}=-\frac{\lambda-\mu}{\lambda+\mu} \mathrm{d}f \wedge \mathrm{d}\widetilde{f}\quad \mathrm{on} \,\, \Gamma(0)\,,
\end{equation}
so $\mathrm{d}f \wedge \mathrm{d}\widetilde{f}<0$ on $\Gamma(0)$ and more generally on $\Gamma(\theta)$, 
$0\leq \theta<1$.

 \par\medskip\noindent
\textbf{In Case $+-$}, using (\ref{fgs+-}) we get on $\Gamma
(\theta)$,
\begin{equation}\label{2.mod2+-}\begin{split}
    \dfrac{\mathrm{d}\widetilde{\omega }\wedge \mathrm{d}\omega}{2\rmi}=&
    \dfrac{1}{2\rmi}\big(\mathrm{d}\widetilde{s}_+\wedge
      \mathrm{d}s_-+\mathrm{d}\widetilde{s}_-\wedge \mathrm{d}s_+
    \big)+\frac{1}{2}\big(\mathrm{d}\widetilde{s}_+\wedge \mathrm{d}s_+ -
      \mathrm{d}\widetilde{s}_-\wedge \mathrm{d}s_- \big)\\
    =&\dfrac{1}{2\rmi}\Big(\big(\mathrm{d}\widetilde{f}-\dfrac{\lambda +\mu }{\lambda
        -\mu }\mathrm{d}f\big)\wedge \mathrm{d}g+
\big(\mathrm{d}\widetilde{g}-\dfrac{\lambda +\mu }{\lambda
        -\mu }\mathrm{d}g)\wedge \mathrm{d}f\big)
    \Big)\\ &+
    \frac{1}{2}\Big(\big(\mathrm{d}\widetilde{f}-\dfrac{\lambda +\mu }{\lambda-\mu }\mathrm{d}f\big)\wedge \mathrm{d}f -\big(\mathrm{d}\widetilde{g}-\dfrac{\lambda +\mu
      }{\lambda -\mu }\mathrm{d}g\big)\wedge \mathrm{d}g  \Big)
      \\ =&
    \dfrac{1}{2\rmi}\Big(\mathrm{d}\widetilde{f}\wedge \mathrm{d}g+\mathrm{d}\widetilde{g}\wedge \mathrm{d}f\Big)+
    \frac{1}{2}\Big(\mathrm{d}\widetilde{f}\wedge \mathrm{d}f -\mathrm{d}\widetilde{g}\wedge \mathrm{d}g
    \Big)\,.
    \end{split}
    \end{equation}
    Then,
   \begin{equation}\label{3.mod2+-}
   \begin{split} 
 \dfrac{{\mathrm{d}\widetilde{\omega }\wedge \mathrm{d}\omega }}{2\rmi}{_\big\vert}_{\Gamma
  (\theta )}   =&\dfrac{1}{2\rmi}\Big(k_{11}^\theta\mathrm{d}\widetilde{f}\wedge \mathrm{d}f +
      k_{22}^\theta\mathrm{d}\widetilde{f}\wedge \mathrm{d}f
    \Big)\\
    &+\frac{1}{2}\Big(\mathrm{d}\widetilde{f}\wedge \mathrm{d}f -\big(k_{21}^\theta\mathrm{d}f
    +k_{22}^\theta\mathrm{d}\widetilde{f}\,\big)\wedge \big(k_{11}^\theta
    \mathrm{d}f+k_{12}^\theta\mathrm{d}\widetilde{f}\,\big)\Big)
  \\
  =& \Big(\dfrac{1}{2\rmi}\big(k_{11}^\theta+k_{22}^\theta\big)+\frac{1}{2}\big(1-\det K^\theta\big)
  \Big)\mathrm{d}\widetilde{f}\wedge \mathrm{d}f \\
  =&:\kappa  (\theta)\, \mathrm{d}f\wedge \mathrm{d}\widetilde{f}\,.
\end{split}
\end{equation}

\par\noindent
By (\ref{Ktheta+-}),
\begin{equation}\label{k11+k22+-}
k_{11}+k_{22}=\theta (k+\ell)
\end{equation}
and
\begin{equation}\label{detk+-}
\begin{split}
  \det K^\theta 
  =&\Big(\theta k-(1-\theta )\dfrac{\lambda +\mu }{\lambda -\mu }\Big)\Big(\theta
  \ell +(1-\theta )\dfrac{\lambda +\mu }{\lambda -\mu }\Big)+(1-\theta
  )^2\dfrac{4\lambda \mu }{(\lambda -\mu )^2}\\
=&\theta ^2k\ell +\theta (1-\theta ) (k-\ell )\dfrac{\lambda +\mu
  }{\lambda -\mu }-(1-\theta ^2)\Big(\big(\dfrac{\lambda +\mu
      }{\lambda -\mu } \big)^2-\dfrac{4\lambda \mu }{(\lambda -\mu)^2}\Big)
  \\
=&\theta ^2k\ell +\theta (1-\theta ) (k-\ell )\dfrac{\lambda +\mu
  }{\lambda -\mu }-(1-\theta ^2)\,.
\end{split}
\end{equation}
Using that $|k|,\,|\ell |<1$, $|\lambda +\mu |/|\lambda -\mu |<1$,
we see that
\begin{equation}\label{1-detK}
  1-\det K^\theta \ \begin{cases} = 2  &\hbox{ when } \, \theta =0\\
>2(1-\theta ) &\hbox{ when } \, 0<\theta \le 1
  \end{cases}\,,
\end{equation}
hence
\begin{equation}\label{kappa_est+-}
  \Re \kappa (\theta )\begin{cases}=-1 &\hbox{ when } \, \theta =0\\
  <-(1-\theta ) &\hbox{ when } \, 0<\theta \le 1\end{cases}.
\end{equation}
More explicitly,
\begin{equation}\label{kappa+-}
\kappa (\theta )=\frac{1}{2}\Big(-1+\theta ^2k\ell +\theta (1-\theta)(k-\ell )\dfrac{\lambda +\mu }{\lambda -\mu }-(1-\theta ^2)\Big)+\dfrac{\rmi}{2}\theta (k+\ell)\,.
\end{equation}
Since $\kappa (0)=-1<0$ we will treat $\mathrm{d}f\wedge \mathrm{d}\widetilde{f}$ as
negative density on $\Gamma(0)$ and more generally on $\Gamma(\theta)$, $0\leq \theta <1$.

\par\medskip
In the following we shall study $\mathrm{I}(\zeta,\theta)$, $\mathrm{II}(\zeta,\theta)$,
$\mathrm{III}(\zeta,\theta)$. Recall the definition of $\Gamma (1)$ in and around
(\ref{2,5.fid3}), and that of $\Gamma(\theta)$ in \eqref{5.fid4}.

\par\medskip\noindent
By (\ref{2,5.fid3}),
\begin{equation}\label{0.mod3}
\mathrm{dist}(\omega ,\e^{\rmi\theta _0}{\mathbb R})\le {\mathcal O}\big(1-\theta
\big)\Big(|\omega |+|\widetilde{\omega }| \Big),\quad (\omega
,\widetilde{\omega })\in \Gamma (\theta)\,.
\end{equation}

We assume from now on that $\zeta \ne 0$ and that
\begin{equation}\label{01.mod3}
\zeta \hbox{ does not belong to a fixed conic neighborhood of
} \e^{\rmi\theta_0}\dot{{\mathbb R}} \hbox{ in }\dot{{\mathbb C}}\,. 
\end{equation}
In other words, we assume that
$$
\mathrm{dist}(\zeta ,\e^{\rmi\theta _0}{\mathbb R})\ge \dfrac{|\zeta |}{{\mathcal
    O}(1)}\,.
$$
Then for $(\omega ,\widetilde{\omega } )\in \Gamma (\theta )$ we have
$$
|\omega -\zeta |\ge \mathrm{dist} (\zeta ,\e^{\rmi\theta _0}\mathbb{R})-\mathrm{dist}(\omega , \e^{\rmi\theta _0}{\mathbb R})\ge \dfrac{|\zeta|}{{\mathcal O}(1)}-{\mathcal O}(1-\theta )\big(|\omega
    |+|\widetilde{\omega }| \big)
$$
  and assuming that $(\omega ,\widetilde{\omega })={\mathcal O}(1)$ (as
  will be the case when $(\omega ,\widetilde{\omega })\in
  \mathrm{supp}\chi $) we get
  $$
|\omega -\zeta |\ge \dfrac{|\zeta |}{{\mathcal O}(1)}-{\mathcal O}(1-\theta )\,,
$$
hence
\begin{equation}\label{1.mod3,5}
\dfrac{1}{\omega -\zeta }=\dfrac{{\mathcal O}(1)}{|\zeta |} \, \hbox{ when
} \, 1-\theta \le \dfrac{|\zeta |}{{\mathcal O}(1)}\,.
\end{equation}

We can  therefore pass to the limit $\theta =1$ in the
integral (\ref{Sto.9}) for $\mathrm{I}(\zeta ,\theta )=I(\theta )$:
$\mathrm{I}(\zeta ,\theta )\to \mathrm{I}(\zeta ,1)$ when $\theta \to
1$ and the integral remains finite.

\par \medskip
The same remark applies to the factor $(\omega-\zeta )^{-1}$ in
(\ref{9.mod1}) when $0\le 1-\widetilde{\theta }\ll 1$, and using also
(\ref{6.fid6}), we see that $\mathrm{III}(\zeta ,\theta )  \to
\mathrm{III}(\zeta ,1)$, when $\theta \to 1$, where the integral in
(\ref{9.mod1}) remains well defined and finite for $\theta =1$.

\par\medskip 
In (\ref{8.mod1}) we need to use $\delta _\zeta (\omega )$ and
recall that it satisfies
\begin{equation}\label{1.mod3}
\iint_{\Gamma (\theta ) }\delta _\zeta (\omega ) \psi (\omega)\dfrac{\mathrm{d}\overline{\omega }\wedge \mathrm{d}\omega
}{2\rmi}=\psi  (\zeta ),\quad  \forall \psi \in C_0^\infty(\mathbb{C})\,. 
\end{equation}
Here we identify functions $\psi (\omega )$ on ${\mathbb C}_\omega $ and
$\psi (\omega ,\widetilde{\omega })$ on $\Gamma (\theta )$ by means of
the diffeomorphism $\Gamma (\theta )\ni (\omega ,\widetilde{\omega
})\longmapsto \omega \in {\mathbb C}_\omega $, and correspondingly $\psi
(\zeta )$  with $\psi (\zeta ,\widetilde{\zeta })$ when $(\zeta
,\widetilde{\zeta })\in \Gamma (\theta )$.

\par\medskip 
Using (\ref{1.fid2}) and (\ref{1.fid4}), we obtain the following formula for the Lebesgue measure on the complex plane in the three cases $++, --$ and $+-$.
\begin{equation*}
 \begin{aligned}
\dfrac{\mathrm{d}\overline{\omega }\wedge \mathrm{d}\omega}{2\rmi}
&=\dfrac{1}{2\rmi}\Big(\e^{-\rmi\pi /4}\mathrm{d}s_++\e^{\rmi\pi /4}\mathrm{d}s_- \Big)
\wedge
\Big(\e^{\rmi\pi /4}\mathrm{d}s_++\e^{-\rmi\pi /4}\mathrm{d}s_- \Big)\\
&=\dfrac{1}{2\rmi}\Big(-\rmi \mathrm{d}s_+\wedge \mathrm{d}s_-+\rmi
\mathrm{d}s_-\wedge \mathrm{d}s_+\Big)\\
&=\mathrm{d}s_-\wedge \mathrm{d}s_+\\
&=\begin{cases}
  \mathrm{d}f\wedge \mathrm{d}g \,\,\, \hbox{ in Case }++\\
  \mathrm{d}g\wedge \mathrm{d}f \,\,\, \hbox{ in Case }+-\\
  \mathrm{d}g\wedge \mathrm{d}f \,\,\, \hbox{ in Case }--
\end{cases}\,.
\end{aligned}
\end{equation*}

Then by (\ref{2.mod1}) we have on $\Gamma (\theta )$,
\begin{equation}\label{2.mod3}
\dfrac{\mathrm{d}\overline{\omega }\wedge \mathrm{d}\omega}{2\rmi}
=\begin{cases}
  k_{12}^\theta \, \mathrm{d}f\wedge \mathrm{d}\widetilde{f} \ &\hbox{ in Case }++\\
  -k^\theta _{12} \, \mathrm{d}f\wedge \mathrm{d}\widetilde{f} \ &\hbox{ in Cases}+-,\, --
\end{cases}\,,
\end{equation}
hence
\begin{equation}\label{3.mod3}
\iint_{\Gamma (\theta )}\delta _\zeta (\omega )\psi (\omega ) \, 
\mathrm{d}f\wedge \mathrm{d}\widetilde{f}=
\begin{cases}\dfrac{\psi (\zeta )}{k_{12}^\theta} \
  &\hbox{ in Case }++\\
  -\dfrac{\psi (\zeta )}{k_{12}^\theta}
\  &\hbox{ in Cases }+-,\, --
  \end{cases}\,,
\end{equation}
where by (\ref{Ktheta++}), (\ref{Ktheta+-}), (\ref{Ktheta--})
$$
k_{12}^\theta =\begin{cases}(1-\theta )\dfrac{\lambda -\mu
}{\lambda +\mu }\asymp 1-\theta \ &\hbox{ in Cases }++,\, --\\
\hskip15pt 1-\theta \ & \hbox{ in Case }+-
\end{cases}.
$$

\par 
Using (\ref{2.mod2}), (\ref{2.mod2--}), (\ref{2.mod2+-}), we have
$$
\mathrm{d}\overline{\omega }\wedge \mathrm{d}\widetilde{\omega }\wedge \mathrm{d}\omega
=\mathrm{d}\overline{\omega }\wedge\begin{cases}
\big( \mathrm{d}\widetilde{f}\wedge
  \mathrm{d}f+\mathrm{d} \,\widetilde{g}\wedge \mathrm{d}g +\rmi \mathrm{d}\widetilde{f}\wedge \mathrm{d}g
  -\rmi \mathrm{d}\,\widetilde{g}\wedge \mathrm{d}f \big) \ &\hbox{ in Case }\,++\\
\big(\mathrm{d}\widetilde{f}\wedge \mathrm{d}f+\mathrm{d}\widetilde{g}\wedge \mathrm{d}g-\rmi\mathrm{d}\widetilde{f}\wedge
\mathrm{d}g+\rmi\mathrm{d}\widetilde{g}\wedge \mathrm{d}f\big) \ &\hbox{ in Case }\,--\\
\big(\mathrm{d}\widetilde{f}\wedge \mathrm{d}g+\mathrm{d}\widetilde{g}\wedge \mathrm{d}f
+\rmi\mathrm{d}\widetilde{f}\wedge \mathrm{d}f - \rmi\mathrm{d}\widetilde{g}\wedge \mathrm{d}g\big) \ &\hbox{ in Case }\,+-
\end{cases}\,,
$$
where by (\ref{1.fid2}), $\mathrm{d}\overline{\omega }=\e^{-\rmi\pi
  /4}\mathrm{d}s_++\e^{\rmi\pi /4}\mathrm{d}s_-$ and by (\ref{fgs++}), (\ref{fgs+-}), (\ref{fgs--}),
$$
\mathrm{d}\overline{\omega }=
\begin{cases}
\e^{-\rmi\pi /4}\mathrm{d}g+\e^{\rmi\pi /4}\mathrm{d}f \ &\hbox{ in
    Case}++\\
\e^{-\rmi\pi /4}\mathrm{d}f+\e^{\rmi\pi /4}\mathrm{d}g \ &\hbox{ in
  Cases} +-\hbox{ and }--\\
  \end{cases}\,.
$$
So, the expressions for $\mathrm{d}\overline{\omega }\wedge \mathrm{d}\widetilde{\omega }\wedge \mathrm{d}\omega$  in the three cases are as follows:

\par\smallskip\noindent
\textbf{In Case} $++$: The 3-form $\mathrm{d}\overline{\omega }\wedge \mathrm{d}\widetilde{\omega }\wedge \mathrm{d}\omega$ is equal to 
\[
\begin{split}
=&\big(\e^{-\rmi\pi /4}\mathrm{d}g+\e^{\rmi\pi /4}\mathrm{d}f\big)\wedge
  \Big( \mathrm{d}\widetilde{f}\wedge
  \mathrm{d}f+\mathrm{d}\widetilde{g}\wedge \mathrm{d}g +\rmi\mathrm{d}\widetilde{f}\wedge \mathrm{d}g
  -\rmi\mathrm{d}\widetilde{g}\wedge \mathrm{d}f \Big)\\
=&\e^{-\rmi\pi /4}\mathrm{d}g\wedge \mathrm{d}\widetilde{f}\wedge \mathrm{d}f -\rmi\e^{-\rmi\pi /4}dg\wedge
\mathrm{d}\widetilde{g} \wedge \mathrm{d}f
+\e^{\rmi\pi /4}\mathrm{d}f\wedge \mathrm{d}\widetilde{g}\wedge \mathrm{d}g + \rmi\e^{\rmi\pi /4}\mathrm{d}f\wedge
\mathrm{d}\widetilde{f}\wedge \mathrm{d}g\\
=&\e^{-\rmi\pi /4}\mathrm{d}g\wedge \mathrm{d}\widetilde{f}\wedge \mathrm{d}f -\rmi\e^{\rmi\pi /4}\mathrm{d}g\wedge
\mathrm{d}\widetilde{f}\wedge \mathrm{d}f
-\rmi\e^{-\rmi\pi /4}\mathrm{d}g\wedge \mathrm{d}\widetilde{g}\wedge \mathrm{d}f-\e^{\rmi\pi /4}\mathrm{d}g\wedge
\mathrm{d}\widetilde{g}\wedge \mathrm{d}f\\
=&-2\rmi\e^{\rmi\pi /4}\mathrm{d}g\wedge \mathrm{d}\widetilde{f}\wedge \mathrm{d}f - 2\e^{\rmi\pi /4}\mathrm{d}g\wedge
\mathrm{d}\widetilde{g}\wedge \mathrm{d}f\\
=&2\e^{\rmi\pi /4}\Big(\rmi\mathrm{d}\widetilde{f}\wedge \mathrm{d}g\wedge \mathrm{d}f+\mathrm{d}\widetilde{g}\wedge \mathrm{d}g \wedge \mathrm{d}f \Big)\\
=&2\Big(\e^{-\rmi\pi /4} \mathrm{d}g \wedge \mathrm{d}\widetilde{f}  \wedge\mathrm{d} f +\e^{\rmi\pi /4} \mathrm{d}\widetilde{g}\wedge \mathrm{d}g\wedge \mathrm{d}f\Big)\,. 
\end{split}
\]
\par\smallskip\noindent
\textbf{In Case} $--$: The 3-form $\mathrm{d}\overline{\omega }\wedge \mathrm{d}\widetilde{\omega }\wedge \mathrm{d}\omega$ is equal to 
\[
\begin{split}
=&\big(\e^{-\rmi\pi /4}\mathrm{d}f+\e^{\rmi\pi /4}\mathrm{d}g\big)\wedge
  \Big(\mathrm{d}\widetilde{f}\wedge
  \mathrm{d}f+\mathrm{d}\widetilde{g}\wedge \mathrm{d}g -\rmi\mathrm{d}\widetilde{f}\wedge \mathrm{d}g
  +\rmi\mathrm{d}\widetilde{g}\wedge \mathrm{d}f \Big)\\
=&\e^{-\rmi\pi /4}\mathrm{d}f\wedge \mathrm{d}\widetilde{g}\wedge \mathrm{d}g-\rmi\e^{-\rmi\pi /4}\mathrm{d}f\wedge
  \mathrm{d}\widetilde{f} \wedge \mathrm{d}g+\e^{\rmi\pi /4} \mathrm{d}g\wedge \mathrm{d}\widetilde{f}\wedge
  \mathrm{d}f +\rmi\e^{\rmi\pi /4}\mathrm{d}g\wedge \mathrm{d}\widetilde{g}\wedge \mathrm{d}f\\
=&2\Big(\e^{-\rmi\pi /4}\mathrm{d}f\wedge \mathrm{d}\widetilde{g} \wedge \mathrm{d}g +\e^{\rmi\pi/4}\mathrm{d}g\wedge \mathrm{d}\widetilde{f}\wedge \mathrm{d}f \Big)\\
=&2\Big(\e^{\rmi\pi/4} \mathrm{d}g \wedge \mathrm{d}\widetilde{f}  \wedge \mathrm{d}f+\e^{-\rmi\pi /4} \mathrm{d}\widetilde{g} \wedge \mathrm{d}g \wedge \mathrm{d}f\Big)\,. 
\end{split}
\]

\par\smallskip\noindent
\textbf{In Case} $+-$: using (\ref{fgs+-})  (\ref{2.mod2+-}), the 3-form $\mathrm{d}\overline{\omega }\wedge \mathrm{d}\widetilde{\omega }\wedge \mathrm{d}\omega$ is equal to 
\[
\begin{split}
  =&\big(\e^{-\rmi\pi /4}\mathrm{d}f+\e^{\rmi\pi /4}\mathrm{d}g\big)\wedge \big(\mathrm{d}\widetilde{f}\wedge \mathrm{d}g
  +\mathrm{d}\widetilde{g}\wedge \mathrm{d}f +\rmi\mathrm{d} \widetilde{f}\wedge
  \mathrm{d}f-\rmi\mathrm{d}\widetilde{g}\wedge \mathrm{d}g\big)\\
  =&\e^{-\rmi\pi /4}\mathrm{d}f\wedge \mathrm{d}\widetilde{f}\wedge \mathrm{d}g
  -\rmi \e^{-\rmi\pi /4}\mathrm{d}f\wedge \mathrm{d}\widetilde{g}\wedge \mathrm{d}g+\e^{\rmi\pi /4}\mathrm{d}g\wedge \mathrm{d}\widetilde{g}\wedge \mathrm{d}f
  +\rmi\e^{\rmi\pi /4}\mathrm{d}g\wedge \mathrm{d}\widetilde{f}\wedge \mathrm{d}f\\
  =&2 \e^{-\rmi\pi /4}\mathrm{d}f\wedge \mathrm{d}\widetilde{f}\wedge \mathrm{d}g+
  2\e^{\rmi\pi /4}\mathrm{d}g\wedge \mathrm{d}\widetilde{g}\wedge \mathrm{d}f\\
  =&2 \big(-\e^{-\rmi\pi /4}  \mathrm{d}g \wedge \mathrm{d}\widetilde{f}\wedge \mathrm{d}f-\e^{\rmi\pi /4} 
  \mathrm{d}\widetilde{g} \wedge \mathrm{d}g \wedge \mathrm{d}f \big)\,. 
\end{split}
\]

Here, the contraction $\nu \rfloor$ is applied, with $\nu$ defined in
(\ref{3.mod1}), (\ref{4.mod1}), and (\ref{4,5.mod1}). Write
\begin{equation}\label{2.mod4}
\nu =\nu _g \, \dfrac{\partial }{\partial g}+\nu
_{\widetilde{g}} \, \dfrac{\partial }{\partial \widetilde{g}}
\end{equation}
for short. Then, the 2-form $\nu \rfloor \left(\mathrm{d}\overline{\omega }\wedge \mathrm{d}\widetilde{\omega }\wedge
  \mathrm{d}\omega \right)$ is equal to 
\begin{equation}\label{3.mod4}
\begin{cases}
2\e^{-\rmi\pi /4}\nu_g \, \mathrm{d}\widetilde{f}\wedge \mathrm{d}f -2\e^{\rmi\pi /4}\nu_g \, \mathrm{d}\widetilde{g}\wedge \mathrm{d}f
+2\e^{\rmi\pi /4}\nu_{\widetilde{g}} \, \mathrm{d}g\wedge \mathrm{d}f  &\hbox{ in Case }++\\
2\e^{\rmi\pi/4} \nu_g \, \mathrm{d}\widetilde{f}\wedge \mathrm{d}f
-2\e^{-\rmi\pi /4}\nu_g \,  \mathrm{d}\widetilde{g}\wedge \mathrm{d}f
+2 \e^{-\rmi\pi/4}\nu_{\widetilde{g}} \, \mathrm{d}g\wedge \mathrm{d}f  &\hbox{ in Case } --\\
-2\e^{-\rmi\pi /4} \nu_g \, \mathrm{d}\widetilde{f} \wedge \mathrm{d}f+2\e^{\rmi\pi/4} \nu _g \, \mathrm{d}\widetilde{g}\wedge \mathrm{d}f -2\e^{\rmi\pi/4} \nu _{\widetilde{g}} \, \mathrm{d}g\wedge \mathrm{d}f  &\hbox{ in Case }+-
\end{cases}\,.
\end{equation}

\noindent
Remembering (\ref{1.mod1}) and (\ref{2.mod1}), the restriction of this \(2\)-form to \(\Gamma(\theta)\),
\[
\nu \rfloor
{\left(
\mathrm{d}\overline{\omega}
\wedge
\mathrm{d}\widetilde{\omega}
\wedge
\mathrm{d}\omega
\right)_ \big|}_{\Gamma(\theta)},
\]
is given by  
\begin{equation}\label{4.mod4}
\begin{cases}
2\e^{\rmi\pi /4}\Big(-\rmi\nu_g-\nu_g k_{22}^\theta +\nu_{\widetilde{g}}k_{12}^\theta\Big) \mathrm{d}\widetilde{f}\wedge \mathrm{d}f \, &\hbox{ in Case }++
\\
2\e^{-\rmi\pi /4}\Big(\rmi\nu_g-\nu_g k_{22}^\theta +\nu_{\widetilde{g}}k_{12}^\theta\Big) \mathrm{d}\widetilde{f}\wedge \mathrm{d}f \, &\hbox{ in Case }--\\
2\e^{\rmi\pi /4}\Big(\rmi\nu_g-\nu_g k_{22}^\theta -\nu_{\widetilde{g}}k_{12}^\theta\Big) \mathrm{d}\widetilde{f}\wedge \mathrm{d}f \, &\hbox{ in Case }+-
\end{cases}\,. 
\end{equation}

\par\medskip 
Substituting (\ref{4.mod4}) into (\ref{8.mod1}), we obtain
\begin{equation*}
 \begin{split}
 \mathrm{II}(\zeta ,\theta )=-\dfrac{1}{2\rmi}\int_0^\theta \mathrm{d}\widetilde{\theta
}&\iint_{\Gamma \left( \widetilde{\theta }\right) } \delta _\zeta (\omega ) a(\omega,\widetilde{\omega };h)\chi (\omega ,\widetilde{\omega
}) \e^{\frac{\rmi}{h}\phi (\omega ,\widetilde{\omega })}\\[10pt]
\times 
&\begin{cases}
2\e^{\rmi\pi /4}\Big(\rmi\nu_g+\nu_g k_{22}^{\widetilde\theta} -\nu_{\widetilde{g}}k_{12}^{\widetilde\theta}\Big) \mathrm{d}{f}\wedge \mathrm{d}\widetilde{f} \, &\hbox{ in Case }++
\\[10pt]
2\e^{-\rmi\pi /4}\Big(-\rmi\nu_g+\nu_g k_{22}^{\widetilde\theta} -\nu_{\widetilde{g}}k_{12}^{\widetilde\theta}\Big) \mathrm{d}{f}\wedge \mathrm{d}\widetilde{f} \, &\hbox{ in Case }--\\[10pt]
2\e^{\rmi\pi /4}\Big({-}\rmi\nu_g+\nu_g k_{22}^{\widetilde\theta} +\nu_{\widetilde{g}}k_{12}^{\widetilde\theta}\Big) \mathrm{d}{f}\wedge \mathrm{d}\widetilde{f} \, &\hbox{ in Case }+-
\end{cases}\,,
 \end{split}
\end{equation*}
and use (\ref{3.mod3}),
\begin{equation}\label{5.mod4}
 \begin{split}
  \mathrm{II}(\zeta ,\theta )=&-\dfrac{1}{2\rmi}\int_0^\theta \mathrm{d}\widetilde{\theta}\, 
   a(\zeta ,\widetilde{\zeta };h)\chi (\zeta ,\widetilde{\zeta
  })\e^{\frac{\rmi}{h}\phi (\zeta ,\widetilde{\zeta })}\\
 &\times 
 \begin{cases} 
 (2/k_{12}^{\widetilde\theta}) \, \e^{\rmi\pi /4} \big(\rmi\nu_g+\nu_g k_{22}^{\widetilde\theta} -\nu_{\widetilde{g}}k_{12}^{\widetilde\theta}\big) (\zeta,\widetilde\zeta) \, &\hbox{ in Case }++
\\
(-2/k_{12}^{\widetilde\theta}) \, \e^{-\rmi\pi /4}\big(-\rmi\nu_g+\nu_g k_{22}^{\widetilde\theta} -\nu_{\widetilde{g}}k_{12}^{\widetilde\theta}\big) (\zeta,\widetilde\zeta) \, &\hbox{ in Case }--\\
(-2/k_{12}^{\widetilde\theta}) \, \e^{\rmi\pi /4}\big({-}\rmi\nu_g+\nu_g k_{22}^{\widetilde\theta} +\nu_{\widetilde{g}}k_{12}^{\widetilde\theta}\big) (\zeta,\widetilde\zeta) \, &\hbox{ in Case }+-
\end{cases}\,,
\end{split}
\end{equation}
where
$\widetilde{\zeta}=\widetilde{\zeta}(\zeta,\widetilde{\theta})$
is the point such that
$(\zeta,\widetilde{\zeta})\in \Gamma(\widetilde{\theta}).$
Recall that
$\displaystyle \nu=\nu_g \dfrac{\partial}{\partial g}+
\nu_{\widetilde{g}} \dfrac{\partial}{\partial \widetilde{g}}$
is given by (\ref{3.mod1}), (\ref{4.mod1}), and (\ref{4,5.mod1}),
and that $k_{12}^{\widetilde{\theta}}$ is defined in
(\ref{Ktheta++}), (\ref{Ktheta+-}), and (\ref{Ktheta--}).

\par\medskip 
By the assumption (\ref{01.mod3}) and (\ref{0.mod3}) with
$(\omega ,\widetilde{\omega })=(\zeta ,\widetilde{\zeta })\in \Gamma
(\theta )$, we have 
$(\zeta ,\widetilde{\zeta })\not\in \mathrm{supp}\chi $ for
$1-\widetilde{\theta }\ll 1$ and the integrand in (\ref{5.mod4})
vanishes for such values of $\widetilde{\theta }$. Hence
$\mathrm{II}(\zeta ,1)$ is finite and $\mathrm{II}(\zeta ,\theta )\rightarrow
\mathrm{II}(\zeta ,1)$ when $\theta \longrightarrow 1$.

\par\medskip
We can pass to the limit in (\ref{6.mod1}) to obtain
\begin{equation}\label{5.dsto5}
I(0)=\mathrm{I}(\zeta ,1)+\mathrm{II}(\zeta ,1)+\mathrm{III}(\zeta ,1).
\end{equation}

\par\medskip
We conclude this section by deriving explicit formulae for the last term
(after the left curly brace) of equation (\ref{5.mod4}) in the three cases $++$, $--$, $+-$. We will start from the assumption that $\ell = 0$.

\par\medskip\noindent
\textbf{In Case} $++$: using that $k_{12}^{\widetilde{\theta
  }}=k_{22}^{\widetilde{\theta }}$ in (\ref{Ktheta++}), we get,

\begin{align}\label{lf5mod4++}
 \dfrac{2 \e^{\rmi\pi /4}}{k_{12}^{\widetilde{\theta }}}\Big(\nu_g
  \big(\rmi+k_{22 }^{\widetilde{\theta }}\big)-&\nu
  _{\widetilde{g}}k_{12}^{\widetilde{\theta }} \Big) (\zeta
,\widetilde{\zeta )}=2\e^{\rmi\pi /4}\Big(\nu_g(\rmi/k_{12}^{\widetilde{\theta}}+1)-\nu_{\widetilde{g}} \Big)\nonumber\\
&=2\e^{\rmi\pi /4}\Big[\Big(\big( k+\dfrac{\lambda -\mu }{\lambda +\mu }
    \big)f-\dfrac{\lambda -\mu }{\lambda +\mu }\widetilde{f} \Big)
\Big(\dfrac{\rmi(\lambda +\mu )}{(1-\widetilde{\theta } )(\lambda -\mu )}+1 \Big)\nonumber\\
& \hskip25pt+\Big(\dfrac{4\lambda \mu }{\lambda ^2-\mu ^2}f+\dfrac{\lambda
      -\mu }{\lambda +\mu }\widetilde{f} \Big)
\Big]\nonumber\\
&=2\e^{\rmi\pi /4}\Big(\big(k\dfrac{\lambda +\mu }{\lambda -\mu
    }f+f-\widetilde{f} \big)
\dfrac{\rmi}{1-\widetilde{\theta } }+\big(k+\dfrac{\lambda  +\mu }{\lambda -\mu }\big) f 
\Big)\,.
 \end{align}

\par\medskip\noindent
\textbf{In Case} $--$: The formal expressions for $k_{12}^{\widetilde\theta}$,
$k_{22}^{\widetilde\theta}$ are the same as in Case $++$ and the same holds for $\nu_g$, $\nu_{\widetilde{g}}$.
The formal expression for the last factor in (\ref{5.mod4}) in Case
$--$ is equal to $-1$ times the complex conjugate of the expression
for the last factor in Case $++$. Hence the last factor in
(\ref{5.mod4}) in Case $--$ is 
\begin{equation}\label{lf5mod4- -}
=2\e^{-\rmi\pi /4}\Big(\big(k\dfrac{\lambda +\mu }{\lambda -\mu
    }f+f-\widetilde{f} \,\big)
\dfrac{\rmi}{1-\widetilde{\theta } }-\big(k+\dfrac{\lambda  +\mu }{\lambda -\mu }\big) f \Big)\,.
\end{equation}

\par\medskip\noindent
\textbf{In Case} $+-$: Since
$k_{22}^{\widetilde{\theta}}=\dfrac{\lambda+\mu}{\lambda-\mu}
\, k_{12}^{\widetilde{\theta}}$ and $k_{12}^{\widetilde{\theta}}=1-\widetilde{\theta}$,
the last factor in (\ref{5.mod4}) can be written as

 \begin{align}\label{lf5mod4+-}
 \dfrac{-2}{k_{12}^{\widetilde\theta}} \, \e^{\rmi\pi /4}\big(-\rmi\nu_g+\nu_g k_{22}^{\widetilde\theta} +\nu_{\widetilde{g}}k_{12}^{\widetilde\theta}\big) (\zeta,\widetilde\zeta)&= -2\, \e^{\rmi\pi /4}
 \Big(\nu_g\big(\dfrac{{-}\rmi}{1-\widetilde\theta}+\dfrac{\lambda+\mu}{\lambda-\mu}\big)+\nu_{\widetilde g}\Big)\\
 &=-2\, \e^{\rmi\pi /4}\Big(\big((k+\dfrac{\lambda+\mu}{\lambda-\mu})f-\widetilde f \,\big)
 \big(\dfrac{-\rmi}{1-\widetilde\theta}
+\dfrac{\lambda+\mu}{\lambda-\mu}\big)\nonumber\\
&\hskip40pt+\big(\dfrac{4\lambda\mu}{(\lambda-\mu)^2}f-\dfrac{\lambda+\mu}{\lambda-\mu}\widetilde f\big)\Big)\nonumber\\
&=-2\, \e^{\rmi\pi /4}\Big(\big(kf+\dfrac{\lambda+\mu}{\lambda-\mu}f-\widetilde f\big)\dfrac{-\rmi}{1-\widetilde\theta}\nonumber\\
&\hskip10pt +\dfrac{(1+k)\lambda^2+(1-k)\mu^2+6\lambda\mu}{(\lambda-\mu)^2}f-2\dfrac{\lambda+\mu}{\lambda-\mu}\widetilde f\,
\Big)\,.\nonumber
\end{align}


\section{The term \texorpdfstring{$\mathrm{I}(\zeta ,1)$}{mathrm{I}(zeta ,1)} in (\ref{5.dsto5})}\label{ft}
\setcounter{equation}{0}

\par 
We have seen that $\Gamma (\theta )$ is parameterized by $(f,\widetilde{f})$ (cf.\ (\ref{1.fid4}), (\ref{1.mod1})), and that (\ref{3.mod2++}), (\ref{3.mod2--}), (\ref{3.mod2+-}), and (\ref{4.rem1}) hold according to the three cases.

\medskip\noindent
Recall that, depending on the three cases, this parameterization is written as follows:

\par\medskip\noindent
\textbf{In Case $+ +$}: Combining \eqref{1.fid4}, \eqref{fgs++} and \eqref{Ktheta++}, we obtain
\begin{equation}\label{pm0++}
\Gamma (\theta ):\,\, \begin{cases}\omega (\theta ,f,\widetilde{f}) =&\hskip-11pt
\Big(\big(-(1-\theta)\frac{\lambda-\mu}{\lambda+\mu}+\theta k\big)\, f+(1-\theta)\frac{\lambda -\mu}{\lambda+\mu}\widetilde{f} \, \Big) \e^{\rmi\frac{\pi}{4}}+f \, \e^{-\rmi\frac{\pi}{4}}
\\[15pt]
\widetilde{\omega }(\theta ,f,\widetilde{f}) =&\hskip-11pt
\Big(\big((1-\theta)-\theta\frac{\lambda+\mu}{\lambda-\mu} k\big)f+\theta \widetilde{f} \, \Big)\, \e^{\rmi\frac{\pi}{4}}
\\[10pt]
&+\Big(\big((1-\theta)\frac{4\lambda\mu}{\lambda^2-\mu^2} -\frac{\lambda-\mu}{\lambda+\mu} \big)f+\big( (1-\theta) \frac{\lambda-\mu}{\lambda+\mu} +\theta l\big) \widetilde{f} \Big)\, \e^{-\rmi\frac{\pi}{4}}
\end{cases}.
\end{equation}

\par\medskip\noindent
\textbf{In Case $+ -$}: Combining \eqref{1.fid4}, \eqref{fgs+-} and \eqref{Ktheta+-}, we obtain
\begin{equation}\label{pm0+-}
\Gamma (\theta ):\,\, \begin{cases}\omega (\theta ,f,\widetilde{f}) =&\hskip-9pt
f \, \e^{\rmi\frac{\pi}{4}}+\Big(\big(-(1-\theta)\frac{\lambda-\mu}{\lambda+\mu}+\theta k\big)\, f+(1-\theta)\widetilde{f} \, \Big)
\e^{-\rmi\frac{\pi}{4}}
\\[15pt]
\widetilde{\omega }(\theta ,f,\widetilde{f}) =&\hskip-9pt
(-\frac{\lambda+\mu}{\lambda-\mu} \, f+ \widetilde{f} \,)\, \e^{\rmi\frac{\pi}{4}}
\\[7pt]
&-\frac{2\mu}{\lambda-\mu}\Big(-(1-\theta)\frac{4\lambda\mu}{(\lambda-\mu)^2} \, f+
\big((1-\theta)\frac{\lambda+\mu}{\lambda-\mu}+\theta l\big)\widetilde{f} \, \Big) \, \e^{-\rmi\frac{\pi}{4}}
\end{cases}\,.
\end{equation}

\par\medskip\noindent
\textbf{In Case $- -$}: Combining \eqref{1.fid4}, \eqref{fgs--} and \eqref{Ktheta--}, we obtain
\begin{equation}\label{pm0--}
\Gamma (\theta ):\,\, \begin{cases}\omega (\theta ,f,\widetilde{f}) =&\hskip-9pt
f \, \e^{\rmi\frac{\pi}{4}}+\Big(\big(-(1-\theta)\frac{\lambda-\mu}{\lambda+\mu}+\theta k\big)\, f+(1-\theta)\frac{\lambda -\mu}{\lambda+\mu}\widetilde{f} \, \Big)
\e^{-\rmi\frac{\pi}{4}}
\\[15pt]
\widetilde{\omega }(\theta ,f,\widetilde{f}) =&\hskip-9pt
\Big(\big((1-\theta)\frac{4\lambda \mu}{\lambda^2-\mu^2}-\frac{\lambda+\mu}{\lambda-\mu} \big)f+ \big((1-\theta)\frac{\lambda-\mu}{\lambda+\mu}+\theta l\big) \, \widetilde{f} \, \Big)\, \e^{\rmi\frac{\pi}{4}}
\\[10pt]
&+\Big(\big((1-\theta) -\theta\frac{\lambda+\mu}{\lambda-\mu} \big)f+ \theta \widetilde{f} \, \Big)\, \e^{-\rmi\frac{\pi}{4}}
\end{cases}\,.
\end{equation}

\medskip
In this section we let $\theta =1$ and write simply $\omega
(f) $, $\widetilde{\omega }(f,\widetilde{f})$, where $\omega
(f,\widetilde{f})$ is independent of $\widetilde{f}$, so
$$
\Gamma (1):\ \begin{cases}\omega =\omega (f)=\begin{cases}
 k f \e^{\rmi\frac{\pi}{4}}+f \, \e^{-\rmi\frac{\pi}{4}} =f(k \e^{\rmi\frac{\pi}{4}}+ \e^{-\rmi\frac{\pi}{4}})    \quad &\hbox{ in
    Case }++\\[10pt]
  f \e^{\rmi\frac{\pi}{4}}+ k f \, \e^{-\rmi\frac{\pi}{4}} =f( \e^{\rmi\frac{\pi}{4}}+ k \e^{-\rmi\frac{\pi}{4}})       \quad &\hbox{ in
  Case }+-\\[10pt]
  f \e^{\rmi\frac{\pi}{4}}+ k f \, \e^{-\rmi\frac{\pi}{4}} =f( \e^{\rmi\frac{\pi}{4}}+ k \e^{-\rmi\frac{\pi}{4}})     \quad &\hbox{ in  Case }--
\end{cases}
\\[50pt]
\widetilde{\omega }=\widetilde{\omega }(f,\widetilde{f})=
\begin{cases}
\Big(-\frac{\lambda+\mu}{\lambda-\mu}kf+\widetilde{f} \,\Big) \, \e^{\rmi\frac{\pi}{4}} +
\Big(-\frac{\lambda-\mu}{\lambda+\mu} f+l\widetilde{f} \,\Big) \,\e^{-\rmi\frac{\pi}{4}}
\quad &\hbox{ in
    Case }++\\[10pt]
\Big(-\frac{\lambda+\mu}{\lambda-\mu}f+\widetilde{f} \, \Big) \, \e^{\rmi\frac{\pi}{4}} 
-l\frac{2\mu}{\lambda-\mu} \widetilde{f} \, \e^{-\rmi\frac{\pi}{4}}   \quad &\hbox{ in
  Case }+-\\[10pt]
\Big(-\frac{\lambda+\mu}{\lambda-\mu}f+ l \widetilde{f} \, \Big) \, \e^{\rmi\frac{\pi}{4}}     + \Big(-\theta k \frac{\lambda+\mu}{\lambda-\mu} \, f+\widetilde{f} \, \Big) \e^{-\rmi\frac{\pi}{4}}      \quad &\hbox{ in  Case }--
\end{cases}
\end{cases}.
$$ 
Using this parametrization, we have on $\Gamma (1)$
\begin{equation}\label{0,2.pm1}
\dfrac{\mathrm{d}\widetilde{\omega }\wedge \mathrm{d}\omega
}{2\rmi}=\dfrac{1}{2\rmi}\dfrac{\partial \widetilde{\omega
  }}{\partial\widetilde{f}}\dfrac{\partial \omega }{\partial
  f}\mathrm{d}\widetilde{f}\wedge \mathrm{d}f=\kappa (1) \mathrm{d}f\wedge\mathrm{d}\widetilde{f}\,,
\end{equation}
where we recall that $\kappa (\theta )$ was introduced in Section
\ref{Sto} by (\ref{kappa++}), (\ref{kappa+-}), and (\ref{kappa--}) respectively, according to  the three cases. Following the discussion there for the three cases $++$,
$--$, $+-$, we identify $df\wedge d\widetilde{f}$ with $\pm 1$ times the Lebesgue measure
$\mathrm{d}f\mathrm{d}\widetilde{f}$ on ${\mathbb R}^2$:
\begin{equation}\label{0,5.pm1}
 \mathrm{d}f\wedge \mathrm{d}\widetilde{f}
\simeq 
\begin{cases}
\mathrm{d}f\mathrm{d}\widetilde{f} \quad &\hbox{ in
    Case }++\\
-\mathrm{d}f\mathrm{d}\widetilde{f} \quad &\hbox{ in
  Case }+-\\
-\mathrm{d}f\mathrm{d}\widetilde{f} \quad &\hbox{ in  Case }--
\end{cases}\,.
\end{equation}

Let $\iota =\iota (\mathrm{sgn}(\phi _2))$  be $=1$ in Case $++$ and $=-1$ in
Cases $+-$ and $--$. If 
$F$ is  a $C_0^0$ function on (the image of) $\Gamma (1)$, then 
\begin{equation}\label{1.pm1}
\begin{split}
\iint_{\Gamma (1)}F(\omega ,\widetilde{\omega
})\dfrac{\mathrm{d}\widetilde{\omega } \wedge \mathrm{d}\omega }{2\rmi}
&=\iota \iint_{{\mathbb R}^2_{f,\widetilde{f}}}F(\omega (f),
\widetilde{\omega }(f,\widetilde{f}))
\dfrac{1}{2\rmi}\dfrac{\partial \omega (f)}{\partial f} \dfrac{\partial
  \widetilde{\omega }(f,\widetilde{f})}{\partial
  \widetilde{f}} \, \mathrm{d}f\mathrm{d}\widetilde{f}\\
&=\iota \int_{{\mathbb R}_f}\left(\int _{{\mathbb R}_{\widetilde{f}}} F(\omega (f),
\widetilde{\omega }(f,\widetilde{f}))
\dfrac{1}{2\rmi}\dfrac{\partial \omega (f)}{\partial f} \dfrac{\partial
  \widetilde{\omega }(f,\widetilde{f})}{\partial
  \widetilde{f}}\mathrm{d}\widetilde{f}\right) \mathrm{d}f\,,
\end{split}
\end{equation}
where we applied Fubini's theorem.

\par\medskip 
The maps $\widetilde{f}\longmapsto \widetilde{\omega
}(f,\widetilde{f})\in \widetilde{\omega }^0_c(\omega
)+\e^{\rmi\widetilde{\theta }_0}{\mathbb R}$ and $f\longmapsto \omega (f)\in\e^{\rmi\theta _0}{\mathbb R}$ respect the natural orientations of
$\widetilde{\omega }^0_c(\omega)+\e^{\rmi\widetilde{\theta }_0}{\mathbb R}$ and $\e^{\rmi\theta _0}{\mathbb R}$. In
the last member of (\ref{1.pm1}) appears an iterated line integral: 

\begin{equation}\label{3.pm2}
  \iint_{\Gamma (1)}F(\omega ,\widetilde{\omega
  })\dfrac{\mathrm{d}\widetilde{\omega } \wedge \mathrm{d}\omega }{2\rmi}
  =
   \dfrac{\iota}{2\rmi}\int_{\e^{\rmi\theta _0}{\mathbb R}}\left(
    \int_{\widetilde{\omega }_c^0(\omega )+\e^{\rmi\widetilde{\theta
        }_0}{\mathbb R}}F(\omega, \widetilde{\omega })\mathrm{d}\widetilde{\omega }
  \right) \mathrm{d}\omega .
\end{equation}
Recall that $\mathrm{I}(\zeta ,1)=I(1)$  in (\ref{Sto.9}), so that
\begin{equation}\label{4,5.ft3}
\mathrm{I}(\zeta,1)=-\dfrac{1}{\pi}\iint_{\Gamma(1)}\dfrac{1}{\omega -\zeta}\, (a\chi)(\omega ,\widetilde{\omega}) \e^{\frac{\rmi}{h}\phi (\omega,\widetilde{\omega})}\,\dfrac{\mathrm{d}\widetilde{\omega}\wedge \mathrm{d}\omega}{2\rmi}\,.
\end{equation}

\noindent
The function $\phi (\omega ,\cdot )$ has a  non-degenerate critical point $\widetilde{\omega }_c(\omega )$ for $\omega \in \mathrm{neigh}(0;\mathbb{C})$ such that
\begin{equation}\label{5.ft6}
\widetilde{\omega }_c(\omega )=\widetilde{\omega }_c^0(\omega )+{\mathcal O}(\omega ^2)
\end{equation}
and $\widetilde{\omega }_c(\cdot )$ is a holomorphic function with
differential $\widetilde{\omega }^0_c$ at $\omega =0$. We have
\begin{equation}\label{6.ft6}
\Im \phi (\omega ,\widetilde{\omega }_c(\omega ))\ge
\inf_{\widetilde{\omega }\in (\widetilde{\omega
  }_c^0(\omega )+\e^{\rmi\widetilde{\theta }_0}{\mathbb R})\cap\mathrm{neigh}(0,{\mathbb C})}\Im \phi (\omega
,\widetilde{\omega })\,,
\end{equation}
for $\omega \in \mathrm{neigh}(0;\mathbb{C})$,
\begin{equation}\label{1.ft7}
\Im \phi (\omega ,\widetilde{\omega }_c(\omega ))\asymp  
|\omega |^2,\ \ \omega \in \mathrm{neigh}\big(0;\e^{\rmi\theta _0}{\mathbb R}\big)\,.
\end{equation}

\par Put
\begin{equation}\label{1,5.ft7}
  \psi (\omega )=\phi (\omega ,\widetilde{\omega }_c(\omega )), \quad
  \psi_2 (\omega )=\phi_2 (\omega ,\widetilde{\omega }^0_c(\omega ))
\end{equation}
and notice that
\begin{equation}\label{1,7.ft7}
\psi (\omega )=\psi _2(\omega )+{\mathcal O}(\omega ^3)\,,
\end{equation}
where we recall (\ref{6.fid1}),
$$
\psi _2(\omega )=-\dfrac{\lambda \mu }{2(\lambda -\mu )}\omega ^2\,.
$$

We now study  $\mathrm{I}(\zeta ,1)$ in (\ref{4,5.ft3}). To start with, we
only use that $a$ is smooth and ${\mathcal  O}(1)$ in
$\mathrm{neigh}((0,0);\Gamma(1))$ and that $\chi \in C_0^\infty $
has its support in a small neighborhood of $(0,0)$. The infimum in (\ref{6.ft6}) is attained at a point $\widetilde{\omega}_{\mathrm{inf}}(\omega)\in
(\widetilde{\omega }^0_c(\omega )+\e^{\rmi \theta _0}\mathbb{R})\cap \mathrm{neigh}(0;\mathbb{C})$ and we have
\begin{equation}\label{2.ft7}
\Im \phi (\omega ,\widetilde{\omega })-\Im \phi (\omega
,\widetilde{\omega }_{\mathrm{inf}}(\omega ))\asymp |\widetilde{\omega
}-\widetilde{\omega }_{\mathrm{inf}}|^2,\ \ \widetilde{\omega }\in
(\widetilde{\omega }^0_c(\omega )+\e^{\rmi \theta _0}\mathbb{R})\cap \mathrm{neigh}(0;\mathbb{C})\,.
\end{equation}
It follows that
\begin{equation}\label{3.ft7}
\int_{\e^{\rmi\theta_0}\mathbb{R}}(a\chi)(\omega ,\widetilde{\omega })\,\e^{\frac{\rmi}{h}\phi(\omega ,\widetilde{\omega })}\mathrm{d}\widetilde{\omega}={\mathcal O}(h^{\frac{1}{2}})\, \e^{-\frac{1}{h}\Im \phi (\omega ,\widetilde{\omega}_{\mathrm{inf}}(\omega ))}\,,
\end{equation}
for $\omega \in \mathrm{neigh}(0;\mathbb{C})$. Observe here that
\begin{equation}\label{4.ft7}
\Im \phi (\omega ,\widetilde{\omega }_{\mathrm{inf}}(\omega ))\asymp
|\omega |^2,\quad \omega \in (\widetilde{\omega }^0_c(\omega )+\e^{\rmi \theta _0}\mathbb{R})\cap \mathrm{neigh}(0;\mathbb{C})\,.
\end{equation}

\par 
We recall that
\begin{equation}\label{5.ft7}
a(\omega ,\widetilde{\omega })={\mathcal  O}(1)\hbox{ is holomorphic in }\mathrm{neigh}\big((0,0);\mathbb{C}^2\big).
\end{equation}
We allow $a$ to depend on $h$ and then assume that $a(\omega
,\widetilde{\omega };h)$ is a holomorphic classical symbol of order
$h^0$.

\par
We assume that $\chi $ is supported in the neighborhood in
(\ref{5.ft7}) and that
\begin{equation}\label{6.ft7}
\chi =1\hbox{ in }\mathrm{neigh}\big((0,0);\mathbb{C}^2_{\omega
  ,\tilde{\omega }}\big)\,.
\end{equation}
The method of steepest descent (and analytic stationary phase, see \cite[Théorème 2.8, p. 16]{Sj82_01}) gives
\begin{equation}\label{7.ft7}
\int_{\widetilde{\omega }_c^0(\omega )+\e^{\rmi\widetilde{\theta }_0}{\mathbb R}}(a\chi)(\omega ,\widetilde{\omega })\, \e^{\frac{\rmi}{h}\phi(\omega ,\widetilde{\omega })}\mathrm{d}\widetilde{\omega}=h^{\frac{1}{2}}\,b(\omega
;h)\, \e^{\frac{\rmi}{h}\phi(\omega ,\widetilde{\omega}_c(\omega))}\,,
\end{equation}
for $\omega \in \mathrm{neigh}(0;\mathbb{C})$ where $b(\omega ;h)$ is a
realization of a holomorphic classical symbol of order $0$\,,
\begin{equation}\label{8.ft7}
b(\omega ;h)\sim b_0(\omega )+h b_1(\omega )+...\,,
\end{equation}
where
\begin{equation}\label{9.ft7}
  b_0(\omega )=\dfrac{\sqrt{2\pi}}{\sqrt
  {\partial_{\tilde{\omega}}^2\phi (\omega ,\widetilde{\omega
    }_c(\omega ))/\rmi}}\,\, a_0(\omega ,\widetilde{\omega }_c(\omega))\,.
\end{equation}
Here $a_0$ is equal to $a$ when $a$ is independent of $h$ and more
generally equal to the leading term in the asymptotic expansion
of $a$ as a holomorphic classical symbol. Further,
\begin{equation}\label{1.ft8}
\partial_{\overline{\omega } }b={\mathcal  O}(\e^{-\frac{1}{Ch}})\quad \hbox{ where }C>0\,.
\end{equation}

\par\medskip
For the choice of the correct branch of $\sqrt{\partial
  _{\widetilde{\omega }}^2\phi }$ in (\ref{9.ft7}), let $\omega $ be
fixed and write
$$
\e^{\rmi\phi (\omega ,\widetilde{\omega })/h}=\e^{-\uppsi(\widetilde{\omega }
    )/h},\quad  \uppsi(\widetilde{\omega })=\dfrac{1}{\rmi}\phi (\omega
,\widetilde{\omega })\,.
$$
Correspondingly,
$$
\dfrac{1}{\sqrt{\partial _{\widetilde{\omega }}^2\phi (\omega,\widetilde{\omega }_c(\omega))/\rmi}}=\dfrac{1}{\sqrt{\partial
  _{\widetilde{\omega }}^2\uppsi(\widetilde{\omega }_c(\omega )) }},
$$
and we review the choice of the branch of the last square root. Let
$\gamma $ be a short open segment of the curve 
$$
\widetilde{\omega}_c(\omega )+\e^{\rmi\widetilde{\theta }_0 }{\mathbb R}
$$ that passes through
$\widetilde{\omega }_c(\omega )$. Writing $z=\widetilde{\omega
}-\widetilde{\omega }_c(\omega )$ and letting $\gamma $ denote the
curve segment in the $z$ variables, we review the stationary phase expansion
of $\int_\gamma \e^{-\uppsi(z)/h}a(z)\mathrm{d}z$, where $a$, $\uppsi$ are
holomorphic near $z=0$ and $\Re \uppsi(\gamma (t))\asymp t^2$, $t\in
\mathrm{neigh}(0;{\mathbb R})$, $\uppsi(0)=0$, $\uppsi'(0)=0$. Then by
stationary phase on a real segment,
\begin{equation}\label{stph.1}
\begin{split}
\int_\gamma \e^{-\uppsi(z)/h}a(z) \,\mathrm{d}z
&=\int_{\mathrm{neigh}(0;{\mathbb R})}\e^{-\uppsi(\gamma (t))/h}a(\gamma (t)) \, \dot{\gamma }(t) \, \mathrm{d}t\\ 
&=\dfrac{\sqrt{2\pi} \, h^{1/2}}{\sqrt{\partial _t^2(\uppsi\circ \gamma
  )(0)}}a(0)\dot{\gamma }(0)+{\mathcal O}(h^{3/2})\,,
\end{split}
\end{equation}
where we choose the branch of the square root
$$
\sqrt{\partial _t^2(\uppsi\circ \gamma )(0)}=\sqrt{\uppsi''(0)\dot{\gamma }(0)^2}
=\sqrt{\uppsi''(0)} \, \dot{\gamma }(0)
$$
which has its argument in $]-\pi /4,\pi /4[$ so that
\begin{equation}\label{stph.2}
\mathrm{arg}\sqrt{\uppsi''(0)}\in ]-\pi
/4,\pi /4[-\mathrm{arg}\dot{\gamma }(0)\,.
\end{equation}
Then (\ref{stph.1}) becomes
\begin{equation}\label{stph.3}
\int_\gamma \e^{-\uppsi(z)/h}a(z) \, \mathrm{d}z=
\dfrac{\sqrt{2\pi } \, h^{1/2}}{\sqrt{\uppsi''(0)}} \, a(0)+{\mathcal O}(h^{3/2})\,.
\end{equation}

\par\medskip 
By (\ref{3.pm2}) and (\ref{4,5.ft3}),
\begin{equation}\label{2.ft8}\begin{split}
  \mathrm{I}(\zeta ,1)&=-\dfrac{\iota }{2\pi \rmi}\int_{\e^{i\theta _0}{\mathbb R}}\dfrac{1}{\omega-\zeta}\,J(\omega) \, \mathrm{d}\omega\, ,\hbox{ where }\\
    J(\omega )&=\int_{\widetilde{\omega }_c^0(\omega
      )+\e^{\rmi\widetilde{\theta }_0}{\mathbb R}}(a\chi)(\omega,\widetilde{\omega})\, \e^{\frac{\rmi}{h}\phi(\omega
      ,\widetilde{\omega })} \, \mathrm{d}\widetilde{\omega}
    \end{split}
\end{equation}
and then apply (\ref{3.ft7}), (\ref{4.ft7}), (\ref{7.ft7}) to the
inner integral.

\par\bigskip 
We sum up the discussion.
\begin{prop}\label{1ft8}
  Under the assumptions above recall that
  \begin{equation}\label{3.ft8}
\Im \phi (\omega ,\widetilde{\omega })\asymp |\omega
|^2+|\widetilde{\omega }|^2\hbox{ on }\mathrm{neigh}\big((0,0);\Gamma_1\big) 
\end{equation}
and that $\phi(\omega,\cdot)$ has a non-degenerate critical point
$\widetilde{\omega }_c(\omega )$ near $0$ for $\omega \in
\mathrm{neigh}(0;\mathbb{C})$ which satisfies (\ref{1.ft7}).

\par 
Let $a(\omega ,\widetilde{\omega })$ be holomorphic in
$\mathrm{neigh}((0,0);\mathbb{C}^2)$, either independent of $h$ or a holomorphic
classical symbol of order $h^0$,
$$a(\omega ,\widetilde{\omega })\sim a_0(\omega ,\widetilde{\omega
})+ha_1(\omega ,\widetilde{\omega })+... ,
$$
In view of (\ref{1.ft7}) $\e^{\frac{\rmi}{h}\psi (\omega )}$ behaves
like a Gaussian along $\e^{\rmi\theta_0}{\mathbb R}$ with its
peak at $\omega=0$. Recall that $|\zeta |$ is small.

Let $\chi \in C_0^\infty (\mathbb{C}^2)$ be supported in a sufficiently
small neighborhood of $(0,0)$, where the assumptions on $a$ and $\phi
$ are valid. Assume that $\chi =1$ in another small neighborhood of
$(0,0)$. Then $\mathrm{I}(\zeta ,1)$ is given by an iterated integral
as in (\ref{2.ft8}), where the inner integral $J$ satisfies
\begin{equation}\label{4.ft8}
\partial_{\overline{\omega }}J={\mathcal O}(\e^{-\frac{1}{{\mathcal  O}(h)}}),\quad
\omega \in \mathrm{neigh}(\e^{\rmi\theta _0}\mathbb{R};\mathbb{C})\,.
\end{equation}
Moreover there is a neighborhood $\Omega $ of $0$ in ${\mathbb{C}}$, where we
have (\ref{7.ft7}), (\ref{8.ft7}), (\ref{9.ft7}). If
$V\Subset \Omega $ is another neighborhood of $0$, then
$$
J={\mathcal  O}(\e^{-\frac{1}{{\mathcal  O}(h)}})
\hbox{ in }\,\,\mathrm{neigh}\big((\e^{\rmi\theta _0}\mathbb{R})\setminus V;\mathbb{C}\big)\,.
$$
\end{prop}

\par 
We next look at the asymptotics of $I(\zeta ,1)$ in
(\ref{2.ft8}). Inserting (\ref{7.ft7}) there gives
\begin{equation}\label{1.ft9}
\mathrm{I}(\zeta ,1)=\dfrac{-\iota }{2\pi \rmi}\int_{\e^{\rmi\theta_0}\mathbb{R}}
\dfrac{1}{\zeta -\omega }h^{\frac{1}{2}}b(\omega ;h)\, \e^{\frac{\rmi}{h}\psi (\omega)} \, \mathrm{d}\omega ,
\end{equation}
where $b$ satisfies (\ref{8.ft7})--(\ref{1.ft8}) and we have defined $\psi
$ in (\ref{1,5.ft7}). Recall that $\iota =\iota(\mathrm{sgn}(\phi_2))$ equals $1$ 
in Case $+ +$ and $-1$ in Cases $- -$ and $+ -$.  
\par\medskip
For $\zeta \in {\mathbb{C}}$ small and outside a conic neighborhood of
$\e^{i\theta _0}{\mathbb{R}}$, we have
$$
|\mathrm{I}(\zeta ,1)|\le {\mathcal O}(1)\int_0^{+\infty
}\dfrac{h^{\frac{1}{2}}}{|\zeta |+h^{1/2}+t}\e^{-t^2/h}\,\mathrm{d}t\,, 
$$
where we also used that we can deform $\e^{i\theta _0}{\mathbb{R}}$ in a
$h^{1/2}$-neighborhood of $0$ in such a way that $|\zeta -\omega
|\ge h^{1/2}/{\mathcal O}(1)$ along the deformed contour. Put
$t=\sqrt{h}\,s$:
\[
|\mathrm{I}(\zeta ,1)|={\cal
  O}(h^{\frac{1}{2}})\int_0^{+\infty }\dfrac{1}{\lambda
  +s}\e^{-s^2}\, \mathrm{d}s,\hbox{ where }\lambda :=\dfrac{|\zeta |}{\sqrt{h}}+1\ge 1.
\]
Here the integral is
$$
\le \int_0^{+\infty }\dfrac{1}{\lambda }\e^{-s^2}\mathrm{d}s={\mathcal
  O}(1)/\lambda 
$$ 
and also
$$
\ge \int_0^1 \dfrac{1}{\lambda +s} \e^{-s^2}\, \mathrm{d}s\ge \dfrac{1}{{\mathcal O}(\lambda )}. 
$$
We retain that
\begin{equation}\label{2.ft9}
|\mathrm{I}(\zeta ,1) |=\dfrac{h^{1/2}{\mathcal O}(1)}{\lambda }=\dfrac{{\cal
    O}(h)}{|\zeta |+h^{1/2}}.
\end{equation}

\par Let $\chi \in C_0^\infty (D(0, 1))$ be $=1$ in $D(0,1/2)$. Let
$0<\delta\ll 1
 $ be a constant. We shall study
\begin{equation}\label{3.ft9}
\mathrm{I}_{\mathrm{new}}(\zeta )=\dfrac{-\iota }{2\pi
  \rmi}\int_{\e^{\rmi\theta_0}{\mathbb
    R}}\dfrac{h^{\frac{1}{2}}}{\zeta -\omega } \, b(\omega ;h)\chi
(h^{\delta -1/2}\omega) \e^{\frac{\rmi}{h}\psi (\omega )} \, \mathrm{d}\omega ,
\end{equation}
where we restrict $\zeta $ to $D(0,h^{-\delta +1/2}/4)$ from now on. 
Observe that
$$
\mathrm{I}_{\mathrm{new}}(\zeta )-\mathrm{I}(\zeta ,1)={\mathcal O}(\e^{-h^{-2\delta
  }/{\mathcal O}(1)}),\hbox{ for }\zeta \in D(0,h^{1/2-\delta
  }/4).
$$

\par 
We make the dilation $\omega =h^{\frac{1}{2}}\widehat{\omega}$ and
define $\widehat{\zeta }$ by $\zeta =h^{\frac{1}{2}}\widehat{\zeta }$. Put
\begin{equation}\label{4.ft9}
\widehat{\psi }(\widehat{\omega })=\frac{1}{h}\psi
(h^{\frac{1}{2}}\widehat{\omega })\,.
\end{equation}
We have the Taylor series expansion,
\begin{equation}\label{5.ft9}
\psi (\omega )=\psi _2(\omega )+r(\omega )\sim \psi _2(\omega )+\psi
_3(\omega )+\psi _4(\omega )+\ldots\,,
\end{equation}
where $\psi _k(\omega )=\dfrac{\psi ^{(k)}(0)}{k!}\omega^k$ is homogeneous of
degree $k$ and $r(\omega )={\mathcal O}(\omega ^3)$.
It follows that
\begin{equation}\label{6.ft9}
\widehat{\psi }(\widehat{\omega };h)=\psi _2(\widehat{\omega
})+h^{\frac{1}{2}}\widehat{r}(\widehat{\omega };h),\quad
h^{\frac{1}{2}}\widehat{r}(\widehat{\omega
};h)=\frac{1}{h}r(h^{\frac{1}{2}}\widehat{\omega })
\end{equation}
for $\widehat{\omega }={\mathcal O}(h^{-\frac{1}{2}})$, where,
\begin{equation}\label{6,5.ft9}
h^{\frac{1}{2}}\widehat{r}(\widehat{\omega };h)= \sum_{j=3}^{+\infty} h^{-1+\frac{j}{2}}\psi_j(\widehat{\omega }) \,.
\end{equation}
Since $\psi_j$ is homogeneous of degree $j$, this can be viewed as an
asymptotic formula in $D(0,h^{-\delta})$. More precisely, put
$$
h^{\frac{1}{2}}\widehat{r}^{(N)}(\widehat{\omega
})=\sum_{j=3}^{N-1}h^{-1+\frac{j}{2}}\psi _j(\widehat{\omega }).
$$
Then
\begin{equation}\label{7.ft9}
  h^{\frac{1}{2}}\widehat{r}(\widehat{\omega })-
h^{\frac{1}{2}}\widehat{r}^{(N)}(\widehat{\omega })
  ={\mathcal O}(h^{-1+N(\frac{1}{2}-\delta
  )})\hbox{ in
} D(0,h^{-\delta} ).
\end{equation}
In particular,
\begin{equation}\label{1.nyft10}
  h^{\frac{1}{2}}\widehat{r}(\widehat{\omega }),\
  h^{\frac{1}{2}}\widehat{r}^{N}(\widehat{\omega })
  ={\mathcal O}(1)h^{3(\frac{1}{2}-\delta )-1}={\cal
    O}(1)h^{\frac{1}{2}-3\delta }=o(1),
\end{equation}
where from now on we assume that $\delta <1/6$.

\par 
Put $\displaystyle \exp^{(N)}(t)=\sum_{k=0}^{N-1}\dfrac{t^k}{k!}$. When $t={\mathcal O}(1)$ we
have $\exp^{(N)}(t)-\exp t={\mathcal O}(1)t^N$. We estimate
\begin{multline*}
\exp^{(N)}(h^{\frac{1}{2}}\widehat{r}^{(N)}(\widehat{\omega }))-\exp
(h^{\frac{1}{2}}\widehat{r}(\widehat{\omega }))\\
=
\left(\exp^{(N)}(h^{\frac{1}{2}}\widehat{r}^{(N)}(\widehat{\omega }))-\exp
(h^{\frac{1}{2}}\widehat{r}^{(N)}(\widehat{\omega }))  \right)\\
+\left(\exp (h^{\frac{1}{2}}\widehat{r}^{(N)}(\widehat{\omega }))-\exp
(h^{\frac{1}{2}}\widehat{r}(\widehat{\omega }))  \right)
=:\mathrm{A}+\mathrm{B}.
\end{multline*}
Here for $\widehat{\omega }\in D(0,h^{-\delta })$, and $N$ large enough,
$$
\mathrm{A}={\mathcal
  O}(1)\left(h^{\frac{1}{2}}\widehat{r}^{(N)}(\widehat{\omega })
\right)^N={\mathcal O}(1)\left( h^{(\frac{1}{2}-3\delta )} \right)^N
={\mathcal O}h^{(\frac{1}{2}-3\delta )N},
$$
$$
\mathrm{B}=
{\mathcal O}(1)\left(h^{\frac{1}{2}}\widehat{r}^{(N)}(\widehat{\omega })-
h^{\frac{1}{2}}\widehat{r}(\widehat{\omega })
\right)
={\mathcal O}(1)h^{N(\frac{1}{2}-\delta )-1},
$$
hence
\begin{equation}\label{2.nyft10}
\exp^{(N)}(h^{\frac{1}{2}}\widehat{r}^{(N)}(\widehat{\omega }))-\exp
(h^{\frac{1}{2}}\widehat{r}(\widehat{\omega }))={\cal
  O}(1)h^{(\frac{1}{2}-3\delta )N-1}\hbox{ in }D(0,h^{-\delta }).
\end{equation}

\par We next expand
\begin{multline*}
\exp^{(N)}\left(h^{\frac{1}{2}}\widehat{r}^{(N)}(\widehat{\omega })
\right)=\\
\sum_0^{N-1}\dfrac{1}{k!}\left(h^{\frac{1}{2}}\widehat{r}^{(N)}(\widehat{\omega
  }) \right)^k
=\sum_0^{N-1}\dfrac{1}{k!}\left( \sum_{j=3}^{N-1}\frac{1}{h}\psi
  _j(h^{\frac{1}{2}}\widehat{\omega }) \right)^k\\
=\sum_{k=0}^{N-1}\sum_{3\le j_1,...,j_k\le
  N-1}\widetilde{c}_{k,j_1,..,j_k}\left(\frac{1}{h}\psi _{j_1}(h^{1/2}\widehat{\omega })
\right)...
\left(\frac{1}{h}\psi _{j_k}(h^{1/2}\widehat{\omega }) \right)\\
=\sum_{k=0}^{N-1}\sum_{3\le j_1,...,j_k\le
  N-1}c_{k,j_1,..,j_k}h^{-k+\frac{j_1}{2}+...+\frac{j_k}{2}}\widehat{\omega }^{j_1+...+j_k}.
\end{multline*}
With $l =j_1+...+j_k\ge 3k$, we get with new coefficients
$c_{k,l}$:
\begin{equation}\label{3.nyft10}
  \exp^{(N)}\left(h^{1/2}\widehat{r}^{(N)}(\widehat{\omega })) \right)
  =
  \sum_{k\ge 0}\sum_{l=3k}^{3(N-1)} \, c_{k,l}h^{-k+l/2}\widehat{\omega }^l\,.
\end{equation}
With $-k+l/2=:j/2$, $j\in {\mathbb Z}$ we get
$$
\dfrac{l }{2}=\frac{j}{2}+k\le \frac{j}{2}+\dfrac{l}{3},\ \
\dfrac{l}{6}\le \frac{j}{2},
$$
\begin{equation}\label{4.nyft10}
l \le 3j,
\end{equation}
Hence,
\begin{equation}\label{1.nyft11}
\exp^{(N)}\left(h^{\frac{1}{2}}\widehat{r}^{(N)}(\widehat{\omega })
\right) =\sum_{j\ge 0}h^{\frac{j}{2}}p_j(\widehat{\omega }),
\end{equation}
where $p_j$ is a polynomial of degree $\le 3j$ and the sum is
finite. The $p_j$ also depend on $N$; $p_j=p_j^{(N)}$, but we can
apply (\ref{2.nyft10}) with $\delta =0$, to see that
\begin{equation}\label{2.nyft11}
  p_j^{(N)}(\widehat{\omega })=p_j^{(M)}(\widehat{\omega }),\hbox{
    when }M\ge N
\end{equation}
and $h^{j/2}>h^{-1+N/2},$ i.e. when $j<N-2$. In other words,
$p_j^{N}=p_j$ is independent of $N$ when $N>j+2$.

It follows that
\begin{equation}\label{2.ft10}
\e^{\rmi h^{\frac{1}{2}} \widehat r(\widehat{\omega };h)}\sim
1+h^{\frac{1}{2}}p_1(\widehat{\omega})+hp
_2(\widehat{\omega})+\ldots \hbox{ in }D(0,h^{-\delta }).
\end{equation}
where $p _j$ is a polynomial of degree $\le 3j$.

\par\medskip 
Similarly, define
\begin{equation}\label{10.ft9}
\widehat{b}(\widehat{\omega };h)=b(h^{\frac{1}{2}}\widehat{\omega };h) 
\end{equation}

\par\noindent 
then $I_{\mathrm{new}}(\zeta ;h)$ becomes
\begin{equation}\label{1.ft10}
\widehat{\mathrm{I}}(\widehat{\zeta };h)=\dfrac{-\iota h^{\frac{1}{2}}}{2\pi
  \rmi}\int_{\e^{\rmi\theta_0}{\mathbb R}}\, \dfrac{\chi
(h^\delta\widehat{\omega })}{\widehat{\zeta}-\widehat{\omega}} \, \widehat{b}(\widehat{\omega
};h) \e^{\rmi\widehat{\psi}(\widehat{\omega};h)} \, \mathrm{d}\widehat{\omega }.
\end{equation}

From the Taylor expansion of $b$ in (\ref{10.ft9}), we get
$$
\widehat{b}(\widehat{\omega };h)\sim
\widehat{b}_0(\widehat{\omega
};h)+h^{\frac{1}{2}}\widehat{b}_1(\widehat{\omega };h)+...
\hbox{ in }D(0,h^{-\delta })\,,
$$
where $b_j$ is a polynomial of degree $\le j$,
hence using also (\ref{2.ft10})
\begin{equation}\label{3.ft10}
\widehat{b} (\widehat{\omega};h) \, \e^{\rmi\widehat{\psi}(\widehat{\omega};h)}=d(\widehat{\omega};h) \, \e^{\rmi\psi _2(\widehat{\omega})}\,,
\end{equation}
where
$$
d(\widehat{\omega };h)\sim d_0(\widehat{\omega
})+h^{\frac{1}{2}}d_1(\widehat{\omega })+\ldots \, \hbox{ in } \, D(0,h^{-\delta})\,,
$$
and $d_j(\widehat{\omega })$ is a computable polynomial of degree
$\le 3j$.

\par Recall that $\psi _2(\omega )$ is given by (\ref{1,5.ft7}), (\ref{6.fid1}), hence
$\psi_2(\widehat{\omega })=\uppsi_{\mathrm{coeff}}\dfrac{\widehat{\omega }^2}{2}$,
\begin{equation}\label{4,5.ft10}
  \uppsi_{\mathrm{coeff}}=- \dfrac{\lambda \mu}{\lambda -\mu }.
\end{equation}
 We have
\begin{equation}\label{5.ft10}
  \widehat{\omega }=\dfrac{1}{\uppsi_{\mathrm{coeff}}}\partial _{\widehat{\omega }}\psi
  _2(\widehat{\omega }),
\end{equation}
and asymptotically,
\begin{equation}\label{6.ft10}
  d(\widehat{\omega };h) \e^{\rmi\psi_2(\widehat{\omega })}
  =
  c(\uppsi_{\mathrm{coeff}}^{-1}\,D_{\hat{\omega }};h)\left( \e^{\rmi\psi
      _2(\widehat{\omega })} \right),
\end{equation}
where $c$ has the same properties and the same leading term as $d$,
\begin{equation}\label{4.ft10}
c(\widehat{\omega };h)\sim c_0(\widehat{\omega
})+h^{\frac{1}{2}}c_1(\widehat{\omega })+\ldots \, \hbox{ in } \, D(0,h^{-\delta}) , 
\end{equation}
and $c_j(\widehat{\omega })$ is a computable polynomial of degree
$\le 3j$.

\par \medskip
In fact,
$$
\widehat{\omega }^k \e^{\rmi\psi _2(\widehat{\omega })}=
(\uppsi_{\mathrm{coeff}}^{-1}\,D_{\widehat{\omega }})^k\e^{\rmi\psi _2(\widehat{\omega
  })}+g_k(\widehat{\omega })\e^{\rmi\psi _2(\widehat{\omega })}
$$
where $g_k$ is a polynomial of degree $\le k-1$ and by recursion, we
find a polynomial $c_k$ of the same degree as $d_k$ such that
$$
c_k(\uppsi_{\mathrm{coeff}}^{-1}\, D_{\widehat{\omega }})(\e^{\rmi\psi _2(\widehat{\omega
  })})=d_k(\widehat{\omega })\e^{\rmi\psi _2(\widehat{\omega })}\,.
$$

\par 
Now use (\ref{1.ft10}), (\ref{3.ft10}), (\ref{6.ft10}), to get
\begin{equation}\label{7.ft10}
  \begin{split}
\widehat{\mathrm{I}}(\widehat{\zeta };h)&=\dfrac{-\iota h^{\frac{1}{2}}}{2\pi
  \rmi}\int_{\e^{\rmi\theta_0}{\mathbb R}} \dfrac{\chi (h^\delta
  \widehat{\omega })}{\widehat{\zeta
  }-\widehat{\omega }} \, d(\widehat{\omega};h) \, \e^{\rmi\psi
  _2(\widehat{\omega })} \, \mathrm{d}\widehat{\omega}\\
&=\dfrac{-\iota h^{\frac{1}{2}}}{2\pi
  \rmi}\int_{\e^{\rmi\theta_0}{\mathbb R}} \dfrac{\chi (h^\delta
  \widehat{\omega })}{\widehat{\zeta
  }-\widehat{\omega }} \, c(\uppsi_{\mathrm{coeff}}^{-1}\, D_{\widehat{\omega }};h)\left( \e^{\rmi\psi_2(\widehat{\omega })}\right) \, \mathrm{d}\widehat{\omega }\\
&=-\iota h^{\frac{1}{2}}c(\uppsi_{\mathrm{coeff}}^{-1}\, D_{\widehat{\zeta
  }};h)\left(G_{\rmi\psi_2}(\widehat{\zeta}) \right)
+{\mathcal O}(h^\infty ) \,  \hbox{ in }D(0,h^{-\delta }/4)\,,
  \end{split}
\end{equation}
where
\begin{equation}\label{8.ft10}
  G_{\rmi\psi_2}(\widehat{\zeta})=
  \dfrac{1}{2\pi \rmi}\int_{\e^{\rmi\theta_0}{\mathbb R}} 
  \dfrac{1}{\widehat{\zeta
  }-\widehat{\omega}}\left( \e^{\rmi\psi
    _2(\widehat{\omega })}\right) \, \mathrm{d}\widehat{\omega} \, \hbox{ in }D(0,h^{-\delta }/4)\,.
\end{equation}
The ${\mathcal O}(h^\infty )$ remainder comes from the cutoff and from the
asymptotic nature of $c$. We also used (when necessary) that the
contour $\e^{\rmi\theta_0}{\mathbb{R}}$ can be deformed in a fixed neighborhood
of $0$.
Here we recall that
\begin{equation}\label{9.ft10}
\widehat{\zeta }\ne 0\hbox{ and }
\widehat{\zeta } \, \hbox{ is not in a conic neighborhood of }
\e^{\rmi\theta_0}\Big( {\mathbb R}\setminus \{ 0 \} \Big)\,.
\end{equation}
\par

When $\rmi\psi_2$ is replaced by $-\frac{1}{2}\widehat{\omega}^2$ and
$\e^{\rmi\theta_0}{\mathbb R}$ by ${\mathbb R}$, we recover the
special functions $G_{l/r}$ discussed in \cite{KlSjSt23_02}
(see also \cite[Appendix B]{KlSjZe26_01}, together with the references therein, for additional details).
As in those references, we are then in the presence of two special
functions $G_{\rmi\psi_2}^{l/r}$, where
$G_{\rmi\psi_2}^l$ is defined as in (\ref{8.ft10}) with the natural orientation of $\e^{\rmi\theta_0}\mathbb{R}$ after possibly
deforming the contour $\e^{\rmi\theta_0}{\mathbb R}$ slightly so
that the deformed contour avoids $\widehat{\zeta}$ and passes with this point 
to the left.
Similarly, $G_{\rmi\psi_2}^r$ is defined with the deformed contour
passing with $\widehat{\zeta}$ to the right.

\par\smallskip 
By the residue theorem we have for $\widehat{\zeta }\in D(0,h^{-\delta
}/4)$,
\begin{equation}\label{1.ft11}
G^r_{\rmi\psi_2}(\widehat{\zeta})-G^l_{\rmi\psi_2}(\widehat{\zeta })= \,\e^{\rmi\psi_2(\widehat{\zeta} )}\,.
\end{equation}

\noindent
Similarly we can define $\widehat{\mathrm{I}}^{l,r}(\widehat{\zeta};h)$
directly from (\ref{1.ft10}) and then
\begin{equation}\label{2.ft11}
  \widehat{\mathrm{I}}^r(\widehat{\zeta})-\widehat{\mathrm{I}}^l(\widehat{\zeta})
={-\iota}h^{\frac{1}{2}} \, \widehat{b}(\widehat{\zeta};h) \, 
\e^{\rmi\widehat{\psi}\big(\widehat{\zeta};h\big)} \hbox{ in }D(0,h^{-\delta }/4)\,.
\end{equation}

\par 
From (\ref{7.ft10}), (\ref{8.ft10}), we get
under the assumption (\ref{9.ft10})
\begin{equation}\label{3.ft11}
\widehat{\mathrm{I}}(\widehat{\zeta };h)=-\iota h^{\frac{1}{2}} \,
c(\uppsi_{\mathrm{coeff}}^{-1} \, D_{\widehat{\zeta}};h)\Big(G_{\rmi\psi_2}(\widehat{\zeta})\Big) + \mathcal{O}(h^\infty) \, \hbox{
in }D(0,h^{-\delta }/4)\,,
\end{equation}
choosing the branch "$l$" for $\widehat{I}$ and $G$ when
$\Im (\e^{-\rmi\theta_0}\widehat{\zeta})>0$ and the branch "$r$" when
$\Im (\e^{-\rmi\theta_0}\widehat{\zeta})<0$.

\par 
We rewrite this expansion in terms of the Dawson-type functions
$G^l$, $G^r$ and start with a general remark (dropping the hats): Let
\begin{equation}\label{1.ft12}
\rho (\omega )=r\omega ^2/2,\ \ 0\ne r\in {\mathbb{C}}\,.
\end{equation}
Then $\{\omega \in {\mathbb{C}\setminus\{0\}};\, \Re \rho (\omega )<0 \}$ is the
disjoint union of two sectors $R_-$, $R_+$. Put
\begin{equation}\label{2.ft12}
G^{l / r}_\rho (\zeta )=\dfrac{1}{2\pi \rmi}\int_\gamma \dfrac{1}{\zeta
  -\omega } \e^{\rho (\omega )}d\omega\,,
\end{equation}
where $\gamma =a+b{\mathbb{R}}$, $b\ne 0$ is a straight line, oriented by
the natural orientation of ${\mathbb{R}}$, such that for $\gamma (t)=a+bt$,
\begin{equation}\label{3.ft12}
\gamma (t)\in R_\pm \hbox{ and }\mathrm{dist}(\gamma (t),{\mathbb
  C}\setminus R_\pm)\asymp |t|,\hbox{ when }\pm t\gg 1,
\end{equation}
\begin{equation}\label{4.ft12}\begin{split}
  &\gamma (t) \hbox{ avoids }\zeta \hbox{ and passes with that point to
  the left/right},\\ &\hbox{ when }t\hbox{ increases from }-\infty \hbox{ to
}+\infty\,.
\end{split}
\end{equation}
The value of $G_\rho ^{l/r}(\zeta )$ only depends on the homotopy
class of $\gamma $ with these properties, so $G_{\rho }^{l/r}$ are
entire functions related via the the Cauchy formula,
\begin{equation}\label{5.ft13}
G_\rho ^l(\zeta )-G_\rho ^r(\zeta )=-\e^{\rho (\zeta )}\,.
\end{equation}
These definitions extend those of $G^{l/r}=G^{l/r}_{-\zeta
  ^2/2}$, $G^{l/r}_{\rmi \psi _2}$ above. Let
\begin{equation}\label{1.ft13}
\widetilde{\rho }(\widetilde{\omega })=\widetilde{r}\widetilde{\omega
}^2/2,\ \ 0\ne \widetilde{r}\in {\mathbb{C}}\,.
\end{equation}
Then $\{\widetilde{\omega }\in \dot{{\mathbb{C}}};\, \Re \widetilde{\rho
}(\widetilde{\omega })<0 \}$ is the disjoint union of two sectors
$\widetilde{R}_-$ and $\widetilde{R}_+$. Define $G^{l
  /r}_{\widetilde{\rho }}$ as in (\ref{2.ft12}). We have
\begin{equation}\label{2.ft13}
\widetilde{\rho }(\widetilde{\omega })=\rho (\omega )\hbox{ when
}\widetilde{\omega }=(r/\widetilde{r })^{1/2}\omega\,,
\end{equation}
and we choose the branch of the square root for which
$\widetilde{R}_\pm=(r/\widetilde{r})^{1/2}R_\pm$. If $\widetilde{\zeta
}=(r/\widetilde{r})^{1/2}\zeta $, we get
\begin{equation}\label{3.ft13}
  G^{l/r}_{\widetilde{\rho }}(\widetilde{\zeta })=
\dfrac{1}{2\pi
  \rmi}\int _{\widetilde{\gamma }} \dfrac{1}{\widetilde{\zeta}
  -\widetilde{\omega} }
\e^{\widetilde{\rho} (\widetilde{\omega } )}\, {\mathrm d} \widetilde{\omega }
=\dfrac{1}{2\pi\rmi}\int _\gamma \dfrac{1}{\zeta -\omega }\e^{\rho (\omega )} \, \mathrm{d}\omega
  =G^{l/r}_\rho (\zeta )\,.
\end{equation}

\par 
We apply this to the case $\widehat{\rho }(\widehat{\omega
})=i\psi _2(\widehat{\omega })$ (replacing tildes by hats) $\rho
(\omega )=-\omega ^2/2$. We have $\rmi\psi _2(\widehat{\omega
})=\rmi \uppsi_{\mathrm{coeff}} \widehat{\omega} ^2/2=:\widehat{r}\widehat{\omega }^2/2$ with $\uppsi_{\mathrm{coeff}}$ as in (\ref{4,5.ft10}), $\rho (\omega )=r\omega ^2/2$, $r=-1$. The
change of variables in (\ref{2.ft13}) is
\begin{equation}\label{4.ft13}
\widehat{\omega }=(r/\widehat{r})^{1/2}\omega =(\rmi /\uppsi_{\mathrm{coeff}})^{1/2}\omega .
\end{equation}

In Cases $+ -$, $- -$, we have $\uppsi_{\mathrm{coeff}}>0$, hence
$\Im (\rmi/\uppsi_{\mathrm{coeff}})>0$ and we choose the branch of 
$(\rmi/\uppsi_{\mathrm{coeff}})^{1/2}$ in
the first quadrant, $0<\arg ((\rmi/\uppsi_{\mathrm{coeff}})^{1/2}) < \pi /2$.
In Case $ + +$, we have $\uppsi_{\mathrm{coeff}}<0$, hence
$\Im (\rmi/\uppsi_{\mathrm{coeff}})<0$ and we choose the branch of 
$(\rmi/\uppsi_{\mathrm{coeff}})^{1/2}$ in
the 4th quadrant, $-\pi /2<\arg ((\rmi/\uppsi_{\mathrm{coeff}})^{1/2}) < 0$. Then
(\ref{3.ft13}) gives
\begin{equation}\label{5'.ft13}
G_{\rmi\psi _2}^{l / r}(\widehat{\zeta })=G_{-\omega ^2/2}^{l /
  r}(\zeta ), \hbox{ when } \widehat{\zeta }=(\rmi \uppsi_{\mathrm{coeff}})^{1/2}\zeta\,. 
\end{equation}

\par 
We now make the same change of variable in
(\ref{6.ft10}). From (\ref{4.ft13}) we get
\begin{equation}\label{1.ft14}
\uppsi_{\mathrm{coeff}}^{-1} D_{\widehat{\omega }}=\uppsi_{\mathrm{coeff}}^{-1}(\uppsi_{\mathrm{coeff}}/\rmi)^{1/2}D_\omega 
=   (\rmi/\uppsi_{\mathrm{coeff}}) (\uppsi_{\mathrm{coeff}}/\rmi
)^{1/2}\partial _\omega = (\rmi /\uppsi_{\mathrm{coeff}})^{1/2}\partial _\omega\,,
\end{equation}
and (\ref{6.ft10}) gives
\begin{equation}\label{2.ft14}
  d(\widehat{\omega };h)\e^{\rmi\psi _2(\widehat{\omega })}=
  c((\rmi/\uppsi_{\mathrm{coeff}})^{1/2}\partial _\omega ;h)(\e^{-\omega ^2/2})\,.
\end{equation}
Substitution in (\ref{7.ft10}) gives
\begin{equation}\label{3.ft14}
  \widehat{\mathrm{I}}^{l/r}(\widehat{\zeta };h)=-\iota 
  h^{1/2}c((\rmi/\uppsi_{\mathrm{coeff}})^{1/2}\partial _{\zeta^\dagger };h)(G_{-(\zeta^\dagger )
    ^2/2}^{l/r}(\zeta^\dagger ))+{\mathcal O}(h^\infty ) \, \hbox{ in }D_{\widehat{\zeta }}(0,h^{-\delta }/4)\,,
\end{equation}
where
\begin{equation}\label{4.ft14}
\widehat{\zeta }=(\rmi/\uppsi_{\mathrm{coeff}})^{1/2}\zeta^\dagger\,.
\end{equation}

\begin{prop}\label{1ft15} Recall the expression (\ref{1.ft9}) for  $\mathrm{I}(\zeta ,1)$,
where $b$, $\psi $ fulfill (\ref{1,5.ft7}), (\ref{8.ft7})--(\ref{1.ft8}). 
Let $\psi _2(\omega )=\uppsi_{\mathrm{coeff}} \, \omega ^2/2$ be the leading term in the Taylor expansion (\ref{5.ft9}) of $\psi $. 
Here $\uppsi_{\mathrm{coeff}}$ is
given in (\ref{4,5.ft10}).

\par 
We make the dilation $\omega =h^{1/2}\widehat{\omega }$ and
define $\widehat{\zeta }$ by $\zeta =h^{1/2}\widehat{\zeta }$. Define
$\widehat{\psi }$ as in (\ref{4.ft9}). Let $0\le \delta <1/6 $. Then
$$
\widehat{\psi }(\widehat{\omega })=\frac{1}{h}\psi
(h^{\frac{1}{2}}\widehat{\omega })=\psi _2(\widehat{\omega })+{\cal
  O}(h^{\frac{1}{2}-3\delta })\hbox{ in }D(0,h^{-\delta })\,.
$$
Put $\widehat{b}(\widehat{\omega };h)=b(h^{1/2}\widehat{\omega };h)$
and define $\widehat{I}(\widehat{\zeta };h)$ as in (\ref{1.ft10}). Then
\begin{equation}\label{1.ft15}
\widehat{\mathrm{I}}(\widehat{\zeta };h)-\mathrm{I}(\zeta ;h)={\mathcal
  O}(\e^{-h^{-2\delta }/{\mathcal O}(1)}),\ \ \zeta \in
D(0,\dfrac{1}{4}h^{\frac{1}{2}-\delta })\,.
\end{equation}
We have asymptotically in $D(0,h^{-\delta })$,
\begin{equation}\label{2.ft15}
\widehat{b}(\widehat{\omega };h)\e^{\rmi\widehat{\psi }(\widehat{\omega
  };h)}=c(\uppsi_{\mathrm{coeff}}^{-1} \, D_{\widehat{\omega }};h)\left(\e^{\rmi\psi
    _2(\widehat{\omega })} \right)\,,
\end{equation}
where $\widehat{c}(\widehat{\omega };h)\sim c_0(\widehat{\omega
})+h^{1/2}c_1(\widehat{\omega })+...$ in $D(0,h^{-\delta })$ and $c_j(\widehat{\omega })$ is a polynomial of degree
$\le 3j$ (as in
(\ref{4.ft10})).

\par 
Uniformly for $\widehat{\zeta }\in D(0,h^{-\delta }/4)$
satisfying (\ref{9.ft10}),
\begin{equation}\label{3.ft15}\begin{split}
\mathrm{I}(\zeta ,1)  
&=-\iota h^{\frac{1}{2}}c(\uppsi_{\mathrm{coeff}}^{-1} \, D_{\widehat{\zeta
  }};h)\left(G_{\rmi\psi_2}(\widehat{\zeta}) \right)
+{\mathcal O}(h^\infty )\\
&=
 -\iota  h^{1/2}c((\rmi/\uppsi_{\mathrm{coeff}})^{1/2}\partial _{\zeta^\dagger} ;h)(G^{l/r}_{-\omega^2/2}(\zeta^\dagger ))+{\mathcal O}(h^\infty )\,,
  \end{split}
\end{equation}
where
$
\widehat{\zeta }=(\rmi/\uppsi_{\mathrm{coeff}})^{1/2}\zeta ^\dagger .
$
The functions $G_\rho =G_\rho ^{l/r}$ are defined by line integrals in
(\ref{8.ft10}), (\ref{2.ft12}) and we take $G_{..}=G_{..}^l$ when $\Im
(\e^{-\rmi\theta_0}\widehat{\zeta })>0$ and
$G_{..}=G_{..}^r$ when $\Im
(\e^{-\rmi\theta_0}\widehat{\zeta })<0$.
\end{prop}

We compute explicitly the leading terms. Start from \eqref{2.ft8} and apply stationary phase as in \eqref{7.ft7}-\eqref{9.ft7}. As in \eqref{1.ft9}, \eqref{2.ft8} we have 
\begin{equation}\label{3.ft16}
J(\omega)=h^{\frac12} \, b(\omega;h) \, \e^{\frac{\rmi}{h}\varphi(\omega,\widetilde{\omega}_c(\omega)}\,,   
\end{equation}
\begin{equation}\label{3.ft17}
   b(\omega;h)=b_0(\omega)+\mathcal{O}(h)\,, 
\end{equation}
\begin{equation}\label{3.ft18}
   b_0(\omega)=\frac{\sqrt{2\pi} \, a_0(\omega,\widetilde{\omega}_c(\omega))}{\sqrt{\partial^2_{\widetilde{\omega}}\phi(\omega,\widetilde{\omega}_c(\omega)/\rmi}}\,, 
\end{equation}
where $a(\omega,\widetilde{\omega};h)=a_0(\omega,\widetilde{\omega})+\mathcal{O}(h)$.

\medskip
By \eqref{7.fid1}, we have
\begin{equation}\label{3.ft19}
 \partial^2_{\widetilde{\omega}}\phi(0,0)=  \partial^2_{\widetilde{\omega}}\phi_2=\frac{\lambda-\mu}{4}\,,  
\end{equation}
hence
\begin{equation}\label{3.ft20}
b_0(0)=\frac{\sqrt{2\pi}\, a_0(0,0)}{\sqrt{\frac{\lambda-\mu}{4\rmi}}}\,.
\end{equation}

\medskip
By the general rule in \eqref{stph.2} we choose the branch of the square root in the denominator for which
$$
\mathrm{arg}\sqrt{\frac{\lambda-\mu}{4\rmi}}\in ]-\frac{\pi}{4},\frac{\pi}{4}[-\widetilde{\theta}_0\,.
$$

In Cases $+ +, + -$, we have $\lambda-\mu>0$ and $\widetilde{\theta}_0$ is in the 1st quadrant. Then 
\begin{equation}\label{3.ft21}
    \mathrm{arg}\sqrt{\frac{\lambda-\mu}{4\rmi}}=-\frac{\pi}{4}\,.
\end{equation}

In Case $- -$, we ave $\lambda-\mu<0$ and $\widetilde{\theta}_0$ is in the 4th quadrant. Then 
\begin{equation}\label{3.ft22}
    \mathrm{arg}\sqrt{\frac{\lambda-\mu}{4\rmi}}=\frac{\pi}{4}\,.
\end{equation}

This fixes the choice of branch of ${\sqrt{\partial^2_{\widetilde{\omega}}\phi(\omega,\widetilde{\omega}_c(\omega)/\rmi}}$ for small $\omega\not=0$ and we get \eqref{7.ft7}-\eqref{9.ft7} with 
\begin{equation}\label{3.ft23}
\mathrm{arg}{\sqrt{\partial^2_{\widetilde{\omega}}\phi(0,\widetilde{\omega}_c(0)/\rmi}}=
\begin{cases}
-\dfrac{\pi}{4} \quad & \hbox{ in Cases } \,\, + +, + -\\[7pt]
 \, \,\, \dfrac{\pi}{4} \quad & \hbox{ in Case } \,\, - -
\end{cases}\,,
\end{equation}
    
From \eqref{3.ft20}, we get

\begin{equation}\label{3.ft24}
    b_0(0)=\frac{2\sqrt{2\pi}\, a_0(0,0)}{|\lambda-\mu|^{1/2}}\times
    \begin{cases}
        \e^{\rmi\frac{\pi}{4}} \quad & \hbox{ in Cases } \,\, + +, + -\\[7pt]
        \e^{-\rmi\frac{\pi}{4}} \quad & \hbox{ in Case } \,\, - -
    \end{cases}\,.
\end{equation}

We use this in \eqref{1.ft9}, transform $I(\zeta,1)$ to $I_{\mathrm{new}}(\zeta)$ in \eqref{3.ft9}, modifying the integral by $\mathcal{O}\Big(\e^{-\frac{h^{-2\delta}}{\mathcal{O}(1)}}\Big)$, where 
we assume that $|\zeta|\ll h^{\frac{1}{2}-\delta}$. Here $\psi(\omega)=\phi(\omega,\widetilde{\omega}_c(\omega))$. Dilate:
$\omega=h^{\frac12}\widehat{\omega}$, $\zeta=^{\frac12}\widehat{\zeta}$ and define $\widehat{\psi}(\widehat{\omega})=\psi_2(\widehat{\omega})+\mathcal{O}(h^{\frac32})$ as in \eqref{4.ft9}.

\medskip\noindent
We get the new expression \eqref{1.ft10} for $I_{\mathrm{new}}(\zeta)$. By considering Taylor expansions we can replace $\widehat{b}(\widehat{\omega};h)\, \e^{\rmi\widehat{\psi}(\widehat{\omega};h)}$ by $d(\widehat{\omega};h) \, \e^{\rmi\psi_2(\widehat{\omega})}(+\mathcal{O}(h^\infty))$, see \eqref{3.ft10}, where we notice that $d(0)=\widehat{b}_0(0)=b(0)$.

\medskip
Now recall the assumptions \eqref{9.ft10} and restrict the attention to the small $\varepsilon$ limit, i.e.
$$
\varepsilon\leq h^\delta \Longleftrightarrow |\zeta|\leq h^{\delta+\frac{1}{2}}\Longleftrightarrow |\widehat \zeta|
\leq h^\delta\,.
$$
Then $\psi_2(\widehat{\zeta})=\psi_2(0)+\mathcal{O}(h^\delta)$ and \eqref{7.ft10} give 
\begin{equation*}
\begin{split}
     I(\zeta,1)&=I(\widehat{\zeta};h)+\mathcal{O}(h^{\frac{1}{2}+\delta}) \\[7pt]
     &=\mathcal{O}(h^{\frac{1}{2}+\delta})-\iota h^{\frac{1}{2}}b_0(0)\times
     \begin{cases}
     G^l_{\rmi \psi_2}(0)\,, &\quad \mathrm{Im}(\zeta \e^{-\rmi \theta_0})>0\\[7pt]
     G^r_{\rmi \psi_2}(0)\,, &\quad \mathrm{Im}(\zeta \e^{-\rmi \theta_0})<0\\
     \end{cases}\,.
\end{split}
\end{equation*}
Here we use \eqref{3.ft24} and the fact that
$$
\iota=\begin{cases}
    \, 1 \quad &\hbox{in Case} \, + +\\
    -1 \quad &\hbox{in Cases} \, - -, + -
\end{cases}
$$
to get 
\begin{equation}\label{3.ft25}
 \begin{split}
&\mathrm{I}(\zeta,1)+\mathcal{O}(h^{\frac{1}{2}+\delta})=\\[10pt]
&h^{\frac{1}{2}}\,
 \dfrac{2\sqrt{2\pi}\, a(0,0)}{\sqrt{\vert\lambda -\mu\vert}}\times
 \begin{cases}
 -\e^{\mathrm{i} \frac{\pi}{4}} \, G_{\rmi \psi_2}^l(0)\, &\mathrm{if} \quad \mathrm{Im}\big(\zeta\e^{-\mathrm{i}\theta_0}\big)>0
  \quad \hbox{ in Case } + +\\[10pt]
-\e^{\mathrm{i} \frac{\pi}{4}} \, G_{\rmi \psi_2}^r(0)\, &\mathrm{if} \quad \mathrm{Im}\big(\zeta\e^{-\mathrm{i}\theta_0}\big)<0 \quad \hbox{ in Case } + +\\[10pt]
\e^{\mathrm{i} \frac{\pi}{4}} \, G_{\rmi \psi_2}^l(0)\, &\mathrm{if} \quad \mathrm{Im}\big(\zeta\e^{-\mathrm{i}\theta_0}\big)>0
  \quad \hbox{ in Case } + -\\[10pt]
\e^{\mathrm{i} \frac{\pi}{4}} \, G_{\rmi \psi_2}^r(0)\, &\mathrm{if} \quad \mathrm{Im}\big(\zeta\e^{-\mathrm{i}\theta_0}\big)<0
  \quad \hbox{ in Case } + -\\[10pt]
 \e^{-\mathrm{i} \frac{\pi}{4}} \, G_{\rmi \psi_2}^l(0)\, &\mathrm{if} \quad \mathrm{Im}\big(\zeta\e^{-\mathrm{i}\theta_0}\big)>0
  \quad \hbox{ in Case } - -\\[10pt]
\e^{-\mathrm{i} \frac{\pi}{4}} \, G_{\rmi \psi_2}^r(0)\, &\mathrm{if} \quad \mathrm{Im}\big(\zeta\e^{-\mathrm{i}\theta_0}\big)<0
  \quad \hbox{ in Case } - - \\
 \end{cases}\,.
   \end{split}
\end{equation}

\section{The term \texorpdfstring{$\mathrm{II}(\zeta ,1)$}{mathrm{II}(zeta ,1)} in (\ref{5.dsto5})}\label{II}
\setcounter{equation}{0}

Under the assumptions in Section \ref{Sto} we will work with the term
$\mathrm{II}(\zeta ,1)$, also given in (\ref{5.mod4}) with $\theta
=1$ (and we shall replace $\widetilde{\theta }$ there by simply
$\theta$). Recall that $\omega$, $\widetilde{\omega }$ are now
replaced by $\zeta $, $\widetilde{\zeta }$.

Moreover, recall the formula (\ref{7.fid1}) for $\phi _2$, where we use
(\ref{1.fid2}), (\ref{1,5.fid2}). Then use \eqref{1.fid4} to replace $s_\pm$,
$\widetilde{s}_\pm$ by $f, \widetilde f, g, \widetilde g$. We get:

\begin{itemize}
    \item In Case $++$:
\begin{equation}\label{omega_phi_f,g++}
  \begin{split}
   & \begin{cases}
      \zeta =g \, \e^{\rmi\pi /4}+f \, \e^{-\rmi\pi /4}\\
      \widetilde{\zeta }+\dfrac{\lambda +\mu }{\lambda -\mu }\zeta
      =\widetilde{f}\, \e^{\rmi\pi /4}+\widetilde{g}\, \e^{-\rmi\pi /4}
    \end{cases}\,,
    \\[5pt]
    \phi _2 &=
     \left(-\dfrac{\lambda \mu }{\lambda -\mu
      }f\, g+\dfrac{\lambda -\mu}{4}\widetilde f \widetilde g\right)+\rmi \Big(\dfrac{\lambda \mu }{2(\lambda -\mu)}(
      f^2-g^2)+\dfrac{\lambda -\mu}{8}(\widetilde{f}^2-\widetilde{g}^2)\Big)\,.
  \end{split}
\end{equation}

\item In Case $--$:
\begin{equation}\label{omega_phi_f,g--}
  \begin{split}
   & \begin{cases}
      \zeta =f \e^{\rmi\pi /4}+g\e^{-\rmi\pi /4}\\
      \widetilde{\zeta }+\dfrac{\lambda +\mu }{\lambda -\mu }\zeta
      =\widetilde{g}\e^{\rmi\pi /4}+\widetilde{f}\e^{-\rmi\pi /4}
    \end{cases},
    \\
    \phi _2 & =
    \left(-\dfrac{\lambda \mu }{\lambda -\mu
      }fg+\dfrac{\lambda -\mu}{4}\widetilde f \widetilde g\right)-\rmi \Big(\dfrac{\lambda \mu }{2(\lambda -\mu)}(
      f^2-g^2)+\dfrac{\lambda -\mu}{8}(\widetilde{f}^2-\widetilde{g}^2)\Big)\,.
  \end{split}
\end{equation}

\item In Case $+-$:
\begin{equation}\label{omega_phi_f,g+-}
  \begin{split}
   & \begin{cases}
      \zeta =f \e^{\rmi\pi /4}+g \e^{-\rmi\pi /4}\\
      \widetilde{\zeta }+\dfrac{\lambda +\mu }{\lambda -\mu }\zeta
      =\widetilde{f} \e^{\rmi\pi /4}+\widetilde{g} \e^{-\rmi\pi /4}
    \end{cases},
    \\
    \phi_2 &=
     \left(-\dfrac{\lambda \mu }{\lambda -\mu
      }fg+\dfrac{\lambda -\mu}{4}\widetilde f \widetilde g\right)+\rmi \Big(\dfrac{\lambda \mu }{2(\lambda -\mu)}(
      f^2-g^2)+\dfrac{\lambda -\mu}{8}(\widetilde{f}^2-\widetilde{g}^2)\Big)\,.
  \end{split}
\end{equation}

\end{itemize}

For future reference, notice that 
\begin{equation}\label{phiphi_2}
    \phi=\phi_2+\mathcal{O}\big(f,\widetilde{f},g,\widetilde{g}\big)\,,
\end{equation}
by \eqref{0.fid1}, \eqref{1.fid4}.

\par\medskip
We next discuss restrictions to $\Gamma (\theta )$, and we use from
now on the assumption that $\ell =0$. Recall that (\ref{2.fid7}),
(\ref{3,5.fid7}), (\ref{4.fid7}), (\ref{5,5.fid7}) give expressions for
$\widetilde{f}$, $\widetilde{g}$ as linear forms in $f,\, g$ with
coefficients that are first order polynomials in $1/(1-\theta )$ and
in $(1-\theta)$ respectively. We have in Cases $++$, $--$,
\begin{equation}\label{(f,g)tilde(f,g)++}
  \begin{cases}
\widetilde{f}=\dfrac{1}{1-\theta }\dfrac{\lambda +\mu }{\lambda -\mu
}(g-kf)+\mathrm{Const.\,}f\\
\widetilde{g}=g-kf+\mathrm{Const.\,}(1-\theta )f
  \end{cases}\,,
\end{equation}
and in Case $+-$,
\begin{equation}\label{(f,g)tilde(f,g)+-}
  \begin{cases}
\widetilde{f}=\dfrac{1}{1-\theta }(g-kf)+\mathrm{Const.\,}f\\
\widetilde{g}=\dfrac{\lambda +\mu }{\lambda -\mu }(g-kf)+\mathrm{Const.\,}(1-\theta )f
  \end{cases}\,.
\end{equation}

Let $\widetilde{\zeta }(\zeta ,\theta )$ be determined by $(\zeta
,\widetilde{\zeta }(\zeta ,\theta ))\in \Gamma (\theta )$ when $0\le
\theta <1$. Combining (\ref{1.fid2}), (\ref{fgs++}), (\ref{fgs--}),
(\ref{fgs+-}), we get
\begin{equation}\label{zetatilde(zeta)1}
  \widetilde{\zeta }(\zeta ,\theta )=
  \begin{cases}
\widetilde{f} \e^{\rmi\pi /4}+\widetilde{g} \e^{-\rmi\pi /4}+{\mathcal O}(f,g)\quad\hbox{
  in Case }++
  \\
\widetilde{g} \e^{\rmi\pi /4}+\widetilde{f} \e^{-\rmi\pi /4}+{\mathcal O}(f,g)\quad\hbox{
  in Case }--
  \\
\widetilde{f} \e^{\rmi\pi /4}+\widetilde{g} \e^{-\rmi\pi /4}+{\mathcal O}(f,g)\quad\hbox{
  in Case }+-\\
  \end{cases}\,.
\end{equation}
Here the remainder is linear in $(f,g)$ with rational coefficients.

\par\medskip\noindent 
Then using (\ref{6.fid7}), (\ref{7.fid7}), now with $\ell =0$,
\begin{equation}\label{zetatilde(zeta)2}
  \widetilde{\zeta }(\zeta ,\theta )=
  \begin{cases}
\dfrac{\lambda +\mu }{\lambda -\mu }(g-k \,f)\dfrac{\e^{\rmi\pi /4}}{1-\theta
}+{\mathcal O}(1)(f,g)\quad &\hbox{ in Case }++\\
\dfrac{\lambda +\mu }{\lambda -\mu }(g-k \,f)\dfrac{\e^{-\rmi\pi /4}}{1-\theta
}+{\mathcal O}(1)(f,g)\quad &\hbox{ in Case }--\\
(g-k \,f)\dfrac{\e^{\rmi\pi /4}}{1-\theta} +{\mathcal O}(1)(f,g)\quad &\hbox{ in Case }+-\\
  \end{cases}\,.
\end{equation}

\par\smallskip
Let $\varphi_2={\rmi{\phi _2}_\vert}_{\Gamma (\theta )}$, expressed
as a function of $(\theta ,f,g)$. Using (\ref{omega_phi_f,g++}),
(\ref{omega_phi_f,g--}), (\ref{omega_phi_f,g+-}),  \eqref{(f,g)tilde(f,g)++}, \eqref{(f,g)tilde(f,g)+-}, we get:

\begin{itemize}
\item In Case $++$:
\begin{equation}\label{varphi2++}
\varphi_2=\dfrac{-1}{8(1-\theta )^2}\dfrac{(\lambda +\mu )^2}{\lambda
  -\mu }(g-kf)^2+{\mathcal O}\big(\dfrac{1}{1-\theta }\big)\,,
\end{equation}

\item In Case $--$:
\begin{equation}\label{varphi2--}
\varphi_2=\dfrac{1}{8(1-\theta )^2}\dfrac{(\lambda +\mu )^2}{\lambda
  -\mu }(g-kf)^2+{\mathcal O}\big(\dfrac{1}{1-\theta }\big)\,,
\end{equation}

\item In Case $+-$:
\begin{equation}\label{varphi2+-}
\varphi_2=\dfrac{-1}{8(1-\theta )^2}(\lambda
  -\mu )(g-kf)^2+{\mathcal O}\big(\dfrac{1}{1-\theta }\big)\,,
\end{equation}
\end{itemize}

\noindent
where the terms ${\mathcal O}\big(1/(1-\theta )\big)$ are quadratic forms in
$(f,g)$ with coefficients that are rational functions in $\theta $
with no pole away from $\theta=1$.

\par\medskip
We next restrict the last factor $=:J$ in (\ref{5.mod4}) to $\Gamma (\theta
)$, given in (\ref{lf5mod4++}), (\ref{lf5mod4- -}),
(\ref{lf5mod4+-}). Using also (\ref{(f,g)tilde(f,g)++}),
(\ref{(f,g)tilde(f,g)+-}), we get (now with $\theta $ instead of
$\widetilde{\theta }$):

\begin{itemize}

\item In Case $++$:
\begin{equation}\label{lf5mod4theta++}
J(\theta ,f,g)=-2\rmi\dfrac{\e^{\rmi\pi /4}}{(1-\theta )^2}\dfrac{\lambda +\mu }{\lambda -\mu
}(g-k f)+{\mathcal O}\big(\dfrac{1}{1-\theta }\big)\,,
\end{equation}
    
\item In Case $--$:
\begin{equation}\label{lf5mod4theta--}
J(\theta ,f,g)=-2\rmi\dfrac{\e^{-\rmi\pi /4}}{(1-\theta )^2}\dfrac{\lambda +\mu }{\lambda -\mu
}(g-kf)+{\mathcal O}\big(\dfrac{1}{1-\theta }\big)\,,
\end{equation}
    
\item In Case $+-$:
\begin{equation}\label{lf5mod4theta+-}
J(\theta ,f,g)=2\dfrac{\e^{-\rmi\pi /4}}{(1-\theta )^2}(g-kf)+{\mathcal O}\big(\dfrac{1}{1-\theta }\big)\,.
\end{equation}
    
\end{itemize}
Here the terms ${\mathcal O}\big(1/(1-\theta )\big)$ are linear forms in $f,g$ with
coefficients that are rational functions of $\theta $ with no pole
outside $\theta =1$.

\par\medskip 
Let
\begin{equation}\label{nyII.0}
\varphi=\varphi (\theta ,f,g)={{\rmi\phi }_\big\vert}_{\Gamma (\theta )}\,.
\end{equation}
Then (\ref{5.mod4}) gives
\begin{equation}\label{nyII.1}
\mathrm{II}(\zeta ,1)=\dfrac{1}{2\rmi}\int_0^1 a(\theta ,f,g;h)\chi (\theta
,f,g)\, \e^{\frac{1}{h}\varphi (\theta ,f,g)}\, J(\theta ,f,g)\, \mathrm{d}\theta\,, 
\end{equation}
where $a(\theta ,f,g;h)$ denotes the restriction to $\Gamma (\theta )$
and similarly for $\chi $.

\par\medskip
Make the change of variables
\begin{equation}\label{nyII.2}
[0,1[\ni \theta \longmapsto t=\dfrac{1}{1-\theta }\in [1,+\infty [\,,
\end{equation}
with
$ \mathrm{d}t=(1-\theta )^{-2}\, \mathrm{d}\theta $, $\mathrm{d}\theta =t^{-2}\, \mathrm{d}t$. 
Then we get
\begin{prop}\label{nyInte1}
  Under the above assumptions,
\begin{equation}\label{nyII.4}
  \mathrm{II}(\zeta ,1)=\dfrac{1}{2\rmi}\int_1^\infty  a(t ,f,g;h)\chi (t,f,g)
  \, \e^{\frac{1}{h}\varphi (t,f,g)} \, \dfrac{J(t ,f,g)}{t^2} \, \mathrm{d}t 
\end{equation}
writing $a(t ,f,g;h)$ instead of $a(\theta  ,f,g;h)$ for the
restriction to $\Gamma (\theta )=\Gamma (1-1/t)$, and similarly for
$\chi $, $J$ and $\varphi$.
Here
\begin{equation}\label{nyII.5}
  \dfrac{J(t,f,g)}{t^2}
  =\begin{cases}
-2\rmi\, \e^{\rmi\pi /4}\dfrac{\lambda +\mu }{\lambda -\mu
}(g-kf)+{\mathcal O}\big(\dfrac{|\zeta|}{t}\big)\quad &\hbox{ in Case }++
\\[7pt]
-2\rmi\, \e^{-\rmi\pi /4}\dfrac{\lambda +\mu }{\lambda -\mu
}(g-kf)+{\mathcal O}\big(\dfrac{|\zeta|}{t}\big)\quad 
&\hbox{ in Case }--\\[7pt]
2\, \e^{-\rmi\pi /4}(g-k \, f)+{\mathcal O}\big(\dfrac{|\zeta|}{t}\big)\quad &\hbox{ in Case }+-
  \end{cases}\,,
\end{equation}
where ${\mathcal O}(|\zeta|/t)$ are linear in $f,g$ with coefficients that are
rational functions of $t$, with no pole away from $t=0$.
\end{prop}

\begin{prop}\label{nyInte2}
Expressions  (\ref{varphi2++}), (\ref{varphi2--}), (\ref{varphi2+-}) show that
 \begin{equation}\label{nyII.6}
\varphi_2 (t,f,g)=
\begin{cases}
-\dfrac{(g-kf)^2}{8} \, \dfrac{(\lambda +\mu )^2}{\lambda
  -\mu } \, t^2+{\mathcal O}\big(1+|t|\big)\quad &\hbox{ in Case }++\\[7pt]
\dfrac{(g-kf)^2}{8} \,\,\, \dfrac{(\lambda +\mu )^2}{\lambda
  -\mu }t^2+{\mathcal O}\big(1+|t|\big)\quad &\hbox{ in Case }--\\[7pt]
-\dfrac{(g-kf)^2}{8} \,\,\, (\lambda
  -\mu ) t^2+{\mathcal O}\big(1+|t|\big)\quad &\hbox{ in Case }+-
\end{cases}\,,
  \end{equation}
  as a function of $t,f,g$, where the terms ${\mathcal O}\big(1+|t|\big)$ are
  quadratic forms in $(f,g)$ with coefficients that are rational
  functions in $t$ with no pole away from $t=0$. 
\end{prop}

\par\medskip
Recall that $f$, $g$ are  linear forms in $\zeta $. By
(\ref{1.fid2}) (with $\omega $, $\widetilde{\omega }$ replaced by
$\zeta $, $\widetilde{\zeta }$) and (\ref{1.fid4}), we know that
$|\zeta |=|(f,g)|$. The assumption (\ref{01.mod3}) tells us that
$|g-kf|\asymp |\zeta |$. Write $(f,g)=|\zeta
|(\widehat{f},\widehat{g})$, $\zeta =|\zeta |\sigma $ so that
$|\sigma |=|(\widehat{f},\widehat{g})|=1$
and $\widehat{f}$, $\widehat{g}$ are positively homogeneous of degree 0
as functions of $\zeta $ and $|\widehat{g}-k\widehat{f}|\asymp 1$. In
(\ref{nyII.6}) we factor out $|\zeta |^2$ and complete the squares in
the $t$-polynomial part. This gives
\begin{equation}\label{nyII.7}
  \varphi_2(t,f,g)=|\zeta |^2\times
  \begin{cases}
-\dfrac{(\lambda +\mu )^2}{\lambda -\mu
} \, \dfrac{(\widehat{g}-k\widehat{f})^{2}}{8}\big(t-t_c\big)^2+\vartheta(t)\quad &\hbox{ in Case
}++\\[10pt]
\dfrac{(\lambda +\mu )^2}{\lambda -\mu
} \,\, \dfrac{(\widehat{g}-k\widehat{f})^{2}}{8} \, \big(t-t_c\big)^2+\vartheta(t)\quad &\hbox{ in Case
}--\\[10pt]
-(\lambda -\mu )\, \dfrac{(\widehat{g}-k\widehat{f})^{2}}{8}\big(t-t_c\big)^2+\vartheta(t)\quad &\hbox{ in Case
}+-
 \end{cases}\,,
\end{equation}
where $t_c=t_c(\widehat{f},\widehat{g})$ is smooth and
$\vartheta(t)=\vartheta(t,f,g)={\mathcal O}(1)$ is a rational function in $t$ with
smooth coefficients without poles away from $t=0$.

\par\bigskip\noindent
Summing up the discussion, we have
\begin{prop}\label{nyInte3}
  We have
  \begin{equation}\label{nyII.8}
\mathrm{II}(\zeta ,1)=\dfrac{1}{2\rmi}\int_1^\infty  b(t,\zeta ;h) \, \e^{\frac{1}{h}\big(|\zeta|^2\varphi_2(t,\sigma)+\mathcal{O}((f,g,\widetilde{f},\widetilde{g})^3)\big)} \,  \mathrm{d}t\,,
\end{equation}
where
\begin{equation}\label{nyII.9}
b(t,\zeta ;h)=b(t,f,g;h)=a(t,f,g;h) \, \chi (t,f,g) \, \dfrac{J(t,f,g)}{t^2}\,.
\end{equation}
Here $\dfrac{J(t,f,g)}{t^2}$ is given in (\ref{nyII.5}) of Proposition \ref{nyInte1}. 
Cf. \eqref{phiphi_2}, \eqref{(f,g)tilde(f,g)++} and \eqref{(f,g)tilde(f,g)+-}. 
Here the cutoff function $\chi$ satisfies \eqref{6.ft7}.
\end{prop}

\begin{dref}\label{1add1}
  For $T_0\in \mathbb{R}$, we put
\begin{align}\label{4.add2}
 \mathbb{S}^m=\mathbb{S}^m([T_0,+\infty[)&=(1+t)^m\mathbb{S}^0([T_0,+\infty [)\nonumber\\
 &=\big\{u\in C^\infty([T_0,+\infty[);\, \partial_t^ku=\mathcal{O}((1+t)^{m-k}),\, \forall k\in \mathbb{N}\big\}\,.
 \end{align}
 Here $m\in \mathbb{R}$. If $F(t)>0$, $T_0\leq t<\infty,$ we put $F\mathbb{S}^m=\{Fu;\, u\in \mathbb{S}^m\}$. Clearly
\begin{equation}\label{5.add2}
   (1+t)^n \mathbb{S}^m=\mathbb{S}^{m+n}\,.
\end{equation} 
\end{dref}

\subsection{Intermediate values of \texorpdfstring{$\varepsilon$}{varepsilon}{}}

Set $\varepsilon :=\dfrac{|\zeta|}{\sqrt{h}}>0$. The case
$\varepsilon \ge h^{-\delta }$ for some small but fixed $\delta >0$
has been treated in Section \ref{le}, and we shall next study
the case when $\varepsilon \, $ is of the order of 1, or more
precisely when
\begin{equation}\label{II.39,6}
h^\delta \le \varepsilon \,    \le h^{-\delta }\,,
\end{equation}
for some small fixed $\delta >0$. In this case we will not try to get
asymptotics for the integral in the left hand side of (\ref{nyII.8})
over the whole half line $[1,+\infty [$ but rather 
over a half line $[T,+\infty [$ for a suitable not too large $T>1$ and leave the integral over $[1,T]$ for a numerical study. 

\par\medskip\noindent
We assume that $\zeta ={\mathcal O}(1)$ and as
in (\ref{01.mod3}) that
$\zeta \in \mathbb{C}\setminus V$, where $V$ is a conical open neighborhood in
$\mathbb{C}\setminus \{0 \}$ of $\e^{i\theta _0}{\dot{\mathbb{R}}}$. Then, by the presence of $\chi$ and \eqref{(f,g)tilde(f,g)++}, \eqref{(f,g)tilde(f,g)+-},
\begin{equation}\label{II.39,8}
\mathrm{supp}(b(\cdot ,\zeta))
\subset \Big[0,\dfrac{C}{|\zeta|}\Big],\quad \hbox{ for some } C>0\,. 
\end{equation}

\noindent
One has $\partial_t^k(a\chi)(t,\zeta;h)=\mathcal{O}(t^{-k}),$ $\forall k\in\mathbb{N}$\,,
hence,
 $$
(a\chi ) (t,f,g ;h)\in \bigcap_{\delta >0}\mathbb{S}^0 ([\delta
,+\infty [)=:{S}^0(]0,+\infty [)\,.
 $$
 It follows from Proposition \ref{nyInte1} that 
 \begin{equation}\label{1.add1}
   \dfrac{b}{|\zeta |}\in
   {S}^0(]0,+\infty [)\,.
 \end{equation}

\par\medskip\noindent
We next look at $\varphi_2$. Recall (\ref{nyII.7}):
\begin{equation}\label{ny2.add1}
  \varphi_2(t,\widehat{f},\widehat{g}) \equiv \vert \zeta\vert^2\times 
  \begin{cases}
-\dfrac{(\lambda +\mu )^2}{\lambda -\mu
} \, \dfrac{(\widehat{g}-k\widehat{f})^{2}}{8} \, (t-t_c)^2+\vartheta(t) \quad &\hbox{ in Case }++\\[10pt]
{} \, \dfrac{(\lambda +\mu )^2}{\lambda -\mu
} \, \dfrac{(\widehat{g}-k\widehat{f})^{2}}{8} \, (t-t_c)^2+\vartheta(t)\quad &\hbox{ in Case }--\\[10pt]
-(\lambda -\mu ) \, \dfrac{(\widehat{g}-k\widehat{f})^{2}}{8} \, (t-t_c)^2+\vartheta(t)\quad 
&\hbox{ in Case }+-
  \end{cases}\quad \mathrm{mod} \, S^{0}\big(]0,+\infty [\big)\,,
\end{equation}
with $\vartheta(t)$ as described after \eqref{nyII.7}.
Then
\begin{equation}\label{ny3.add1}
  \partial _t\varphi_2(t,\widehat{f},\widehat{g})\equiv
  \vert \zeta\vert^2\times \begin{cases}
-\dfrac{(\lambda +\mu )^2}{\lambda -\mu
} \, \dfrac{(\widehat{g}-k\widehat{f})^{2}}{4} \, (t-t_c)+\partial_t\vartheta(t)\quad &\hbox{ in Case
}++\\[10pt]
{}\, \dfrac{(\lambda +\mu )^2}{\lambda -\mu
} \, \dfrac{(\widehat{g}-k\widehat{f})^{2}}{4} \, (t-t_c)+\partial_t\vartheta(t)\quad &\hbox{ in Case
}--\\[10pt]
-(\lambda -\mu ) \, \dfrac{(\widehat{g}-k\widehat{f})^{2}}{4} \, (t-t_c)+\partial_t\vartheta(t)\quad &\hbox{ in Case
}+-
  \end{cases}\quad \mathrm{mod} \, S^{-2}\big(]0,+\infty [\big)\,.
\end{equation}

\par\noindent
We have 
\begin{equation}\label{ny4.add1}
  \partial_t\varphi_2(t,\sigma)\in \mathbb{S}^1\big(]0,+\infty [\big)\,,
\end{equation}
\begin{equation}\label{ny5.add1}
-\partial_t\Re \varphi_2\asymp\big\vert \partial_t\varphi_2 \big\vert 
\asymp t\qquad\mathrm{when}\,\, t\geq T_0\gg1\,,
\end{equation}
and we get
\begin{equation}\label{ny1.add2}
  \dfrac{1}{\Re \partial_t\varphi_2},\,\,  \dfrac{1}{\partial_t\varphi_2}\in \mathbb{S}^{-1}\big([T_0,+\infty [\big)\,.
\end{equation}

\par\noindent
We can construct an asymptotic primitive of
$b \exp\Big(\frac{|\zeta|^2}{h}\varphi_2\Big)$ in the limit
$t\longrightarrow +\infty$. Look for a suitable $c(t,\zeta;h)$ such that
$$
\partial_t\Big(c \, \e^{\frac{|\zeta|^2}{h}\varphi_2}\Big)\approx b \e^{\frac{|\zeta|^2}{h}\varphi_2}\,,
$$
i.e.,
$$
\frac{|\zeta|^2}{h}(\partial_t\varphi_2)c+\partial_t c\approx b\,,
$$
$$
c+\dfrac{h}{|\zeta|^2\partial_t\varphi_2} \partial_t c\approx \dfrac{h}{|\zeta|^2\partial_t\varphi_2}b\,.
$$

\par\medskip\noindent
As an approximate solution we take
\begin{equation}\label{ny2.add2}
 c^{(N)}=\sum_{k=0}^{N}\Big(-\dfrac{h}{|\zeta|^2\partial_t\varphi_2}\partial_t\Big)^{k} \dfrac{h}{|\zeta|^2\partial_t\varphi_2} b =: \sum_{k=0}^{N} c_k\,. 
\end{equation}
 Then
 \begin{equation}\label{ny3.add2}
  c^{(N)}+\dfrac{h}{|\zeta|^2\partial_t\varphi_2} \partial_t 
  c^{(N)}=\dfrac{h}{|\zeta |^2\partial_t\varphi_2 }b+\dfrac{h}{|\zeta
    |^2\partial_t\varphi_2 }\partial_t c_N\,.
\end{equation}

\noindent
We have on $[T_0,+\infty [$,
 \begin{equation}\label{ny6.add2}
   \partial_t\varphi_2\in \mathbb{S}^1,\quad (\partial_t\varphi_2)^{-1}\in \mathbb{S}^{-1}\quad\mathrm{and}\,\,\, b\in |\zeta|\mathbb{S}^0\,.
\end{equation}
By (\ref{ny2.add2}) and (\ref{ny6.add2}),  we get on $[T_0,+\infty [$, 
\begin{equation}\label{ny1.add3}
  c_k\in\Big(\dfrac{h}{(t|\zeta|)^2}\Big)^k\dfrac{h}{t|\zeta|}\mathbb{S}^0\,,
\end{equation}
  hence for $T\geq T_0$
\begin{equation}\label{ny2.add3}
  {{c_k}_\vert}_{[T,+\infty[}\in
\Big(\dfrac{h}{(T|\zeta|)^2}\Big)^k
  \dfrac{h}{t|\zeta|}\mathbb{S}^0(\big[T,+\infty [\big)\,.
\end{equation}
Assume that $\displaystyle \dfrac{h}{(T|\zeta|)^2}\leq 1$, i.e.,
$T|\zeta|\geq \sqrt{h}$, $T\geq \dfrac{\sqrt{h}}{|\zeta|}=\dfrac{1}{\varepsilon }$.
If
\begin{equation}\label{ny3.add3}
 T\geq \max\big(T_0,\dfrac{\sqrt{h}}{|\zeta|}\big)\,,
\end{equation}
we get
\begin{equation}\label{ny4.add3}
{{c_k}_\big\vert}_{[T,+\infty[} \in  \dfrac{h}{t|\zeta|}\mathbb{S}^0([T,+\infty [),
\hbox{ hence }\,\,
{{c^{(N)}}_\big\vert}_{[T,+\infty[}
\in \dfrac{h}{t|\zeta|}\mathbb{S}^0([T,+\infty [)\,.
\end{equation}

\noindent
In particular,
\begin{equation}\label{ny4,5.add3}
c^{(0)}=c_0=\dfrac{h}{|\zeta |^2\partial_t\varphi_2}b\in
\dfrac{h}{t|\zeta |}\mathbb{S}^0([T,+\infty [)\,.
\end{equation}

\par\medskip\noindent
Returning to the original problem of integration, we write \eqref{ny3.add2} as 
 $$
 \dfrac{|\zeta|^2\partial_t\varphi_2}{h}\, c^{(N)} + \partial_t c^{(N)}=b+\partial_t c_N\,,
 $$
 or
 \begin{equation}\label{ny5.add3}
 \partial_t\Big(\e^{\frac{|\zeta|^2}{h}\varphi_2} c^{(N)}\Big)= \e^{\frac{|\zeta|^2}{h}\varphi_2}\big(b+\partial_t c_N\big)\,,
\end{equation}
 where by (\ref{ny1.add3}),
 \begin{equation}\label{ny6.add3}
   \partial_tc_N\in \Big(\dfrac{h}{(t|\zeta|)^2}\Big)^{N+1}|\zeta|
   \mathbb{S}^0\big([T,+\infty [\big)\,.
   \end{equation}
   Recall that $b\in |\zeta|\mathbb{S}^0$ by \eqref{ny6.add2}.
 Integrate \eqref{ny5.add3} from $T$ to $+\infty$:

 \begin{equation}\label{ny1.add4}
 \int_T^{+\infty} b(t) \e^{\frac{|\zeta|^2}{h}\varphi_2(\sigma, t)}\, \mathrm{d}t
 =-\e^{\frac{|\zeta|^2}{h}\varphi_2(\sigma ,T)} c^{(N)}(T)- 
 \int_T^{+\infty} \e^{\frac{|\zeta|^2}{h}\varphi_2(\sigma ,t)}  \big(\partial_t c_N\big)(t)\, \mathrm{d}t\,.
\end{equation}

\par\medskip\noindent
 Assume first that $b$ is an elliptic positive element of $|\zeta| \, \mathbb{S}^0$:
 \begin{equation}\label{ny2.add4}
 0<b\asymp |\zeta|\,.
\end{equation}
 By \eqref{ny6.add3} we get
\begin{equation}\label{ny3.add4}
 \partial_t c_N=\mathcal{O}(1)\Big(\dfrac{h}{(T|\zeta|)^2}\Big)^{N+1} b
\end{equation}
and \eqref{ny1.add4}, \eqref{ny3.add4} give
 \begin{equation}\label{ny4.add4}
\int_T^{+\infty}  \left(1+\mathcal{O}(1)\left(\dfrac{h}{(T|\zeta|)^2}\right)^{N+1}\right) b(t) \e^{\frac{|\zeta|^2}{h}\varphi_2(\sigma ,t)}\, \mathrm{d}t=-\e^{\frac{|\zeta|^2}{h}\varphi_2(\sigma ,T)} c^{(N)}(T)\,.
\end{equation}
With $N=0$ we get in view of (\ref{ny4.add3}),
\begin{align}\label{ny4,5.add4}
\int_T^\infty \left(1+{\mathcal  O}\left(\dfrac{h}{(T|\zeta|)^2} \right)
\right) b(t) \e^{\frac{|\zeta|^2}{h}\varphi_2 (\sigma,t)}\, \mathrm{d}t &=-\e^{\frac{|\zeta|^2}{h}\varphi_2 (\sigma,T)}c_0(T)\nonumber\\
&={\mathcal  O}(1)\e^{\frac{|\zeta|^2 }{h}\varphi_2 (\sigma ,T)}\dfrac{h}{T|\zeta |^2}|\zeta|\,.
\end{align}

\medskip\noindent
In this discussion we can replace $\varphi_2$ by $\Re(\varphi_2)$, in particular in (\ref{ny4,5.add4}).  Assume that $T\ge T_0$,
$T\gg \dfrac{\sqrt{h}}{|\zeta|}$ (cf. \eqref{ny3.add3}). With $N=0$, we first get
$$
\int_T^{+\infty }b(t)\,\e^{\frac{|\zeta
    |^2}{h}(\Re \,\varphi_2)
(\sigma ,t)}\, \mathrm{d}t={\mathcal  O}(1)\e^{\frac{|\zeta|^2}{h}(\Re \varphi_2)(\sigma ,T)}\dfrac{h}{T|\zeta|}\,,
$$
which implies the estimate
\begin{equation}\label{ny5.add4}
\int_T^{+\infty }b(t)\,\e^{\frac{|\zeta |^2}{h} \varphi_2
(\sigma ,t)}\, \mathrm{d}t={\mathcal  O}(1)\e^{\frac{|\zeta |^2}{h} \varphi_2(\sigma ,T)}\dfrac{h}{T|\zeta|}\,,
\end{equation}
where the assumptions on $b$ regarding ellipticity, positivity, and symbol class can be weakened to merely assuming $b = {\mathcal O}(\vert{}\zeta\vert{})$ on $[T,+\infty[.$


\par\medskip\noindent
Using this and (\ref{ny6.add3}) to estimate the last integral in
(\ref{ny1.add4}), we get
\begin{prop}\label{ny1add4}
For $T\ge T_0$, $T\gg \sqrt{h}/|\zeta|$, we have for every $b\in
|\zeta |\mathbb{S}^0([0,+\infty [)$ and $N\in \mathbb{N}$:
 \begin{equation}\label{ny6.add4}
   \int_T^{+\infty} b(t) \e^{\frac{|\zeta|^2}{h}\varphi_2(\sigma ,t)}\, \mathrm{d}t=-\e^{\frac{|\zeta|^2}{h}\varphi_2(\sigma ,T)} \left(
     c^{(N)}(T)+\mathcal{O}(1)\left(\dfrac{h}{(T|\zeta|)^2}\right)^{N+1}\dfrac{h}{T|\zeta
       |}\right)\,.
 \end{equation}
 Here $c^{(N)}$ is defined in (\ref{ny2.add2}) and we
 recall (\ref{ny4.add3}).
\end{prop}

 We shall extend this result to the case when the quadratic phase
  $\phi_2$ is replaced by  the full  phase $\phi $, where 
 \begin{equation}\label{ny1.nonq1}
\phi (\zeta ,\widetilde{\zeta })=\phi_2(\zeta ,\widetilde{\zeta })+r(\zeta ,\widetilde{\zeta })\,,
\end{equation}
and
\begin{equation}\label{ny2.nonq1}
r(\zeta ,\widetilde{\zeta })={\mathcal  O}((\zeta ,\widetilde{\zeta })^3)
\end{equation}
is holomorphic in $\mathrm{neigh}((0,0);\mathbb{C}^2)$ and the cutoff has
its support in a sufficiently small neighborhood of $(0,0)\in {\mathbb{
  C}}^2_{\zeta ,\tilde{\zeta }}$.

\par\medskip
We study the symbol properties of $r(\zeta ,\widetilde{\zeta
}(\zeta ,t))$. The expression $\widetilde{\zeta }(\zeta ,t)$ is described in
(\ref{zetatilde(zeta)2}) which with $t=1/(1-\theta )$ becomes
\begin{equation}\label{ny3.nonq1}
  \widetilde{\zeta }(\zeta ,t )\equiv
  \begin{cases}
\dfrac{\lambda +\mu }{\lambda -\mu } \, (g-k \,f) \, \e^{\rmi\pi /4} \, t\quad &\mathrm{mod} \, S^0\quad \hbox{
  in Case }++\\[10pt]
\dfrac{\lambda +\mu }{\lambda -\mu } \, (g-k \,f) \, \e^{-\rmi\pi /4} \, t\quad &\mathrm{mod} \, S^0\quad \hbox{ in Case }--\\[10pt]
(g-k \,f) \, \e^{\rmi\pi /4} \, t\quad &\mathrm{mod} \, S^0\quad \hbox{ in Case }+-\\
  \end{cases}\,.
\end{equation}
As in \eqref{zetatilde(zeta)1}, the remainders are linear in $\zeta, \widetilde{\zeta}$. Write this as
\begin{equation}\label{ny3,5.nonq1}
\widetilde{\zeta }(\zeta ,t)=\gamma t+\alpha(t),\quad \gamma \ne 0\quad \mathrm{and} \quad \alpha\in S^0_{\mathrm{cl}}\,.
\end{equation}

\medskip\noindent
\begin{dref}\label{sy-cl}
Let $k \in \mathbb{Z}$. The symbol $\beta$ belongs to ${S^k_{\mathrm{cl}}((0, +\infty))}$ 
if $\beta \in C^\infty (]0, +\infty))$ and there exist $(\beta_{l})_{l \le k}\in \mathbb{C}$ such that
$$
\beta(t) \sim \sum_{l\le k} \beta_l \, t^l \quad \text{as } t \to +\infty\,.
$$
\end{dref}

\par
For any fixed $T>0$, we have
\begin{equation}\label{ny5.nonq1}
r(\zeta ,\widetilde{\zeta }(\zeta ,t))={\mathcal  O}((\zeta
,\overline{\zeta })^3),\hbox{ uniformly for }t\in [0,T]\,,
\end{equation}
and this function is real-analytic for $\zeta \in \mathrm{neigh}(0;\mathbb{C})$.

\par\medskip
By (\ref{ny3.nonq1}),
\begin{equation}\label{ny6.nonq1}
  \partial_t^j\partial_{\zeta }^k\partial_{\overline{\zeta }}^\ell
 \big(\widetilde{\zeta }(\zeta ,t)\big)
  =\begin{cases}
    {\mathcal  O}(1)|\zeta |^{1-k-\ell}(1+t)^{1-j}\quad &\mathrm{if}\quad  0\le k+\ell \le 1,\\
    0\quad &\mathrm{if}\quad   k+\ell \ge 2
  \end{cases}\,,
\end{equation}
and this implies that
\begin{equation}\label{ny7.nonq1}
\partial_t^j\partial_{\zeta }^k\partial_{\overline{\zeta }}^\ell
(\widetilde{\zeta }(\zeta ,t))
={\mathcal  O}(1)|\zeta |^{(1-k-\ell )_+}(1+t)^{1-j}\,.
\end{equation}
Here $p_+=\max(p,0)$, $p\in \mathbb{Z}$.

\par\medskip 
For $T>0$ sufficiently large, we have by (\ref{ny3.nonq1})
\begin{equation}\label{ny1.nonq2}
|\widetilde{\zeta }(\zeta ,t)|\asymp |\zeta |t\quad \mathrm{for}\,\,\, t\in [T,+\infty [\,.
\end{equation}

\par\noindent
By (\ref{ny2.nonq1}) and Taylor expansion, we can write
\begin{equation}\label{ny4.nonq2}
r=\sum_{p+q=3}r_{p,q}\,,
\end{equation}
where $r_{p,q}$ are holomorphic in a neighborhood of $(0,0)$ and
satisfy
\begin{equation}\label{ny5.nonq2}
r_{p,q}(\zeta ,\widetilde{\zeta })={\mathcal  O}(1)\zeta ^p\widetilde{\zeta
}^q,\ \ p,q\ge 0\,.
\end{equation}
(If necessary we shrink the support of $\chi $, to be contained in a
neighborhood of $(0,0)$, where (\ref{ny5.nonq2}) holds.)

\par\medskip
By the chain rule,
\begin{equation}\label{ny6.nonq2}
  \begin{split}
\partial _t^j\partial_{\zeta }^m\partial_{\overline{\zeta }}^\ell
&\left(r_{p,q}(\zeta ,\widetilde{\zeta }(\zeta ,t))\right)= \hbox{ a
  finite linear combination of terms}\\
&\left(\partial_{\zeta }^M\partial_{\widetilde{\zeta }}^L\, r_{p,q}
\right)(\zeta ,\widetilde{\zeta }(\zeta ,t))\prod_{\nu =1}^L\left(
\partial_{\zeta }^{m_\nu }\partial_{\overline{\zeta }}^{\ell_\nu
}\partial_t^{j_\nu }\widetilde{\zeta }(\zeta ,t)
\right)
  \end{split}
\end{equation}
with
\begin{equation}\label{ny7.nonq2}
m_\nu +\ell_\nu +j_\nu\ne 0,\ \ m_\nu +\ell_\nu \le 1, 
\end{equation}
\begin{equation}\label{8.nonq2}
M+\sum_\nu m_\nu =m,\ \ \sum_\nu \ell_\nu =\ell,\ \ \sum_{\nu }j_\nu =j.
\end{equation}
When $\ell =j=0$, we also have the simple term $\partial_{\zeta
}^m(r_{p,q})(\zeta ,\widetilde{\zeta }(\zeta ,t))$ with $M=m$ and $L=0$.

\par\medskip
By (\ref{ny7.nonq1}), (\ref{ny1.nonq2}) the general term in
(\ref{ny6.nonq2}) is
\begin{equation}\label{9.nonq2}
  ={\mathcal  O}(1)\zeta ^{(p-M)_+}(\zeta t)^{(q-L)_+}\prod_{\nu
  =1}^L\left(\zeta ^{(1-m_\nu -\ell_\nu )_+}t^{1-j_\nu } \right)\,.
\end{equation}
Since $|\zeta |\le {\mathcal  O}(1)$, $|\zeta |t\le {\mathcal  O}(1)$,
we can drop the positive part subscripts and see
that the general term in (\ref{ny6.nonq2}) is
$$
={\mathcal  O}(1)\zeta^{\left(p-M+q-L+\overset{L}{\underset{\nu=1}{\sum}}(1-m_\nu -\ell_\nu
  )\right)}\,\, t^{\left(q-\overset{L}{\underset{\nu=1}{\sum}}j_\nu\right)}
={\mathcal  O}(1)\zeta ^{p+q-m-\ell} t^{q-j}\,.
$$

\par\medskip 
By (\ref{ny4.nonq2}), (\ref{ny6.nonq2}) and the last estimate, we get
\begin{equation}\label{ny1.nonq3}
\partial_{\zeta }^m\partial_{\overline{\zeta }}^\ell \partial
_t^j(r(\zeta ,\widetilde{\zeta }(\zeta ,t)))={\mathcal  O}(1)\zeta
^{3-m-\ell}t^{3-j}, \quad t\ge T\,.
\end{equation}
In particular,
\begin{equation}\label{ny2.nonq3}
\partial_t(r(\zeta ,\widetilde{\zeta }(\zeta ,t))={\mathcal  O}(1)\zeta
^3t^2, \quad t\ge T
\end{equation}
and more generally,
\begin{equation}\label{ny3.nonq3}
r(\zeta ,\widetilde{\zeta }(\zeta ,\cdot ))\in \zeta ^3 \mathbb{S}^3([0,+\infty [),\
\hbox{ uniformly in }\zeta\,.
\end{equation}

Recall that $\varphi_2(\zeta ,t)=\mathrm{i}\phi_2(\zeta ,\widetilde{\zeta
}(\zeta ,t))$ satisfies (\ref{ny5.add1}),
\begin{equation}\label{ny4.nonq3}
|\partial_t\varphi_2 (\zeta ,t)|\asymp |\zeta |^2t,\quad t\ge T_0\,.
\end{equation}

When $\mathrm{supp}(\chi )$ is contained in a sufficiently small
neighborhood of $(0,0)$, we can make $|\zeta |t$ as small as we like by
(\ref{ny1.nonq2}). Then we get $|\zeta |^3t^2\ll |\zeta |^2t$, so
\begin{equation}\label{ny4,5.nonq3}
|\partial_t (r(\zeta ,\widetilde{\zeta }(\zeta ,t)))|\ll |\partial
_t\varphi_2(\zeta ,t)| , \end{equation}  implying
\begin{equation}\label{ny5.nonq3}
|\partial_t\varphi(\zeta ,t)|\asymp |\zeta |^2t,\hbox{ when }t\in
[T_0,+\infty [ \hbox{ and } (\zeta ,\widetilde{\zeta }(\zeta ,t))\in
\mathrm{supp}(\chi )\,.
\end{equation}

\par\medskip 
By the same argument,
\begin{equation}\label{ny6.nonq3}
\partial_t\varphi \in |\zeta|^2 \mathbb{S}^1([T_0,+\infty [),\hbox{ uniformly in
}\zeta 
\end{equation}
and this and (\ref{ny5.nonq3}) imply that (\ref{ny5.add1}), (\ref{ny1.add2})
hold with $\varphi_2$ replaced by $\varphi$. The proof of Proposition
\ref{ny1add4} then runs with $\varphi_2$ replaced by $\varphi$. Hence,
\begin{prop}\label{ny1nonq3} 
Assume that $\chi $ in (\ref{nyII.9}) has sufficiently small support.
For $T\ge T_0$, $T\gg \dfrac{\sqrt{h}}{|\zeta|}$, we have for every $b\in
|\zeta |\mathbb{S}^0([0,+\infty [)$ and $N\in \mathbb{N}$:
 \begin{equation}\label{ny7.nonq3}
   \int_T^{+\infty} b(t) \e^{\frac{|\zeta|^2}{h}\varphi (\sigma ,t)}\,
   \mathrm{d}t=-\e^{\frac{|\zeta|^2}{h}\varphi (\sigma ,T)} \left(
     c^{(N)}(T)+\mathcal{O}(1)\left(\dfrac{h}{(T|\zeta|)^2}\right)^{N+1}\dfrac{h}{T|\zeta
       |}\right).
 \end{equation}
 Here $c^{(N)}$ is defined as in (\ref{ny2.add2}), but with $\varphi_2$
 replaced by $\varphi$,  (\ref{ny4.add3}) remains valid.
\end{prop}

\par\noindent
The integral $\displaystyle \dfrac{1}{2\rmi}\int_1^T b(t)\,\e^{\frac{1}{h}\varphi(\zeta,t)}\,\mathrm{d}t$
can be evaluated numerically.

\subsection{The small \texorpdfstring{$\varepsilon$}{} limit} 
We now turn to the case when
$\varepsilon \le h^\delta $ for some small fixed $\delta >0$. 
Let us recall some relevant quantities. The parameter  $\varepsilon :=\dfrac{|\zeta |}{\sqrt{h}}>0$ and the integral in (\ref{nyII.8}), which, recalling (\ref{nyII.9}),
can be written as 
\begin{equation}\label{ny0.sep2}
\dfrac{1}{2\rmi} \int_1^{+\infty} \hskip-5pt b(t,\zeta;h) \, \e^{\frac{|\zeta|^2}{h}\varphi(t,\sigma)} \, \mathrm{d}t\,,
\end{equation}
where $b(t,\zeta;h)=b(t,f,g;h)=(a\chi)(t,f,g;h) \dfrac{J(t,f,g)}{t^2}$ with $\dfrac{J(t,f,g)}{t^2}$ is given by (\ref{nyII.5}).

\noindent
The function $\phi_2$ is positively homogeneous of degree 2 and $\widetilde{\zeta
}(\zeta ,t)$ is positively homogeneous of degree 1 with respect to
$\zeta $, hence $\varphi (\zeta ,t)$ is positively homogeneous of
degree 2 with respect to $\zeta $,
\begin{equation}\label{ny1.sep2}
  \varphi_2(\zeta ,t)=|\zeta |^2\varphi_2(\sigma ,t)\,,
\end{equation}
or equivalently,
\begin{equation}\label{ny2.sep2}
  \frac{1}{h}\varphi_2(\zeta ,t)=\varepsilon^2\varphi_2(\sigma ,t)\,.
\end{equation}
Write
\begin{equation}\label{4,5.sep2}\varphi=\mathrm{i}\phi (\zeta ,\widetilde{\zeta
  }(\zeta ,t))\,,
\end{equation}
\begin{equation}\label{5.sep2}
\varphi =\varphi_2+\psi ,\ \psi (\zeta ,t)=\rmi r(\zeta ,\widetilde{\zeta
}(\zeta ,t))\,,
\end{equation}
\begin{equation}\label{6.sep2}
  r(\zeta ,\widetilde{\zeta })=\sum_{k=3}^\infty r_k(\zeta ,
  \widetilde{\zeta })=\sum_{k=3}^{K-1} r_k(\zeta ,
  \widetilde{\zeta })+r^K(\zeta ,\widetilde{\zeta })\,,
\end{equation}
in $\mathrm{neigh}((0,0);\mathbb{C}^2)$, where $r_k={\mathcal  O}\big((\zeta
,\widetilde{\zeta })^k\big)$ is homogeneous of degree $k$, $r^K={\mathcal
  O}\big((\zeta ,\widetilde{\zeta })^K\big)$.
Then since $\zeta =h^{\frac{1}{2}}\varepsilon \sigma $, $\widetilde{\zeta }(\zeta
,t)=h^{\frac{1}{2}}\varepsilon \widetilde{\zeta }(\sigma ,t)$,
\begin{equation}\label{7.sep2}
  \frac{1}{h}\psi = \rmi\sum_3^{K-1} h^{\frac{k}{2}-1}\varepsilon ^k
  \underbrace{r_k(
    \sigma ,\widetilde{\zeta }(\sigma
    ,t))}_{=:r_k(\sigma ,t)}+\mathrm{i}h^{\frac{K}{2}-1}\varepsilon ^K\widetilde{r}_K(\sigma
  ,t;h^{\frac{1}{2}}\varepsilon )\,,
\end{equation}
where \begin{equation}\label{8.sep2}
\widetilde{r}_K(\sigma ,t;h^{\frac{1}{2}}\varepsilon ):=(\varepsilon
h^{\frac{1}{2}})^{-K}r^K(\varepsilon h^{\frac{1}{2}}\sigma , \varepsilon
h^{\frac{1}{2}}\widetilde{\zeta }(\sigma ,t))\,.
\end{equation}
Here $r_k(\sigma ,t)$, $\widetilde{r}_K(\sigma,
t;h^{\frac{1}{2}}\varepsilon )$ are well defined for
\begin{equation}\label{ny2.sep3}
h^{\frac{1}{2}}\varepsilon \, t={\mathcal  O}(1)\,,
\end{equation}
and belong respectively to
$(1+t)^k \, \mathbb{S}^0\big([0,{\mathcal  O}(1)(h^{\frac{1}{2}}\varepsilon 
)^{-1}[\big)$ and $(1+t)^K \, \mathbb{S}^0([0,{\mathcal  O}(1)\big(h^{\frac{1}{2}}\varepsilon 
)^{-1}[\big)$. In (\ref{7.sep2}) we have 
\begin{equation}\label{3.sep3}\begin{split}
h^{\frac{K}{2}-1}\varepsilon^k \, r_k(\sigma ,t))&\in h^{-1}h^{\frac{K}{2}}(\varepsilon 
(1+t))^k \, \mathbb{S}^0 \, ,\\
h^{\frac{K}{2}-1}\varepsilon^K \, \widetilde{r}_K(\sigma ,t;\varepsilon
h^{\frac{1}{2}}))&\in h^{-1}h^{\frac{K}{2}}(\varepsilon \,(1+t))^K \, \mathbb{S}^0 \, .
\end{split}
\end{equation}
In particular for $K=3$
\begin{equation}\label{8.sep3}
\frac{1}{h}\psi \in h^{\frac{1}{2}}\big(\varepsilon (1+t)\big)^3\mathbb{S}^0 \,.
\end{equation}

\par\medskip 
We have $h^{-1}\varphi _2 \in (\varepsilon (1+t))^2\mathbb{S}^0$
and
\begin{equation}\label{4.sep3}
  \frac{1}{h}\Re \varphi_2 (\zeta ,t)=
\varepsilon^2\Re \varphi_2(\sigma ,t)\asymp -(\varepsilon \,    t)^2,\hbox{ for }t\gg 1\,.
\end{equation}
(\ref{8.sep3}), (\ref{4.sep3}) imply that
\begin{equation}\label{5.sep3}
\frac{1}{h}|\psi |\ll -\frac{1}{h}\Re \varphi _2(\zeta ,t)
\end{equation}
when $t\gg 1$ and $h^{\frac{1}{2}}\varepsilon t\ll 1$. The last bound is
equivalent to $|\zeta |t\ll 1$, or:
$$
|\zeta |\ll 1 \quad \hbox{ and }  \quad |\widetilde{\zeta }(\zeta ,t)|\ll 1
$$
which is satisfied for our integrals if $\mathrm{supp}\chi $ is
contained in a sufficiently small neighborhood of $(0,0)\in
\mathbb{C}^2$, which we assume from now on. In this region we have
$$
\e^{\frac{1}{h}\varphi (\zeta ,t)}={\mathcal O}(1)\e^{-(h^{-2\delta
  }+(\varepsilon t)^2)/{\mathcal
    O}(1)},\quad \hbox{ when } \,\, \varepsilon t\ge h^{-\delta}\,,
$$
for any fixed $\delta $ with $0<\delta \ll 1$. It follows that the
integral (\ref{nyII.8}) can be decomposed as
\begin{equation}\label{6.sep3}
\int_1^{+\infty }b(\zeta ,t)\e^{\frac{1}{h}\varphi(\zeta ,t)} \, \mathrm{d}t=
\int_{\epsilon \le \varepsilon t\le h^{-\delta }}b(\zeta
,t)\e^{\frac{1}{h}\varphi(\zeta ,t)}\, \mathrm{d}t
+{\mathcal O}\left(\dfrac{1}{\varepsilon} \right)\e^{-h^{-2\delta }/{\mathcal O}(1)}\,,
\end{equation}
when $b={\mathcal O}(1)$.

\par\medskip
On the interval $[0,(\varepsilon h^\delta )^{-1}]$ we have $\varepsilon
t\le h^{-\delta }$ and we choose $\delta \in
]0,1/6[$ and restrict the attention to this interval until further
notice.  (\ref{3.sep3}), (\ref{8.sep3}) give for $k,\, K\ge 3$,
\[
  \begin{split}
&h^{\frac{K}{2}-1}\varepsilon^ kr_k(\sigma ,t)\in h^{k(\frac{1}{2}-\delta
  )-1}\mathbb{S}^0\,,\\[5pt]
&h^{\frac{K}{2}-1}\varepsilon ^K\widetilde{r}_K(\sigma ,t;\varepsilon h^{\frac{1}{2}})\in h^{K(\frac{1}{2}-\delta
  )-1}\mathbb{S}^0\,,\\[5pt]
&\frac{1}{h}\psi \in h^{\frac{1}{2}-3\delta }\mathbb{S}^0\,,
\end{split}
\]
where the exponents are positive,
$$
k(\frac{1}{2}-\delta )-1>0, \, \, K(\frac{1}{2}-\delta )-1\quad \hbox{and}\quad
\frac{1}{2}-3\delta >0\,. 
$$
We can therefore Taylor expand the exponential function at $0$ and get
on $\big[0,(\varepsilon h^\delta )^{-1}\big]$ (cf.\ (\ref{8.sep3})),

$$
\e^{\frac{\psi}{h}}=\sum_{n=0}^{N-1}\dfrac{1}{N!}\left(\dfrac{\psi}{h}\right)^n+{\mathcal
  O}(1) \, h^{\frac{N}{2}} \, \big(\varepsilon (1+t)\big)^{3N}\,.
$$
Here we apply (\ref{7.sep2}) to each $\psi /h$ and see that on
$[0,(\varepsilon h^\delta )^{-1}]$
\begin{equation}\label{ny2.sep4}
\begin{split}
\e^{\frac{\psi}{h}}=&{\mathcal 
  O}(1) h^{\frac{N}{2}}(\varepsilon (1+t))^{\widetilde{N}} +\hbox{a linear combination of products }\\
 & \prod_{j=1}^n \left(h^{\frac{k_j}{2}-1}\varepsilon \,    ^{k_j}r_{k_j}(\sigma
  ,t) \right), 
\quad\hbox{ with }\sum (\frac{k_j}{2}-1)<\frac{N}{2}\,,
\end{split}
\end{equation}
including the term 1 for $n=0$.
Here $\widetilde{N}=\widetilde{N}(N)$ is large enough.
The coefficients in the linear combination are constant and explicitly
computable.
The products in (\ref{ny2.sep4}) are
$$
={\mathcal  O}(1)h^{\overset{n}{\underset{j=1}{\sum}}(\frac{k_j}{2}-1)}
(\varepsilon (1+t))^{\underset{j=1}{\overset{n}{\sum}} k_j} \,.
$$

We now return to the integral (\ref{nyII.8}). First we
shall only use that
\begin{equation}\label{rc.1}
b={\mathcal  O}(|\zeta|)\,.
\end{equation}
From (\ref{4.sep3}), (\ref{6.sep3}) we get
\begin{equation}\label{rc.2}
  \begin{split}
\int_1^{+\infty}  b(\zeta
  ,t;h)\,\e^{\frac{1}{h}\varphi_2(\zeta ,t)}\, \mathrm{d}t&={\mathcal  O}\left(\dfrac{|\zeta|}{\varepsilon}
  \right),\\[5pt]
  \int_{(\varepsilon h^\delta )^{-1}}^{+\infty}  b(\zeta
  ,t;h)\,\e^{\frac{1}{h}\varphi_2(\zeta ,t)}\, \mathrm{d}t&=
  {\mathcal O}\left(\dfrac{|\zeta|}{\varepsilon} \right)\e^{-h^{-2\delta }/{\mathcal O}(1)}\,,
\end{split}
  \end{equation}
and similarly with $\phi $ instead of $\phi _2$.
  More generally, using that $\e^{-\varepsilon ^2 \frac{t^2}{C}} (\varepsilon \, t)^{\widetilde N}=\mathcal{O}(1)$, for all $C>0$, we have 
  \begin{equation}\label{rc.2,5}
  \begin{split}
  \int_1^{+\infty} b(\zeta,t;h)\, \e^{\frac{1}{h}\varphi_2(\zeta
    ,t)}(\varepsilon \, t)^{\widetilde N}
  \mathrm{d}t&=\mathcal{O}\left(\dfrac{|\zeta|}{\varepsilon }\right),\\[5pt]
  \int_{(\varepsilon h^\delta )^{-1}}^{+\infty} b(\zeta,t;h)\, \e^{\frac{1}{h}\varphi_2(\zeta
    ,t)}(\varepsilon \,    t)^{\widetilde N}
 \mathrm{d}t
  &=
  {\mathcal O}\left(\dfrac{|\zeta|}{\varepsilon } \right)\e^{-h^{-2\delta }/{\mathcal O}(1)}\,,
\end{split}
 \end{equation}
and similarly with $\phi $ instead of $\phi _2$.

\par\medskip 
Multiply (\ref{ny2.sep4}) with $be^{\varphi _2/h}$, integrate from
$0$ to $(\varepsilon h^\delta )^{-1}$ and apply the above estimates:
\begin{equation}\label{rc.2,7}
\begin{split}
    \int_1^{(\varepsilon h^\delta )^{-1}}  &b(\zeta
    ,t;h)\, \e^{\frac{1}{h}\varphi (\zeta ,t)}\,  \mathrm{d}t 
    ={\mathcal 
  O}(\dfrac1\varepsilon \,    )h^{\frac{N}{2}}\ + \hbox{ a linear
  combination of terms}\\[5pt]
    & \int_1^{(\varepsilon h^\delta )^{-1}} \hskip-7pt b(\zeta ,t;h)
    \e^{\frac{1}{h}\varphi_2 (\zeta ,t)}\prod_{j=1}^n
    \left(h^{\frac{k_j}{2}-1}\varepsilon 
      ^{k_j}r_{k_j}(\sigma,\widetilde{\zeta }(\sigma ,t)) \right)
    \mathrm{d}t\\[5pt]
    & \hbox{ with } \sum (\frac{k_j}{2}-1)<\frac{N}{2}\,.
\end{split}
\end{equation}
Here the general integral in the right hand side is equal to
\begin{equation}\label{rc.3}\begin{split}
 \int_1^{\infty }\mathrm{idem\,} \, \mathrm{d}t -
  \int_{(\varepsilon h^\delta )^{-1}}^{\infty } \mathrm{idem\,} \, &\mathrm{d}t \\
  &=\int_1^{\infty }\mathrm{idem\,} \, \mathrm{d}t+{\mathcal
    O}\left(\dfrac{|\zeta|}{\varepsilon }\right)h^{\underset{j=1}{\overset{n}{\sum}} (k_j/2-1)}\e^{-h^{-2\delta }/{\mathcal O}(1)}\,,
\end{split}
\end{equation}
where ``idem'' denotes the integrand in the general integral in the
right hand side of (\ref{rc.2,7}).

\par\medskip
Recall that $\varphi=\varphi_2+\psi$ and apply (\ref{ny2.sep4}) to get
\begin{equation}\label{rc.3,5}
\begin{split}
 \int_1^{+\infty} &b(\zeta ,t;h)\,\e^{\frac{1}{h}\varphi (\zeta ,t)}\, \mathrm{d}t = {\mathcal 
  O}(\dfrac1\varepsilon \,    )h^{\frac{N}{2}}\ + \hbox{ a linear
  combination of terms}\\
&\int_1^{+\infty} b(\zeta ,t;h)\, \e^{\frac{1}{h}\varphi_2 (\zeta ,t)}\prod_{j=1}^n \left(h^{\frac{k_j}{2}-1}\varepsilon \,    ^{k_j}r_{k_j}(\sigma,\widetilde{\zeta }(\sigma ,t)) \right)
\mathrm{d}t\\
&\hbox{ with }\sum (\frac{k_j}{2}-1)<\frac{N}{2} \,.
\end{split}
\end{equation}
As in \eqref{rc.2,5}, each integral in the right hand side of (\ref{rc.3,5}) is
 ${\mathcal  O}(\dfrac{|\zeta|}{\varepsilon})h^{\underset{j=1}{\overset{n}{\sum}} (\frac{k_j}{2}-1)}$.

\par\medskip
Let $\varphi_2^0$ denote the left hand side of (\ref{nyII.7})
with $\vartheta$ replaced by 0, so that
\begin{equation}\label{rc.4}
  \varphi_2(\sigma ,t)=\varphi_2^0(\sigma ,t)+\vartheta(\sigma ,t)
\end{equation}
and
\begin{equation}\label{rc.5}
\frac{1}{h}\varphi_2(\zeta ,t)=\varepsilon^2\varphi_2^0(\sigma
,t)+\varepsilon^2\vartheta(\sigma ,t)\,.
\end{equation}
Write
$$
\e^{\varepsilon^2\vartheta}=\sum_{\nu=0}^{L-1}\dfrac{1}{\nu !}(\varepsilon^2\vartheta)^\nu +{\mathcal  O}(\varepsilon \,    ^{2L})\,,
$$
$$
\e^{\frac{1}{h}\varphi_2(\zeta ,t)}=\sum_{\nu=0}^{L-1}\dfrac{1}{\nu !}(\varepsilon^2\vartheta)^\nu \e^{\varepsilon^2\varphi_2^0(\sigma ,t)} +{\mathcal 
  O}(\varepsilon \,    ^{2L}) \, \e^{\varepsilon^2\varphi_2^0(\sigma ,t)}\,.
$$
Using this in (\ref{rc.3,5}), we get
\begin{equation}\label{rc.6}
  \begin{split}
 &\int_1^{+\infty} b(\zeta ,t;h)\, \e^{\frac{1}{h}\varphi (\zeta ,t)}\mathrm{d}t ={\mathcal 
  O}(\dfrac{1}{\varepsilon })\left(h^{\frac{N}{2}}+\varepsilon 
  ^{2L}\right) + \hbox{ a linear
  combination}\\
&\hbox{of terms }\int_0^{+\infty} b(\zeta ,t;h)\,\e^{\varepsilon ^2\varphi_2^0 (\sigma,t)}
(\vartheta(\sigma ,t)\varepsilon^2)^\nu 
\prod_{j=1}^n \left(h^{\frac{k_j}{2}-1}\varepsilon \,    ^{k_j}r_{k_j}(\sigma
  ,\widetilde{\zeta }(\sigma ,t)) \right)
\mathrm{d}t,\\
&\hbox{with }\sum (\frac{k_j}{2}-1)<\frac{N}{2},\ \nu <L.
\end{split}
\end{equation}

\medskip\noindent 
\textbf{\large Study of the general term in (\ref{rc.6}).}
For $k\in [3,+\infty [\cap \mathbb{N}$, we have (cf.\ (\ref{ny3,5.nonq1})) 
\begin{equation}\label{ny1.gt1}
  r_k(\sigma,\widetilde\zeta (\sigma,t))=r_k\left(\sigma ,
  \gamma t+\alpha(t)\right) \,,
\end{equation}
where $r_k(\zeta,\widetilde\zeta)$ is holomorphic near $(0,0)$ and positively homogeneous of degree $k$. 
Here $\alpha\in \mathbb{S}_{\mathrm{cl}}^{0}(]0,+\infty[)$, and we get 
$$
 r_k(\sigma,\widetilde\zeta(\sigma,t))=\sum_{\nu+\mu=k} r_k^{\nu,\mu}
 \sigma^{\nu}
 \big(\gamma t+\alpha(t)\big)^{\mu} \in \mathbb{S}^k_{\mathrm{cl}}(]0,+\infty[)\,,
$$
\begin{equation}\label{ny2.gt1}
 r_k(\sigma,\widetilde\zeta(\sigma,t)) \sim \underset{\rho
   \in {\mathbb N}}{\sum_{\nu+\mu=k}} 
   r_k^{\nu,\mu,\rho} t^{\mu-\rho},\ \
   t\to +\infty\,,
\end{equation}
where we keep in mind that  $r_k^{\nu ,\mu , \rho}$ depend on $\sigma $.  
This can be expressed as 
\begin{equation}\label{3.gt1}
 r_k(\sigma,\widetilde\zeta(\sigma,t))\sim \sum_{\mathbb{Z}\ni\mu\leq k}
 r_{k,\mu} t^\mu,\qquad t\longrightarrow +\infty\,.
\end{equation}
We apply this to \eqref{rc.6} and write
\begin{equation}\label{4.gt1}
 \prod_{j=1}^{n}\Big(h^{\frac{k_j}{2}-1}\varepsilon ^{k_j}r_{k_j}(\sigma,\widetilde\zeta(\sigma,t))\Big)=h^{\frac{\widetilde K}{2}-n}\varepsilon ^{\widetilde K} \widetilde r_{\widetilde K}(\sigma,t) \,,
\end{equation}
\begin{equation}\label{5.gt1}
 \widetilde {K}=\sum_{j=1}^n k_j,\qquad \widetilde r_{\widetilde K}(\sigma,t)\in \mathbb{S}^{\widetilde K}_{\mathrm{cl}}([0,+\infty[)\,.
\end{equation}
In the non-trivial case $n\geq 1$, we have $1\leq n\leq [\frac{\widetilde K}{3}]$, where $[\frac{\widetilde K}{3}]$ denotes the integer part; the largest integer $\leq \frac{\widetilde K}{3}$.

\par\medskip
By \eqref{rc.2}, (\ref{rc.2,5}) the contribution from \eqref{4.gt1} to
the corresponding term in \eqref{rc.6} is $\mathcal{O}(1/\varepsilon \,  )\varepsilon ^{2\nu+\widetilde K}h^{\frac{\widetilde K}{2}-[\frac{\widetilde K}{3}]}$ so we can discard the terms with $\frac{\widetilde K}{2}-[\frac{\widetilde K}{3}]\geq \frac{N}{2}-1$ and only keep the ones with $\frac{\widetilde K}{2}-[\frac{\widetilde K}{3}]< \frac{N}{2}-1$.

\par\medskip
Recall that $b$ is given in \eqref{nyII.9}, and assume for simplicity
that $a(\zeta,\widetilde\zeta)$ is independent of $h$, $|\zeta|$ is
assumed to be small and $\varepsilon \,    t=\mathcal{O}(h^{-\frac{1}{2}})$
in the region where $\chi=1$ so the exponential factor becomes
$\mathcal{O}(\e^{-\frac{1}{\mathcal{O}(h)}})$ in the cutoff region
where $\varepsilon \,    t \asymp h^{-\frac{1}{2}}$. For this reason we
simply ignore the cutoff $\chi$.

\par\medskip
We have
$$
a(\zeta,\widetilde \zeta)=\sum_{j+k<N} a_{j,k} \zeta^j\widetilde\zeta^k+\mathcal{O}(1)\big(|\zeta|+|\widetilde\zeta|\big)^N\,,
$$
so
\begin{equation}\label{ny1.gt2}
\hskip-5pt
 a(\zeta,\widetilde \zeta(\zeta,t))=\sum_{j+k<N} a_{j,k} \sigma^j
 (h^{\frac{1}{2}}\varepsilon )^{j+k}(\gamma t+g(t))^k
 +\mathcal{O}(1) h^{\frac{N}{2}}\left(\varepsilon (1+t)\right)^N \,.
\end{equation}
The general term belongs to $(h^{\frac{1}{2}}\varepsilon )^{j+k} \, \mathbb{S}^k_{\mathrm{cl}}([0,+\infty[)$ and is of the form $(h^{\frac{1}{2}}\varepsilon )^{j+k}c_{j,k}(t)$, where $c_{j,k}\in 
\mathbb{S}^k_{\mathrm{cl}}([0,+\infty[)$.

\par\medskip
Regrouping the terms with the same $j+k$, we can write the double sum
in \eqref{ny1.gt2} as
\begin{equation}\label{ny2.gt2}
 \sum_{j=0}^{N-1} (h^{\frac{1}{2}}\varepsilon)^{j} c_j(t),\qquad c_j\in \mathbb{S}^j_{\mathrm{cl}}([0,+\infty[)\,.
\end{equation}
\par
From (\ref{nyII.9}), (\ref{nyII.5}) it follows that
$(h^{\frac{1}{2}}\varepsilon )^{-1}b(\zeta,t;h)$ has the same structure as in \eqref{ny1.gt2}, \eqref{ny2.gt2},
\begin{equation}\label{3.gt2}
\dfrac{b(\zeta,t)}{h^{\frac{1}{2}}\varepsilon \,    }=\mathcal{O}(1)h^{\frac{N}{2}} \Big(\varepsilon (t+1)\Big)^N+\sum_{j=0}^{N-1}
(h^{\frac{1}{2}}\varepsilon )^j b_j(t)\,,
\end{equation}
\begin{equation}\label{4.gt2}
 b_j\in \mathbb{S}^j_{\mathrm{cl}}([0,+\infty[)\,.
\end{equation}
Recall \eqref{rc.4}, where $\vartheta\in
{\mathbb{S}^0_{\mathrm{cl}}}(]0,+\infty[)$. Combining this with \eqref{3.gt2},
\eqref{4.gt2}, \eqref{4.gt1}. \eqref{rc.6}, where now
$(h^{\frac{1}{2}}\varepsilon )^{-1}b={\mathcal O}(1)$, gives
\begin{equation}\label{ny1.gt3}
\begin{split}
&\dfrac{1}{h^{\frac{1}{2}}\varepsilon \,} \int_0^{+\infty} b(\zeta ,t;h)\e^{\frac{1}{h}\varphi (\zeta ,t)}\mathrm{d}t ={\mathcal O}(\dfrac{1}{\varepsilon })\left(h^{\frac{N}{2}}+\varepsilon 
  ^{2L}\right) +\, \hbox{a linear
  combination }\\
&\hbox{ of terms } \int_0^{+\infty} \e^{\varepsilon ^2\varphi_2^0 (\sigma,t)}
\Big(\sum_{j=0}^N (h^{\frac{1}{2}}\varepsilon )^j b_j(t)\Big) \big(\vartheta(\sigma ,t)\varepsilon^2\big)^\nu h^{\frac{\widetilde K}{2}-n}
\varepsilon ^{\widetilde K}\widetilde r_{\widetilde K}(\sigma,t) \, \mathrm{d}t
\end{split}
\end{equation}
with $K,\widetilde K, N, \nu\in \mathbb{N}, \nu<L, \frac{\widetilde K}{2}-[\frac{\widetilde K}{3}]<\frac{N}{2}, n\leq [\frac{\widetilde K}{3}]$ and
\begin{equation}\label{ny2.gt3}
 b_j\in {\mathbb{S}^j_{\mathrm{cl}}}([0,+\infty[),\quad \vartheta\in {\mathbb{S}^0_{\mathrm{cl}}}([0,+\infty[),\quad \widetilde r_{\widetilde K}(\sigma,t) \in {\mathbb{S}^{\widetilde K}_{\mathrm{cl}}}([0,+\infty[)\,.
\end{equation}

\bigskip
Rather than evaluating the full asymptotics of (\ref{ny1.gt3}) for $\varepsilon \to 0$, we only isolate the non-analytic terms. To do this, we recall the following result:
\begin{lemma}\label{an.ep.1}
Let $\chi\in C^\infty(\mathbb{R};[0,1])$, $\mathrm{supp}(\chi)\subset ]0,+\infty[$, $\chi(t)=1$ for $t\gg 1$. Then, 
\begin{equation}\label{ny1.gt6}
\int_0^{+\infty} \e^{-\varepsilon ^2 \frac{t^2}{2}} \,\, {t^k}\chi(t)\, \mathrm{d}t=
 \begin{cases}
  c_k \varepsilon ^{-1-k}+\mathrm{an}(\varepsilon )& \hbox { if }
 \quad k\geq 0 \\
  \mathrm{an}(\varepsilon ) & \hbox { if }  \quad 0\not=k\in -2\mathbb{N} \\
  c_k\varepsilon ^{-1-k}\ln(\varepsilon )+\mathrm{an}(\varepsilon ) &
  \hbox{ if } \quad  k\in -(2\mathbb{N}+1)\\
 \end{cases}\,,
\end{equation}
 where the real numbers $c_k$, $k\in \mathbb{N}\cup [-(2\mathbb{N}+1)]$ can be explicitly computed. Here $\mathrm{an}(\varepsilon)$ denotes a function, analytic near $\varepsilon=0$.
\end{lemma}

\noindent
The proof of this lemma is based on direct manipulations of the integral given in (\ref{ny1.gt6}); see \cite[Identities (5.119)--(5.127)]{KlSjZe26_01} for details.

\medskip
\noindent
Using \eqref{ny1.gt6}, we compute for any fixed $\tau\in \mathbb{C}$ the following integral 
\begin{equation}\label{1,05.gt6}
\int_0^{+\infty} \e^{-\varepsilon ^2 \frac{t^2}{2}} \, (t+\tau)^k\chi(t)\,\mathrm{d}t\,,
\end{equation}
where $\chi\in C^\infty(\mathbb{R};[0,1])$, $\mathrm{supp}(\chi)\subset ]0,+\infty[$, $\chi(t)=1$ for $t\gg 1$. We get the following result:
 \begin{lemma}\label{an.ep.2}
\begin{equation}\label{ny1,5.gt6}
\int_0^{+\infty} \e^{-\varepsilon ^2 \frac{t^2}{2}} \, (t+\tau)^k\chi(t)\,\mathrm{d}t=
 \begin{cases}
 \dfrac{d_k^{(k)}}{\varepsilon^{k+1}}+\dfrac{d_{k-1}^{(k)}}{\varepsilon^{k}}+\cdots+\dfrac{d_0^{(k)}}{\varepsilon}+ \mathrm{an}(\varepsilon) & \hbox { if }
 \, k\in\mathbb{N}\\[10pt]
\underset{-k+l \, \mathrm{ is \, odd}}{\displaystyle\sum_{l=0}^N} d_l^{(k)}\varepsilon^{-1-k+l} \ln (\dfrac{1}{\varepsilon})+ \mathcal{O}(\varepsilon^{-k+N-\delta})+ \mathrm{an}(\varepsilon)
  &\hbox{ if } \, k\in \mathbb{Z}_-\\
 \end{cases}\,,
\end{equation}
for any fixed integer $N$ and a positive real number $\delta$ small enough $(0<\delta\ll 1)$. 
   The coefficients $d_l^{(k)}$'s are computable.       
\end{lemma}

 \noindent
 The computation of the integral given in (\ref{1,05.gt6}) is done in 
 \cite[Identities (5.130) and (5.131)]{KlSjZe26_01}.

 \smallskip\noindent
 The last two lemmas extend to the case when $\varepsilon$ is in a complex domain, $|\varepsilon|<1$, $\mathrm{arg}(\varepsilon)\in ]-\frac{\pi}{4}+\delta_1,\frac{\pi}{4}-\delta_1[$, $\delta_1>0$.
 
\medskip
Notice that if $f=\mathcal{O}\big((t+1)^{-N-2}\big)$, then
\begin{equation}\label{2.gt6}
 F(\varepsilon ):=\int_0^{+\infty} \e^{-\varepsilon ^2 t^2} \, f(t)\, \mathrm{d} t \in C^N\big(\mathrm{neigh}(0);\mathbb{R}\big)
\end{equation}
and by Taylor expansion 
\begin{equation}\label{3.gt6}
 F(\varepsilon )=\sum_{\nu=0}^{N-1} (\partial_\varepsilon ^\nu F)(0) \,\,\dfrac{\varepsilon ^\nu}{\nu !}+\mathcal{O}(\varepsilon ^N)\,.
\end{equation}

We return to \eqref{ny1.gt3} and write the general term in the RHS as 
\begin{equation}\label{4.gt6}
\sum_{j=0}^N h^{\frac{j}{2}+\frac{\widetilde K}{2}-n}
\varepsilon ^{2\nu}\int_0^{+\infty}
\e^{\varepsilon ^2\varphi^0_2(\sigma,t)} \vartheta(\sigma, t)^\nu
\varepsilon ^{ j+\widetilde K} b_j(t) \widetilde r_{\widetilde K}(\sigma,t)\,dt
\end{equation}
with $\widetilde K, N, \nu, \vartheta, b_j, \widetilde
r_{\widetilde K}$ as
after (\ref{ny1.gt3}) and in
\eqref{ny2.gt3}.

\medskip 
 We split the integral in two by means of $1=(1-\chi)+\chi$ with $\chi$
as in Lemma \ref{an.ep.1}. The function $(1-\chi)$ is supported in a bounded interval $[0,R[$ and we see that 
\begin{equation}\label{5.gt6}
 \int_1^{+\infty} \e^{\varepsilon ^2\varphi^0_2(\sigma,t)} \,
 \vartheta(\sigma, t)^\nu \varepsilon ^{2\nu +j+\widetilde K} b_j(t) \widetilde r_{\widetilde K}(\sigma,t)\big(1-\chi(t)\big)\, \mathrm{d}t=\mathrm{an}(\varepsilon )\,.
\end{equation}

\noindent
Recall that $\varphi^0_2(\sigma,t)$ is given by \eqref{nyII.7} with $\vartheta=0$. The result \eqref{ny1.gt6} remains valid for 
\begin{equation}\label{6.gt6}
\int_1^{+\infty} \e^{\varepsilon ^2\varphi^0_2(\sigma,t)} \big(\gamma t+\alpha(t)\big)^k \, \chi(t)\, \mathrm{d}t\,.
\end{equation}

\par
We get the same symbol space $\mathbb{S}^m_{\mathrm{cl}}([T,+\infty[)$ for
large $T,$ if we replace all powers of $t$ by powers of $\widetilde 
t:= \gamma t+ \alpha_0$, where $\alpha=\alpha_0+{\mathcal O}(1/t)$ 
and where it is easy to go from one representation to the other.

\par\medskip 
Next look at the complementary term in the splitting of the integral
in \eqref{4.gt6}, namely $h^{\frac{j}{2}+\frac{\widetilde{K}}{2}-n}$ times
\begin{equation}\label{ny1.gt7}
 \int_1^{+\infty} \e^{\varepsilon ^2\varphi^0_2(\sigma,t)} \vartheta(\sigma, t)^\nu \varepsilon ^{2\nu +j+\widetilde K} b_j(t) \widetilde r_{\widetilde K}(\sigma,t)\chi(t)\, \mathrm{d}t\,.
\end{equation}
As noted above (see the remark preceding \eqref{2.gt6}), we may shift to the variable $\widetilde t$, where $\varphi^0_2(\sigma,t)=-C\varepsilon ^2 \widetilde t^2$, $\Re( C)>0$,
then drop the tildes and reduce us (essentially) to the case 
$\e^{\varepsilon ^2\varphi^0_2(\sigma,t)}=\e^{-\varepsilon ^2 t^2}$.

\medskip
We have $\vartheta^\nu b_j \widetilde r_{\widetilde K}\in \mathbb{S}_{\mathrm{cl}}^{j+\widetilde K}([T,+\infty[)$, $\mathrm{supp}\chi\subset [T,+\infty[$ and for $M\in \mathbb{N}$, $M\gg 1$,
\begin{equation}\label{ny2.gt7}
 \vartheta^\nu b_j \widetilde r_{\widetilde K}(t)=\sum_{\mu=-M-1}^{j+\widetilde K} d_\mu t^\mu +\mathcal{O}\Big((t+1)^{-M-2}\Big)\,.
\end{equation}
Insert the different terms of RHS\eqref{ny2.gt7} into \eqref{ny1.gt7}:

\begin{itemize}
 
 \item When $0\leq \mu\leq j+\widetilde K$, we get in view of \eqref{ny1.gt6}
\begin{equation}\label{3.gt7}
  \varepsilon ^{2\nu +j+\widetilde K-\mu}\int_1^{+\infty}
  \e^{\varepsilon ^2\varphi_2^0(\sigma,t)} \varepsilon ^\mu d_\mu
  t^{\mu}\chi(t)\, \mathrm{d}t=\varepsilon ^{2\nu +j+\widetilde K-\mu} \, \Big(\dfrac{\widetilde d_\mu}{\varepsilon }+\mathrm{an}(\varepsilon )\Big)\,.
\end{equation}

 \item When $\mu\leq -1$, we get 
 \begin{equation}\label{4.gt7}
   \varepsilon ^{2\nu +j+\widetilde K}\int_1^{+\infty}
   \e^{\varepsilon ^2\varphi_2^0(\sigma,t)}
   d_\mu t^{\mu}\chi(t)\, \mathrm{d}t=\varepsilon ^{2\nu +j+\widetilde K}\Big(\widetilde d_\mu \varepsilon ^{-\mu-1}\ln(\dfrac1\varepsilon )+\mathrm{an}(\varepsilon )\Big)\,.
 \end{equation}
 \end{itemize}

Finally from \eqref{2.gt6}, \eqref{3.gt6}, we get 
\begin{equation}\label{5.gt7}
  \varepsilon ^{2\nu +j+\widetilde K}\int_1^{+\infty}
  \e^{\varepsilon ^2\varphi_2^0(\sigma,t)}
  \mathcal{O}\left((t+1)^{-M-2}\right)\chi(t)\, \mathrm{d}t=\varepsilon ^{2\nu +j+\widetilde K}\left(\mathrm{an}(\varepsilon )+\mathcal{O}(\varepsilon ^M)\right)\,.
\end{equation}

\medskip 
Combining \eqref{ny1.gt7}-\eqref{5.gt7}, we get
\begin{align}\label{6.gt7}
  &\int_1^{+\infty} \e^{\varepsilon ^2\varphi^0_2(\sigma,t)} \vartheta(\sigma, t)^\nu
    \varepsilon ^{2\nu +j+\widetilde K}  b_j(t) \widetilde r_{\widetilde K}(\sigma,t)\chi(t)\mathrm{d}t\\
  &= \hskip-10pt\sum_{0\leq \mu\leq j+\widetilde K} \hskip-10pt
    \varepsilon ^{2\nu +j+\widetilde K-\mu} \dfrac{\widetilde d_\mu}{\varepsilon }+ \hskip-10pt\sum_{-M-1\leq \mu\leq -1} \hskip-10pt \varepsilon ^{2\nu +j+\widetilde K} \widetilde d_\mu \varepsilon ^{-\mu-1}\ln(\dfrac1\varepsilon )
    +\varepsilon ^{2\nu +j+\widetilde K}\mathcal{O}(\varepsilon ^M)+\mathrm{an}(\varepsilon )\,.\nonumber
\end{align}
Use this and \eqref{5.gt6} in \eqref{ny1.gt3} with $M\geq 2L$,
\begin{multline}\label{ny1.gt8}
  \dfrac{1}{h^{\frac{1}{2}}\varepsilon}\int_1^{+\infty} b(\zeta ,t;h)\, \e^{\frac{1}{h}\varphi (\zeta
    ,t)}\, \mathrm{d}t\\ ={\mathcal
    O}(\dfrac1\varepsilon )\left(h^{\frac{N}{2}-1}+\varepsilon ^{2L}\right)+
  \mathrm{an}(\varepsilon ) + \hbox{a linear
    combination of terms}\\
  \sum_{j=0}^{K} h^{\frac{j}{2}+\frac{\widetilde
      K}{2}-n}\varepsilon ^{2\nu}\left(\sum_{\mu =0}^{ j+\widetilde
      K} \varepsilon ^{j+\widetilde K-\mu} \dfrac{\widetilde
      d_\mu}{\varepsilon }+ \sum_{\mu=-M-1}^{ -1}
    \varepsilon ^{j+\widetilde K} \widetilde d_\mu
    \varepsilon ^{-\mu-1}\ln(\dfrac1\varepsilon )\right)
\end{multline}
with 
\begin{equation}\label{ny2.gt8}
 K,\widetilde K, N, \nu\in \mathbb{N},\ \nu<L, \ \dfrac{\widetilde K}{2}-\left[\widetilde K/3\right]<\frac{N}{2}-1,\ n\leq \left[\widetilde K/3\right]\,.
\end{equation}
Here $\widetilde d_\mu$ also depends on $j,\widetilde K,\nu$ and
$\sigma $.

\medskip
The sum in RHS\eqref{ny1.gt8} can be written
$$
\varepsilon ^{2\nu}\sum_{j=0}^K\left(h^{\frac{j}{2}+\dfrac{\widetilde K}{2}-n}p_j(\varepsilon )\dfrac{1}{\varepsilon }+\varepsilon ^{j+\widetilde K}h^{\frac{j}{2}+\frac{\widetilde K}{2}-n}q_j(\varepsilon )\ln(\dfrac1\varepsilon )\right)\,,
$$
where $p_j,q_j$, $j=1,\ldots,K$ are polynomials in $\varepsilon $  and
after extracting some powers of $h$, we get

\begin{align}\label{3.gt8}
  \dfrac{1}{h^{\frac{1}{2}}\varepsilon \,    }\int_1^{+\infty} &b(\zeta ,t;h)\,\e^{\frac{1}{h}\varphi (\zeta
    ,t)}\, \mathrm{d}t ={\mathcal
    O}(\dfrac1\varepsilon )\left(h^{\frac{N}{2}-1}+\varepsilon ^{2L}\right)
  +\mathrm{an}(\varepsilon ) + \hbox{a linear
    combination} \nonumber\\
  &\hbox{of terms } \varepsilon ^{2\nu} h^{\dfrac{\widetilde K}{2}-n} \sum_{j=0}^K
  h^{\frac{j}{2}}\left(p_j(\varepsilon )\dfrac{1}{\varepsilon }+\varepsilon ^{j+\widetilde
      K}q_j(\varepsilon )\ln(\dfrac1\varepsilon )\right)\,,
\end{align}
still with \eqref{ny2.gt8} valid.

\par\bigskip\noindent
 \textbf{\large The leading term in (\ref{rc.6}).}\label{lt}
 Recall \eqref{nyII.5} :
\begin{equation*}
  \dfrac{J(t,f,g)}{t^2}
  =\begin{cases}
-2\rmi\, \e^{\rmi\pi /4}\dfrac{\lambda +\mu }{\lambda -\mu
}(g-k \, f)+\mathcal{O}(\frac{|\zeta|}{t}) \, &\hbox{ in Case }+ +
\\[10pt]
-2\rmi\, \e^{-\rmi\pi /4} \, \Big\vert\dfrac{\lambda +\mu }{\lambda -\mu} \Big\vert  (g-k \, f)
+\mathcal{O}(\frac{|\zeta|}{t}) \,
&\hbox{ in Case }- -\\[10pt]
2\, \e^{-\rmi\pi /4}(g-k \, f)+\mathcal{O}(\frac{|\zeta|}{t}) \,\, &\hbox{ in Case }+-
  \end{cases} \,\, \mathrm{mod} \, S^{-1}\big(]0,+\infty [\big)\,.
\end{equation*}

As in \eqref{ny1.gt2} we have $a(\zeta,\widetilde\zeta(\zeta,t))=a(0,0)+\mathcal{O}\big(h^{\frac12}\varepsilon (1+t)\big)$ and using this in \eqref{ny1.gt3}, we get 
\begin{equation}\label{ny2.lt0}
\frac{1}{h^{\frac12}\varepsilon}\int_1^{+\infty} 
\hskip-7pt b(\zeta,t;h) \e^{\frac{1}{h}\varphi (\zeta ,t)} \, \mathrm{d}t =\frac{1}{h^{\frac12}\varepsilon}\int_1^{+\infty}\dfrac{J(t,f,g)}{t^2}\,\,
\e^{\varepsilon^2[\varphi_2^0 (\sigma ,t)+\mathcal{O}(h^{\frac12})+\mathcal{O}(\varepsilon)]} \, \mathrm{d}t\,.
\end{equation}
Here we use \eqref{nyII.5} and we see that the remainders  give contributions that are $\mathcal{O}(h^{\frac12})+\mathcal{O}(\varepsilon)$.
Then the leading contribution to (\ref{rc.6}) (modulo $\mathcal{O}(h^{\frac12+\delta})$, $\delta\in ]0,1/6[$) is given by 
\begin{equation}\label{ny2.lt1}
  \dfrac{1}{2\rmi}\int_1^\infty \e^{\varepsilon^2\varphi_2^0(\sigma ,t)} \, a(0,0)\, \dfrac{J(t,f,g)}{t^2} \, \mathrm{d}t={\mathcal O}(h^{\frac{1}{2}})\,. 
\end{equation}

We have
\begin{equation}\label{ny3.lt1}
  \dfrac{J(t,f,g)}{t^2}
  =\mathcal{O}\big(\frac{|\zeta|}{t}\big)+\vert \zeta\vert \, \begin{cases}
-2\rmi\, \e^{\rmi\pi /4} \, \dfrac{\lambda +\mu }{\lambda -\mu
}(\widehat g-k \, \widehat f)\quad &\hbox{ in Case }++
\\[10pt]
-2\rmi\, \e^{-\rmi\pi /4} \, \Big\vert \dfrac{\lambda +\mu }{\lambda -\mu}\Big\vert
(\widehat g-k \, \widehat f)\quad 
&\hbox{ in Case }--\\[10pt]
2\, \e^{-\rmi\pi /4}(\widehat g-k \, \widehat f)\quad &\hbox{ in Case }+-
  \end{cases} \,,
\end{equation}
where, recalling that $f$ and $g$ are linear forms in $\zeta$, we write $(f,g)=\vert \zeta \vert (\widehat f, \widehat g)$.
\noindent
Then,
\begin{equation}\label{ny4.lt1}
  \dfrac{J(t,f,g)}{t^2}
  = \mathcal{O}\big(\frac{|\zeta|}{t}\big)+2\, (\widehat g-k \, \widehat f) \vert \zeta\vert \, \times \begin{cases}
 -\rmi \e^{\rmi \pi/4} \, \dfrac{\lambda +\mu }{\lambda -\mu
}\quad &\hbox{ in Case }++
\\[10pt]
-\rmi \e^{-\rmi \pi/4} \, \Big\vert\dfrac{\lambda +\mu }{\lambda -\mu}\Big\vert\quad 
&\hbox{ in Case }--\\[10pt]
\e^{-\rmi \pi/4}  \, \quad &\hbox{ in Case }+-
  \end{cases} \,.
\end{equation}

\medskip\noindent
\textbf{\large In conclusion,} for $b$ given in (\ref{nyII.9}), we obtain after comparing the asymptotic decompositions (\ref{6.gt7}), (\ref{ny1.gt8}) and (\ref{3.gt8}): 

\begin{equation}\label{ny5.lt1}
\begin{split}
\mathrm{II}(\zeta,1)= \dfrac{1}{2\rmi} 
\int_1^{+\infty} &b(\zeta ,t;h)\e^{\frac{1}{h}\varphi (\zeta ,t)} \, \mathrm{d}t\\[10pt]
   =a(0,0) \, &\vert \zeta\vert \, (\widehat g-k \, \widehat f)\int_1^{+\infty} \e^{\frac{1}{h}\varphi (\zeta ,t)} \, \mathrm{d}t  \\[5pt]
 & \times\begin{cases}
  -\e^{\rmi \pi/4}  \, \dfrac{\lambda +\mu }{\lambda -\mu
}\quad &\hbox{ in Case }++
\\[10pt]
  -\e^{-\rmi \pi/4} \, \Big\vert\dfrac{\lambda +\mu }{\lambda -\mu}\Big\vert\quad 
&\hbox{ in Case }--\\[10pt]
  -\rmi \e^{-\rmi \pi/4} \, \quad &\hbox{ in Case }+-
  \end{cases} 
  \end{split}
\end{equation}
plus a remainder $R(\varepsilon, h)$ satisfying $R(\varepsilon, h) = \mathcal{O}(h) + \mathcal{O}(h^{1/2}\varepsilon) + \mathcal{O}(\varepsilon^2)$. The term on the right-hand side is $\mathcal{O}(h^{1/2})$. Recall that $\varepsilon=\vert \zeta\vert/\sqrt{h}\ll 1$.
  
\medskip\noindent
Recall that $\varphi_2^0(\zeta, t)$ is given by the right-hand side of (\ref{nyII.7}) with $\vartheta$ replaced by $0$. Following the treatment of (\ref{6.gt6}) for $k=0$, we see that
\begin{equation}\label{ny6.lt1}
 \frac{1}{h} \,{\varphi_2^0(\sigma ,t)} =-\dfrac{\vert \zeta \vert^2}{2h}\times
 \begin{cases}
 \Big(\dfrac{\lambda+\mu}{\sqrt{\lambda-\mu}} \, \dfrac{\vert \widehat g-k\, \widehat f\vert}{2}(t-t_c)\Big)^2\quad &\mathrm{in \, Case}\,\, + +\\[10pt]
 \Big(\dfrac{\vert \lambda+\mu\vert }{\sqrt{\vert\lambda-\mu\vert }} \, \dfrac{\vert \widehat g-k\, \widehat f\vert}{2}(t-t_c)\Big)^2\quad &\mathrm{in \, Case}\,\, - -\\[10pt]
 \Big({\sqrt{\vert \lambda-\mu\vert }} \, \dfrac{\vert \widehat g-k\, \widehat f\vert}{2}(t-t_c)\Big)^2\quad &\mathrm{in \, Case}\,\, + -\\
 \end{cases}\,.
\end{equation}

\noindent
Then,
\begin{equation}\label{ny7.lt1}
\begin{split}
\int_1^{+\infty} \e^{\frac{1}{h}\varphi(\zeta ,t)} \, \mathrm{d}t &=\int_1^{+\infty} \e^{\frac{\vert \zeta\vert}{h}\varphi_2^0(\sigma ,t)} \, \mathrm{d}t+\mathcal{O}(h^{\frac12}\varepsilon)\\ &=\mathcal{O}(h^{\frac12}\varepsilon)+\mathrm{an}(\varepsilon)+\dfrac{h^{\frac12}}{|\zeta|}\dfrac{2}{|\widehat g-k \, \widehat f|}\sqrt{\dfrac{\pi}{2}}
\begin{cases}
\dfrac{\sqrt{\lambda - \mu}}{\lambda+\mu} \, &\mathrm{in \, Case}\,\, + +\\[10pt]
\dfrac{\sqrt{|\lambda - \mu|}}{|\lambda+\mu|} \, &\mathrm{in \, Case}\,\, - -\\[10pt]
\dfrac{1}{\sqrt{\lambda - \mu}} \, &\mathrm{in \, Case}\,\, + -\\
\end{cases}\,.
\end{split}
\end{equation}

\noindent
Substituting (\ref{ny7.lt1}) into (\ref{ny5.lt1}), we obtain
\begin{equation}\label{ny8.lt1}
\mathrm{II}(\zeta,1)=h^{1/2} \,\dfrac{\sqrt{2\pi}  \, a(0,0)  }{\sqrt{|\lambda - \mu|}} \, \dfrac{\widehat g-k \, \widehat f}{\vert{\widehat g-k \, \widehat f}\vert} \, \times 
\begin{cases}
-\e^{\rmi \pi/4} \quad &\mathrm{in \, Case}\,\, + +\\[10pt]
-\e^{-\rmi \pi/4}\quad &\mathrm{in \, Case}\,\, - -\\[10pt]
-\e^{\rmi \pi/4}\quad &\mathrm{in \, Case}\,\, + -\\
\end{cases}
\end{equation} 
plus a remainder of order $\mathcal{O}(h) + \mathcal{O}(h^{1/2}\varepsilon) + \mathcal{O}(\varepsilon^2)$.

\medskip\noindent
We will now focus on the quantity $\dfrac{\widehat g-k \, \widehat f}{\vert{\widehat g-k \, \widehat f}\vert} = \dfrac{ g-k \,  f}{\vert{ g-k \,  f}\vert}$.
Recall that 
$$
\sigma=\frac{\zeta}{|\zeta|}=\begin{cases}
    \widehat{g} \e^{\rmi \pi/4}+\widehat{f} \e^{-\rmi \pi/4} \quad &\mathrm{in \, Case} \, + +\\[10pt]
     \widehat{f} \e^{\rmi \pi/4}+\widehat{g} \e^{-\rmi \pi/4} \quad &\mathrm{in \, Case} \, - -, - +
\end{cases}
$$
and that $\e^{\rmi \theta_0}$ is expressed similarly in Remark \ref{theta_0}. We get 
\begin{equation*}
\begin{split}
\mathrm{Im}(\sigma \e^{-\rmi \theta_0})
&=\begin{cases}
\mathrm{Im}\Big((\widehat{g} \e^{\rmi \pi/4}+\widehat{f} \e^{-\rmi \pi/4})(kf_0\e^{-\rmi \pi/4}+f_0 \e^{\rmi \pi/4})\Big)\quad \mathrm{in \,\, Case} \, + +\\[10pt]
\mathrm{Im}\Big((\widehat{f} \e^{\rmi \pi/4}+\widehat{g} \e^{-\rmi \pi/4})(f_0\e^{-\rmi \pi/4}+kf_0 \e^{\rmi \pi/4})\Big) \quad \mathrm{in \,\, Case} \, - - , + -
\end{cases}\\[10pt]
&=\begin{cases}
f_0(\widehat{g}-k\widehat{f}) \quad \mathrm{in \,\, Case} \, + +\\[10pt]
f_0(k\widehat{f}-\widehat{g}) \quad \mathrm{in \,\, Case} \, - - , + -
\end{cases}
\end{split}
\end{equation*}
where we recall that $f_0>0$. Thus
\begin{equation*}
\dfrac{\widehat g-k \, \widehat f}{\vert{\widehat g-k \, \widehat f}\vert} 
=
\dfrac{g-k \, f}{\vert{g-k \,  f}\vert} 
=\begin{cases}
\mathrm{sign}\big(\mathrm{Im}(\sigma \e^{-\rmi \theta_0})\big) \, &\mathrm{in \,\, Case} \, + +
\\[10pt]
-\mathrm{sign}\big(\mathrm{Im}(\sigma \e^{-\rmi \theta_0})\big) \, &\mathrm{in \,\, Case} \, - -, + -\end{cases}\,.
\end{equation*}

\noindent
Therefore \eqref{ny8.lt1} becomes
 \begin{equation}\label{ny9.lt1}
 \begin{split}
 \mathrm{II}(\zeta,1)&=
 \dfrac{1}{2\rmi}  \int_1^{+\infty}  b(\zeta ,t;h) \, \e^{\frac{1}{h}\varphi (\zeta ,t)} \, \mathrm{d}t\\[10pt]
 &  = h^{\frac{1}{2}}
 \dfrac{\sqrt{2\pi } \, }{\sqrt{\vert\lambda -\mu\vert}} \, a(0,0) \,\mathrm{sign}\big(\mathrm{Im}(\sigma \e^{-\rmi \theta_0})\big)\times
 \begin{cases}
-\e^{\rmi \pi/4}   &\, \hbox{ in Case } + +\\[10pt]
\e^{-\rmi \pi/4}  &\, \hbox{ in Case } - -\\[10pt]
\e^{\rmi \pi/4}    &\, \hbox{ in Case } + -\\
 \end{cases}\\[10pt]
 & \hbox{\rm  modulo an error of order } {\mathcal O}(h^{\frac{1}{2}}\varepsilon)+{\mathcal O}(h)+{\mathcal O}(\varepsilon^2)\,,\\[10pt]
 &  = h^{\frac{1}{2}}
 \dfrac{2\sqrt{2\pi } \, }{\sqrt{\vert\lambda -\mu\vert}} \, a(0,0) \times
 \begin{cases}
-\frac{1}{2}\e^{\rmi \pi/4} \, \mathrm{sign}\big(\mathrm{Im}(\sigma \e^{-\rmi \theta_0})\big)   &\, \hbox{ in Case } + +\\[10pt]
\frac{1}{2}\e^{-\rmi \pi/4} \, \mathrm{sign}\big(\mathrm{Im}(\sigma \e^{-\rmi \theta_0})\big)  &\, \hbox{ in Case } - -\\[10pt]
\frac{1}{2}\e^{\rmi \pi/4} \, \mathrm{sign}\big(\mathrm{Im}(\sigma \e^{-\rmi \theta_0})\big)    &\, \hbox{ in Case } + -\\
 \end{cases}\\[10pt]
 & \hbox{\rm  modulo an error of order } {\mathcal O}(h^{\frac{1}{2}}\varepsilon)+{\mathcal O}(h)+{\mathcal O}(\varepsilon^2)\,.\\
 \end{split}
\end{equation}

\subsection{Summary of this section}\label{sum}

In Proposition \ref{nyInte1} we have seen
that $\mathrm{II}(\zeta ,1)=\underset{\delta \to 0}{\lim}\mathrm{II}(\zeta
,1-\delta )$ exists and is given by 
(\ref{nyII.4}), rewritten in Proposition \ref{nyInte3} as
$\displaystyle -\dfrac{1}{2\rmi}\int_1^{+\infty} \,  b(\zeta,t;h)\, \e^{(|\zeta |^2/h)\varphi(\sigma
  ,t)}\, \mathrm{d}t$. 

\par\medskip 
Set $\varepsilon :=|\zeta |/\sqrt{h}$. When $\varepsilon \ge h^{-\delta
}$ for some fixed $\delta >0$, we have a two term asymptotic expansion
of the original integral in Section \ref{le} and the Stokes reduction
to $\mathrm{I}+\mathrm{II}+\mathrm{III}$ is not needed. The
intermediate case is when $h^{\delta }\le \varepsilon \le h^{-\delta }$
for some small and fixed $\delta >0$. In this case Proposition
\ref{ny1add4} gives an asymptotic formula for $\int_T^{+\infty} b(\zeta
,t;h) \, \e^{(|\zeta |^2/h)\phi_2 (\sigma ,t)} \, \mathrm{d}t$ 
when $T\gg \max (1,1/\varepsilon)$ assuming that $\chi $ in (\ref{7.ft7})  has
  sufficiently small support:
  For $T\ge T_0\gg 1$, $T\gg 1/\varepsilon $, we have for every $b\in
|\zeta |\mathbb{S}^0([0,+\infty [)$ and $N\in \mathbb{N}$:
 $$
   \int_T^{+\infty} b(\zeta,t;h) \e^{\frac{|\zeta|^2}{h}\varphi (\sigma ,t)}\,
   \mathrm{d}t=-\e^{\frac{|\zeta|^2}{h}\varphi (\sigma ,T)} \left(
     c^{(N)}(T)+\mathcal{O}(1)\left(\dfrac{h}{(T|\zeta|)^2}\right)^{N+1}\dfrac{h}{T|\zeta
       |}\right)\,.
 $$
 Here
 $$
 c^{(N)}=\sum_{k=0}^{N}\Big(-\dfrac{h}{|\zeta|^2\partial_t\varphi}\partial_t\Big)^{k}
 \dfrac{h}{|\zeta|^2\partial_t\varphi } b =: \sum_{k=0}^{N} c_k\,.
 $$
 We know that $\partial _t\varphi \asymp t$ for large $t$ and we can
 view (\ref{ny6.add4}) as an asymptotic formula in increasing powers of
 $1/(T\varepsilon )$.

 \par\medskip 
 We now turn to the case when $\varepsilon $ is small in the sense
 that $\varepsilon \le h^{\delta }$ for fixed small small $\delta >0$. It
 turns out that $\varepsilon $ can be used as a small asymptotic
 parameter and $\displaystyle \dfrac{1}{\varepsilon h^{1/2}}\int_1^{+\infty}
 b(\zeta, t; h) \, \e^{\frac{1}{h}\varphi (\zeta ,t)} \, \mathrm{d}t$  can first be developed as in
 (\ref{rc.6}), where ``$b$'' corresponds to our $(b/(\varepsilon
 h^{1/2})) $ and further computations lead to
 (\ref{ny1.gt8}),
 \begin{multline*}
  \dfrac{1}{h^{\frac{1}{2}}\varepsilon}\int_1^{+\infty} b(\zeta ,t;h)\, \e^{\frac{1}{h}\varphi (\zeta
    ,t)}\, \mathrm{d}t\\ ={\mathcal
    O}(\dfrac1\varepsilon )\left(h^{\frac{N}{2}-1}+\varepsilon ^{2L}\right)+
  \mathrm{an}(\varepsilon ) + \hbox{a linear
    combination of terms}\\
  \sum_{j=0}^{K} h^{\frac{j}{2}+\frac{\widetilde
      K}{2}-n}\varepsilon ^{2\nu}\left(\sum_{\mu =0}^{ j+\widetilde
      K} \varepsilon ^{j+\widetilde K-\mu} \dfrac{\widetilde
      d_\mu}{\varepsilon }+ \sum_{\mu=-M-1}^{ -1}
    \varepsilon ^{j+\widetilde K} \widetilde d_\mu
    \varepsilon ^{-\mu-1}\ln(\dfrac1\varepsilon )\right)
\end{multline*}
with (\ref{ny2.gt8}):
$$
 K,\widetilde K, N, \nu\in \mathbb{N},\ \nu<L, \ \dfrac{\widetilde K}{2}-\left[\widetilde K/3\right]<\frac{N}{2}-1,\ n\leq \left[\widetilde K/3\right]\,.
$$
Here $\widetilde d_\mu$ also depends on $j,\widetilde K,\nu$ and
$\sigma $.

\par\medskip 
This can also be written as
\begin{align*}
  \dfrac{1}{h^{\frac{1}{2}}\varepsilon \,    }\int_1^{+\infty} b(\zeta ,t;h)\,&\e^{\frac{1}{h}\varphi (\zeta
    ,t)}\, \mathrm{d}t ={\mathcal
    O}(\dfrac1\varepsilon )\left(h^{\frac{N}{2}-1}+\varepsilon ^{2L}\right)
  +\mathrm{an}(\varepsilon ) + \hbox{a linear
    combination} \\
  &\hbox{of terms } \varepsilon ^{2\nu} h^{\dfrac{\widetilde K}{2}-n} \sum_{j=0}^K
  h^{\frac{j}{2}}\left(p_j(\varepsilon )\dfrac{1}{\varepsilon }+\varepsilon ^{j+\widetilde
      K}q_j(\varepsilon )\ln(\dfrac1\varepsilon )\right)\,,
\end{align*}
where $p_j$, $q_j$ are polynomials in $\varepsilon $.
still with (\ref{ny2.gt8}) valid.

\par\medskip
From these considerations,  together with Proposition \ref{nyInte1}, one obtains the leading-order contribution to the second term in the decomposition of Section \ref{Sto}, namely $\mathrm{II}(\zeta,1)$, given by (\ref{ny9.lt1}), modulo an error of order ${\mathcal O}(h^{\frac{1}{2}}\varepsilon)+{\mathcal O}(h)+{\mathcal O}(\varepsilon^2)$: 

 \begin{equation*}
 \begin{split}
 \mathrm{II}(\zeta,1)&=
 \dfrac{1}{2\rmi}  \int_1^{+\infty}  b(\zeta ,t;h) \, \e^{\frac{1}{h}\varphi (\zeta ,t)} \, \mathrm{d}t\\[10pt]
 &  = h^{\frac{1}{2}}
 \dfrac{\sqrt{2\pi } \, }{\sqrt{\vert\lambda -\mu\vert}} \, a(0,0) \,\mathrm{sign}\big(\mathrm{Im}(\sigma \e^{-\rmi \theta_0})\big)\times
 \begin{cases}
-\e^{\rmi \pi/4}   &\, \hbox{ in Case } + +\\[10pt]
\e^{-\rmi \pi/4}  &\, \hbox{ in Case } - -\\[10pt]
\e^{\rmi \pi/4}    &\, \hbox{ in Case } + -\\
 \end{cases}\\[10pt]
 & \hbox{\rm  modulo an error of order } {\mathcal O}(h^{\frac{1}{2}}\varepsilon)+{\mathcal O}(h)+{\mathcal O}(\varepsilon^2)\,,\\[10pt]
 &  = h^{\frac{1}{2}}
 \dfrac{2\sqrt{2\pi } \, }{\sqrt{\vert\lambda -\mu\vert}} \, a(0,0) \times
 \begin{cases}
-\frac{1}{2}\e^{\rmi \pi/4}\mathrm{sign}\big(\mathrm{Im}(\sigma \e^{-\rmi \theta_0})\big)   &\, \hbox{ in Case } + +\\[10pt]
\frac{1}{2}\e^{-\rmi \pi/4}\mathrm{sign}\big(\mathrm{Im}(\sigma \e^{-\rmi \theta_0})\big)  &\, \hbox{ in Case } - -\\[10pt]
\frac{1}{2}\e^{\rmi \pi/4} \mathrm{sign}\big(\mathrm{Im}(\sigma \e^{-\rmi \theta_0})\big)    &\, \hbox{ in Case } + -\\
 \end{cases}\\[10pt]
 & \hbox{\rm  modulo an error of order } {\mathcal O}(h^{\frac{1}{2}}\varepsilon)+{\mathcal O}(h)+{\mathcal O}(\varepsilon^2)\,.
 \end{split}
\end{equation*}

\section{The term \texorpdfstring{$\mathrm{III}(\zeta,1)$}{mathrm{III}(zeta,1)} in (\ref{5.dsto5})}
\label{tt}
\setcounter{equation}{0}

\par 
As we saw in Section \ref{Sto}, we can pass to the limit $\theta
=1$ in the expressions for $\mathrm{I}(\zeta ,\theta )$,
$\mathrm{II}(\zeta ,\theta )$, $\mathrm{III}(\zeta ,\theta )$. In the
expression for $\mathrm{III}(\zeta ,\theta )$ in (\ref{9.mod1}) we get
\begin{equation}\label{1.tt1}
  \mathrm{III}(\zeta ,1)=\int_0^1\hskip-5pt\iint_{\Gamma (\theta )}\dfrac{(a\chi \e^{\rmi\phi /h})(\omega ,\widetilde{\omega })}
  {\omega -\zeta }\nu
  \rfloor \mathrm{d}_{\omega ,\widetilde{\omega }}\left(\chi (\omega
    ,\widetilde{\omega })\dfrac{\mathrm{d}\widetilde{\omega }\wedge \mathrm{d}\omega }{2\rmi}
  \right)\mathrm{d}\theta\,.
\end{equation}
By (\ref{4.rem1}), (\ref{2.mod2+-}), $(2\rmi)^{-1}{{\mathrm{d}\widetilde{\omega }\wedge \mathrm{d}\omega
  }_\vert}_{\Gamma (\theta )}=\kappa (\theta )\, \mathrm{d}f\wedge
\mathrm{d}\widetilde{f}$, where we shall only use that $\kappa (\theta )={\cal
  O}(1)$. Use (\ref{4.imfi1}) and the coordinates $s_+,\, s_-$ in
(\ref{1.fid2}) to get
\begin{equation}\label{2.tt1}
\mathrm{III}(\zeta ,1)=\int_0^1\hskip-5pt\left(\iint_{\Gamma (\theta
    )}\dfrac{{\mathcal O}(1)(|\partial _{\overline{\omega }}\chi
    |+|\partial _{\overline{\widetilde{\omega }}}\chi
    |)\, \e^{-\theta (f^2+\widetilde{f}^2) /{\mathcal
    O}(h)})}{(s_+-s_+^0)\e^{\rmi\pi /4}+(s_--s_-^0)\e^{-\rmi\pi /4}}
\mathrm{d}f\mathrm{d}\widetilde{f}\right)\mathrm{d}\theta\,.
\end{equation}
Here $\omega =s_+\e^{\rmi\pi /4}+s_-\e^{-\rmi\pi /4}$, $\zeta =s_+^0\e^{\rmi\pi
  /4}+s_-^0\e^{-\rmi\pi /4}$.
Write as in (\ref{2.mod1})
$$
K^\theta =\begin{pmatrix}k_{11} & k_{12}\\k_{21} &
  k_{22}
  \end{pmatrix}\,,\quad k_{\nu ,\mu }=k^\theta _{\nu ,\mu }\,.
$$

\par 
Combining (\ref{1.fid4}), (\ref{1.mod1}), we get $s_+=g$,
$s_-=f$ in Case $++$ and $s_+=f$, $s_-=g$ in Cases $+-$, $--$, hence
\begin{equation}\label{3.tt1}\begin{split}
  \begin{pmatrix}s_+\\ s_-\end{pmatrix}&=\begin{pmatrix}k_{11} & k_{12}\\
      1 &0\end{pmatrix}\begin{pmatrix}f \\
      \widetilde{f}\end{pmatrix},\quad \hbox{ in Case }++\\
  \begin{pmatrix}s_+\\ s_-\end{pmatrix}&=  \begin{pmatrix}1 &0\\
    k_{21} &k_{22}\end{pmatrix} \begin{pmatrix}f \\
      \widetilde{f}\end{pmatrix},\quad \hbox{ in Cases }+-,\ --
  \end{split}\,,
\end{equation}
where we recall that $|k_{12}|,\, |k_{21}|\asymp 1-\theta $ by
(\ref{2+.mod1}). Inversion of (\ref{3.tt1}) gives

\begin{equation}\label{4.tt1}\begin{split}
  \begin{pmatrix}f \\ \widetilde{f}\end{pmatrix}
  &=\begin{pmatrix}0 & 1\\
   \dfrac{1}{k_{12}} &
   -\dfrac{k_{11}}{k_{12}}\end{pmatrix}\begin{pmatrix}s_+\\
   s_-\end{pmatrix}\,,\quad \hbox{ in Case }++\\ 
 \begin{pmatrix}f \\ \widetilde{f}\end{pmatrix}&=\begin{pmatrix}1 &0\\
   -\dfrac{k_{21}}{k_{22}} &\dfrac{1}{k_{22}}\end{pmatrix}\begin{pmatrix}s_+\\
   s_-\end{pmatrix}\,,\quad 
 \hbox{ in Cases }+-,\ --
 \end{split}\,.
\end{equation}
In Cases $+-$, $--$, choose $\ell =0$. Then $k_{22}\asymp 1-\theta$.

\par\medskip
Similarly to (\ref{3.tt1}), we have
\begin{equation}\label{5.tt1}\begin{split}
  \begin{pmatrix}s_+^0\\ s_-^0\end{pmatrix}&=\begin{pmatrix}k_{11} & k_{12}\\
      1 &0\end{pmatrix}\begin{pmatrix}f^0 \\
      \widetilde{f}^0\end{pmatrix},\hbox{ in Case }++\\
  \begin{pmatrix}s_+^0\\ s_-^0\end{pmatrix}&=  \begin{pmatrix}1 &0\\
    k_{21} &k_{22}\end{pmatrix} \begin{pmatrix}f ^0 \\
      \widetilde{f}^0\end{pmatrix},\hbox{ in Cases }+-,\ --
  \end{split}\,,
\end{equation}
so
\begin{equation}\label{1.tt2}\begin{split}
  &(s_+-s^0_+)\e^{\rmi\pi /4}+(s_--s^0_-)\e^{-\rmi\pi /4}=
  \\ & 
  \begin{cases}
  \Big(k_{11}(f-f_0)+k_{12}(\widetilde{f}-\widetilde{f}^0)\Big)\e^{\rmi\pi
    /4}+(f-f^0)\e^{-\rmi\pi /4}\qquad \hbox{ in Case }++\\
  (f-f^0)\e^{\rmi\pi /4}+k_{21}(f-f_0)\e^{-\rmi\pi
    /4}+k_{22}(\widetilde{f}-\widetilde{f}^0)\e^{-\rmi\pi /4}
 \quad \hbox{ in Cases }+-,\,--
\end{cases}\,. 
  \end{split}
\end{equation}

\par 
As in \cite{KlSjZe26_01} $\chi $ is first defined in
$C_0^\infty(\Gamma (0)) $, $=1$ near $(0,0)$, then almost
holomorphically extended to $C_0^\infty ({\mathbb C}^2_{\omega
  ,\widetilde{\omega }})$ in such a way that it is equal to 1 near
$(0,0)$ in ${\mathbb C}^2_{\omega ,\widetilde{\omega }}$. Then $\partial
_{\overline{\omega }}\chi $, $\partial _{\overline{\widetilde{\omega
    }}}\chi $
are supported away from $(0,0)$ and their restrictions to $\Gamma
(\theta )$ are ${\mathcal O}(\theta ^\infty )$ uniformly in $\theta $. It
follows that on $\Gamma (\theta )$,
\begin{equation}\label{2.tt2}
\e^{-\theta (f^2+\widetilde{f}^2)/{\mathcal O}(h)}\Big(|\partial
_{\overline{\omega }}\chi |+|\partial _{\overline{\widetilde{\omega
    }}}\chi |\Big)={\mathcal O}(\theta ^\infty ) \, \e^{-\theta /(Ch)}\,,
\end{equation}
uniformly for $0\le \theta \le 1$.

\par\medskip
Write $x=f-f^0$,
$y=\widetilde{f}-\widetilde{f}^0$,
\begin{equation*}
  \begin{split}
    &k_*=k_{11},\quad  \delta =k_{12},\quad \hbox{ in Case }++,\\
    &k_*=k_{21},\ \quad\delta =k_{22},\quad\hbox{ in Cases }+-,\, --
  \end{split}\,,
\end{equation*}
so that $\delta \asymp 1-\theta $. Using (\ref{1.tt2}), (\ref{2.tt2})
in (\ref{2.tt1}) , we get
\begin{equation}\label{3.tt2}
  \mathrm{III}(\zeta ,1)=\int_0^1{\mathcal O}(\theta ^\infty ) \,\e^{-\theta
    /(Ch)}\left(\iint_K\dfrac{1}{|(x,k_*x+\delta y)|} \mathrm{d}x\mathrm{d}y \right)
  \mathrm{d}\theta\,,
\end{equation}
$K$ is some fixed compact set in ${\mathbb R}^2$.
Here we use that $\theta^N\, \e^{-\theta /(Ch)}={\mathcal O}(h^N)$, so
${\mathcal O}(h^\infty ) \, \e^{-\theta /(Ch)}={\mathcal O}(\theta ^\infty h^\infty)$.

\medskip
When $\delta \ge \delta _0\ge 1/{\mathcal O}(1)$, i.e. when
$1-\theta \ge 1-\theta _0\ge 1/{\mathcal O}(1)$, the linear forms
$k_*x+\delta y$, $x$ are uniformly linearly independent, hence
$\iint_K |(x,k_{11}x+\delta y)|^{-1}\mathrm{d}x\mathrm{d}y={\mathcal O}(1)$ and
\begin{equation}\label{4.tt2}
 \int_0^{\theta _0}{\mathcal O}(\theta ^\infty )\, \e^{-\theta
    /(Ch)}\left(\iint _K\dfrac{1}{|(x,k_*x+\delta y)|} \, \mathrm{d}x\mathrm{d}y \right)
  \mathrm{d}\theta ={\mathcal O}(h^\infty)\,.
\end{equation}

\par
The change of variables
\begin{equation*}
 \begin{pmatrix}X\\ Y\end{pmatrix}=\begin{pmatrix}1 & 0\\
      k_* & \delta
      \end{pmatrix}\begin{pmatrix}x \\
      y\end{pmatrix}
\end{equation*}
has Jacobian determinant $\delta$, hence
\begin{equation}\label{5.tt2}
 \iint_K \dfrac{1}{|x|+|k_*x+\delta y|}\,\mathrm{d}x\,\mathrm{d}y
=\dfrac{1}{\delta}
\iint_{\widetilde K_\delta}
\dfrac{1}{|X|+|Y|}\,\mathrm{d}X\,\mathrm{d}Y\,,
\end{equation}
where
$$
\widetilde K_\delta
\subset
\{(X,k_*X): \, |X|\le C\}+B(0,C\delta)\,,
$$
for some positive constant $C>0$.
After a rotation in \(\mathbb R^2\), we may assume $k_*=0$. Then
$$
\iint_{\widetilde K_\delta}
\dfrac{1}{|X|+|Y|}\,\mathrm{d}X\,\mathrm{d}Y
\le C_1
\int_{-C}^{C}
\int_{-C\delta}^{C\delta}
\dfrac{1}{|X|+|Y|}  \, \mathrm{d}X\,\mathrm{d}Y\,,
$$
for some positive constant $C_1>0$. By symmetry,
$$
\iint_{\widetilde K_\delta}
\dfrac{1}{|X|+|Y|}\,\mathrm{d}X\,\mathrm{d}Y
\le 4C_1
\int_0^C
\int_0^{C\delta}
\dfrac{1}{X+Y}  \, \mathrm{d}X\,\mathrm{d}Y
=4C_1
\int_0^C
\ln\!\left(\dfrac{X+C\delta}{X}\right)\mathrm{d}X\,.
$$
Since
$$
\ln\!\left(\dfrac{X+C\delta}{X}\right)
=
\ln\!\left(1+\dfrac{C\delta}{X}\right)\,,
$$
(\ref{5.tt2}) becomes
\begin{equation}\label{6.tt2}
\begin{split}
\iint_K \dfrac{1}{|x|+|k_*x+\delta y|}\,\mathrm{d}x\,\mathrm{d}y&=
\dfrac{4C_1}{\delta}
\int_0^C\ln\!\left(1+\dfrac{C\delta}{X}\right) \, \mathrm{d}X\\
&=
4C_1C\int_{\delta}^{+\infty} \dfrac{\ln\!\big(1+u\big)}{u^2} \, \mathrm{d}u
\,,
\end{split}
\end{equation}
for the last equality we use the change of variable $u:=\dfrac{C\delta}{X}$.
Now we split the last integral:
$$
\int_{\delta}^{+\infty} \dfrac{\ln\!\big(1+u\big)}{u^2} \, \mathrm{d}u=
\int_{\delta}^{1} \dfrac{\ln\!\big(1+u\big)}{u^2} \, \mathrm{d}u+\int_{1}^{+\infty} \dfrac{\ln\!\big(1+u\big)}{u^2} \, \mathrm{d}u\,.
$$
For $u\in [0,1]$, one has $\ln\!\big(1+u\big)\leq u$ the first integral in the right hand side becomes
$$
\int_{\delta}^{1} \dfrac{\ln\!\big(1+u\big)}{u^2} \, \mathrm{d}u\leq 
\int_{\delta}^{1} \dfrac{1}{u} \, \mathrm{d}u=\ln\!\dfrac{1}{\delta}<+\infty\,.
$$
Then, (\ref{6.tt2}) becomes
\begin{equation}\label{7.tt2}
\iint_K \dfrac{1}{|x|+|k_*x+\delta y|}\,\mathrm{d}x\,\mathrm{d}y
\le C_2 \ln\!\dfrac{1}{\delta}\,,
\end{equation}
for some positive constant $C_2$. Here $0<\delta\le \e^{-C_0}$ with $\displaystyle C_0:=\int_{1}^{+\infty} \dfrac{\ln\!\big(1+u\big)}{u^2} \, \mathrm{d}u<+\infty$.

\par\smallskip\noindent
Substituting this estimate into (\ref{3.tt2}) and recalling that
$\delta \gtrsim 1-\theta$,
we obtain
 \begin{equation}\label{8.tt2}
\mathrm{III}(\zeta ,1)= \int_0^1
\mathcal{O}(\theta^\infty)\,
\mathcal{O}(h^\infty)\,
\ln\!\dfrac{1}{1-\theta}\,
\mathrm{d}\theta={\mathcal O}(h^\infty)\,.
\end{equation}

\section{Outlook}\label{cc}

In this paper, we have presented a detailed discussion of the
integral (\ref{int.1}) for values of $0<h\ll 1$ with a stationary
point of the phase $\phi(\omega)$ at $\omega=0$, and this for a wide
range of values of the singularity $\zeta$ and for general signature
of the non-degenerate Hessian of $\phi$. In the case $|\zeta|\gg
\sqrt{h}$, the contribution of the Cauchy kernel and the stationary
point can be simply separated by a partition of unity argument.
For
$|\zeta|\leq \sqrt{h}$, this is no longer possible, a
polarization approach was applied. In this approach the problem is
considered on the anti-diagonal of $\mathbb{C}^{2}$ with variables
$\omega$, $\widetilde{\omega}$ where
$\widetilde{\omega}=\overline{\omega}$,
where steepest descent contours were considered.
An application of Stokes' theorem allowed for a decomposition of the to
be studied integral into three terms. For each of these terms the
dominant contributions for small $h$ for various domains of $|\zeta|$
were presented.

The main application is in
the inverse scattering approach for the DS II equation
(\ref{eq:DSII}). For this equation the direct scattering
approach is given by the Dirac system (\ref{dbarphi}) with the
asymptotic conditions (\ref{Phisasym}). For given initial data $q$ of
the DS II equation, the scattering data, the reflection coefficient
$R$, is given by (\ref{reflc}).
In \cite{KlSjSt23_02,KlSjSt23_01} asymptotic formulae for large $|k|$
(small $h:=|k|^{-1}$) were
derived for the reflection coefficient for the characteristic
function of a compact domain with smooth strictly convex boundary.
In the case of the unit disk one gets
\begin{equation}
	R \approx \dfrac{2}{\sqrt{\pi
	|k|^{3}}}\left(\sin\Big(2|k|-\frac{\pi}{4}\Big)-\dfrac{5}{16|k|}\cos\Big(2|k|-\frac{\pi}{4}\Big)\right)\,,
	\label{Rasym}
\end{equation}
see \cite[Subsection 4.4, page 4935]{KlSjSt23_01}, and \cite[Subsection 6.3]{KlSjSt23_02} for more details.

The DS II equations (\ref{eq:DSII}) are completely
integrable in the sense that a Lax pair exists, the first part of the
Lax pair being (\ref{dbarphi}). Here $\phi_{1}$, $\phi_{2}$, $q$ can
be seen as having a dependence on the physical time $t$ which is
suppressed since it will not be studied in this paper. However, it
will play a role in the second equation of the Lax pair. We put
$\psi=
\begin{pmatrix}
	\phi_{1}e^{kz} \\
	\phi_{2}e^{\overline{kz}}
\end{pmatrix}
$ and get for the Lax pair
\begin{eqnarray}
\label{eq:specprob}
\psi_{x} + i \sigma_{3} \psi_{y} &=& \pmtwo{0}{q}{\overline{q}}{0} \psi, \\
\label{eq:TimeEvolve}
\psi_{t} &=& \pmtwo
{i \dbar^{-1} \partial \left( |q|^{2} \right)/2}{-i \partial q}
{i \dbar \overline{q}} {-i \dbar^{-1} \partial \left( |q|^{2}
\right)/2} \psi \nonumber\\
&& - \pmtwo{0}{q}{\overline{q}}{0} \psi_{y} + i \sigma_{3}\psi_{yy} \ ,
\end{eqnarray}
where $\sigma_{3}=\mbox{diag}(1,-1)$ is a Pauli matrix.
Because of this equation, the reflection coefficient evolves in time by a trivial phase factor:
\begin{equation}\label{Rt}
R(k;t)=R(k;0)\mathrm{e}^{4\mathrm{i} t\mathrm{Re}(k^2)}\,.
\end{equation}
The inverse scattering transform for DS II, i.e. the reconstruction
of $q(z,t)$ for given $R(k;t)$ is again given by
(\ref{dbarphi}) and
(\ref{Phisasym}) after the exchange of $k$ and $z$ and $q$ and $R$
respectively. Since the system (\ref{dbarphi})
can be written with (\ref{Phisasym}) in the form
\begin{align}
	\upphi_{1}&=1-\dfrac{1}{2\pi} \int_{\mathbb{C}}
	\dfrac{q}{\omega-z}\exp(\overline{k} \, \overline{\omega}-k \, \omega)\upphi_{2} \, {\ensuremath{L(\mathrm{d}\omega)}}
	\nonumber\\
	\upphi_{2}&=-\dfrac{1}{2\pi} \int_{\mathbb{C}}
	\dfrac{\bar{q}}{\overline{\omega}-\bar{z}}\exp(k \, \omega-\overline{k} \, \overline{\omega})\upphi_{1} \, {\ensuremath{L(\mathrm{d}\omega)}}\,,
	\label{phi1inv}
\end{align}
it can be solved iteratively  as in \cite{KlSjSt23_02} with the
lowest order terms being $\upphi_{1}^{0}=1$, $\upphi_{2}^{0}=0$. This
leads to the  lowest order non-trivial contribution to $\upphi_{2}$
\begin{equation}
	\upphi_{2}^{1}=-\dfrac{1}{2\pi} \int_{\mathbb{C}}
	\dfrac{\bar{q}}{\overline{\omega}-\bar{z}}\exp(k \, \omega-\overline{k} \, \overline{\omega}) \, {\ensuremath{L(\mathrm{d}\omega)}}\,.
	\label{phi2inv}
\end{equation}
For the example that $\bar{q}$ is given by the asymptotic expression
(\ref{Rasym}) and (\ref{Rt}), we can write $\upphi_{2}^{1}=
\bar{I}_{+}+\bar{I}_{-}$, where $I_{\pm}$ are in leading order integrals of the form
(\ref{int.1}) with
$$
a_{\pm}=\pm\dfrac{1}{\sqrt{\pi |\omega|^{3}}}\,,\qquad \phi_{\pm}=
	2\tau
	(\omega^{2}+\overline{\omega}^{2})+\dfrac{k\omega-\bar{k}\overline{\omega}}{\mathrm{i}}\pm 2\sqrt{\omega\overline{\omega}}\,.
$$
Thus the asymptotic expressions obtained in this paper will allow to
set up a hybrid numerical approach for the inverse scattering for DS
II for initial data with compact support on a disk: for small values
of $h$, the asymptotic formulae (\ref{Rasym}) will be applied with the
techniques of the present paper (the stationary points will be
determined numerically), whereas a fully numerical treatment will be
applied for larger values of $h$. This should allow to treat general
values of $h$ with the same accuracy, which will be the subject of
future work.

\begin{appendices}

\section{A uniform estimate for \texorpdfstring{${{\Im \phi}_\vert}_{\Gamma (\theta )},$}{} \texorpdfstring{$0\le \theta \le 1 $}.}\label{imfi}

In this appendix, we derive a uniform estimate for the imaginary part of the phase function $\phi$ on deformed real two-dimensional planes in
$\mathbb{C}^2$. More precisely, we shall prove that

\begin{equation}\label{4.imfi1}
  \Im \phi _2(\omega 
  ,\widetilde{\omega })\asymp \theta (|\omega |^2+|\widetilde{\omega
  }|^2)\hbox{ on }\Gamma (\theta )\,,
\end{equation}
uniformly for $\theta \in [0,1]$. 
First, by (\ref{6.fid4}), the estimate holds uniformly for 
$\theta \in [\theta _0,1]$ for every fixed
$\theta _0\in ]0,1]$. Hence, it remains to investigate the regime where $\theta$ tends to 0. We recall from (\ref{1.fid1}) or (\ref{3.fid1}) that
\begin{equation}\label{3.imfi1}
\Im \phi _2=0\hbox{ on }\Gamma (0)\,,
\end{equation}
so it suffices to
show that
\begin{equation}\label{5.imfi1}
\nu (\Im \phi _2)(\omega ,\widetilde{\omega })\asymp 
|\omega |^2+|\widetilde{\omega
  }|^2\hbox{ on }\Gamma (0)\,,
\end{equation}
where $\nu $ is the deformation vector field with linear coefficients
in (\ref{4.mod1}), (\ref{4,5.mod1}).

From (\ref{1.fid4}) and (\ref{1,5.fid4}), (\ref{2,5.fid4}), we
obtain on $\Gamma (\theta)$,
\begin{equation}\label{1.imfi1}
\Im \phi _2=\dfrac{|\lambda \mu | }{2|\lambda -\mu |}f^2+\dfrac{|\lambda-\mu | }{8} \, \widetilde{f}^2-\left(\dfrac{|\lambda \mu| }{2|\lambda-\mu |}g^2+\dfrac{|\lambda -\mu | }{8} \,\widetilde{g}^2 \right)\,.
\end{equation}

Using the last equality, (\ref{3.imfi1}) and (\ref{4.mod1}), we get on $\Gamma (0)$ in Cases $++$, $--$:
\begin{equation}\label{1*.imfi2}\begin{split}
    \nu (\Im \phi _2) =&
    -\left((k+\dfrac{\lambda -\mu }{\lambda +\mu
  })f-\dfrac{\lambda -\mu }{\lambda +\mu }\widetilde{f} \right)
\dfrac{|\lambda \mu | }{|\lambda -\mu | }g\\[0.5em] 
&-\left(-\dfrac{4\lambda \mu
  }{\lambda ^2-\mu ^2}f+(\ell - \dfrac{\lambda -\mu }{\lambda +\mu
  })\widetilde{f} \right)\dfrac{|\lambda -\mu | }{4}\widetilde{g}\,.
\end{split}
\end{equation}
Here by (\ref{Ktheta++}) (valid also in Case $--$), we have
\begin{equation}\label{2.imfi2}
\Gamma (0):\ \begin{cases}g=\dfrac{\lambda -\mu }{\lambda +\mu
  }(\widetilde{f}-f)
  \\[0.7em]
  \widetilde{g}=\dfrac{4\lambda \mu }{\lambda ^2-\mu ^2}f+\dfrac{\lambda
  -\mu }{\lambda +\mu }\widetilde{f}
\end{cases}.
\end{equation}

\par\medskip\noindent
Thus in Case $++$ we have on $\Gamma (0)$,
\begin{equation}\label{3.imfi2}
\begin{aligned}
\hskip-15pt\nu (\Im \phi _2)=&\left(kf+\dfrac{\lambda -\mu }{\lambda +\mu }(f-\widetilde{f}) \right)
\dfrac{\lambda \mu }{\lambda -\mu }\dfrac{\lambda -\mu }{\lambda +\mu
}(f-\widetilde{f})\\[0.5em] 
&-\left(-\left( \dfrac{4\lambda \mu }{\lambda ^2-\mu ^2}f+\dfrac{\lambda
      -\mu }{\lambda +\mu }\widetilde{f}\right)+\ell \widetilde{f} \right)
\dfrac{\lambda -\mu }{4}\left(\dfrac{4\lambda \mu }{\lambda
    ^2-\mu^2}f+\dfrac{\lambda -\mu }{\lambda +\mu }\widetilde{f}
\right)\\[0.7em] 
=&\dfrac{(\lambda -\mu )\lambda \mu }{(\lambda +\mu
  )^2}(f-\widetilde{f})^2
+
\dfrac{\lambda -\mu }{4(\lambda +\mu )^2}\left(\dfrac{4\lambda \mu
  }{\lambda -\mu }f+(\lambda -\mu )\widetilde{f} \right)^2\\[0.5em] 
&+k\dfrac{\lambda \mu }{\lambda +\mu }f(f-\widetilde{f})-\ell
\dfrac{\lambda -\mu }{4}\widetilde{f}\left(\dfrac{4\lambda \mu }{\lambda^2-\mu^2
  }f+\dfrac{\lambda -\mu }{\lambda +\mu }\widetilde{f}
\right)\\[0.7em] 
=&
\dfrac{(\lambda -\mu )\lambda \mu }{(\lambda +\mu
  )^2}(f-\widetilde{f})^2
+
\dfrac{1}{4(\lambda -\mu)(\lambda +\mu )^2}\left(4\lambda \mu
f+(\lambda -\mu )^2\widetilde{f} \right)^2\\[0.5em] 
&+k\dfrac{\lambda \mu }{\lambda +\mu }f(f-\widetilde{f})-
\dfrac{\ell}{4(\lambda -\mu )(\lambda +\mu
  )^2}\left(4\lambda \mu f+(\lambda -\mu)^2\widetilde{f}
\right)\widetilde{f}\,.
\end{aligned}
\end{equation}

\par\bigskip\noindent
In Case $--$ we get on $\Gamma (0)$,
\begin{equation}\label{4.imfi2}
\begin{split}
\hskip-19pt\nu (\Im \phi _2)=&-\left(kf+\dfrac{\lambda -\mu }{\lambda +\mu }(f-\widetilde{f}) \right)
\dfrac{\lambda \mu }{\lambda -\mu }\dfrac{\lambda -\mu }{\lambda +\mu
}(f-\widetilde{f})\\[0.5em] 
&+\left(-\left( \dfrac{4\lambda \mu }{\lambda ^2-\mu ^2}f+\dfrac{\lambda
      -\mu }{\lambda +\mu }\widetilde{f}\right)+\ell \widetilde{f} \right)
\dfrac{\lambda -\mu }{4}\left(\dfrac{4\lambda \mu }{\lambda
    ^2-\mu^2}f+\dfrac{\lambda -\mu }{\lambda +\mu }\widetilde{f}
\right)\\[0.7em] 
=&-\dfrac{(\lambda -\mu )\lambda \mu }{(\lambda +\mu
  )^2}(f-\widetilde{f})^2
-
\dfrac{\lambda -\mu }{4(\lambda +\mu )^2}\left(\dfrac{4\lambda \mu
  }{\lambda -\mu }f+(\lambda -\mu )\widetilde{f} \right)^2\\[0.5em] 
&-k\dfrac{\lambda \mu }{\lambda +\mu }f(f-\widetilde{f})+\ell
\dfrac{\lambda -\mu }{4(\lambda +\mu
  )}\widetilde{f}\left(\dfrac{4\lambda \mu }{\lambda -\mu
  }f+(\lambda -\mu)\widetilde{f}
\right)\\[0.7em] 
=&-\dfrac{(\lambda -\mu )\lambda \mu }{(\lambda +\mu
  )^2}(f-\widetilde{f})^2
-\dfrac{1}{4(\lambda -\mu)(\lambda +\mu )^2}\left(4\lambda \mu
  f+(\lambda -\mu )^2\widetilde{f} \right)^2\\[0.5em]
&-k\dfrac{\lambda \mu }{\lambda +\mu }f(f-\widetilde{f})+
\dfrac{\ell}{4(\lambda +\mu)}\widetilde{f}\left(4\lambda \mu f+(\lambda -\mu )^2\widetilde{f}
\right)\,.
\end{split}
\end{equation}

\par\medskip\noindent 
Since
$$
\det \begin{pmatrix}1 & -1\\
  \dfrac{ 4\lambda \mu }{\lambda -\mu } & \lambda -\mu \end{pmatrix}
= \lambda -\mu  +\dfrac{4\lambda \mu }{\lambda -\mu }=\dfrac{(\lambda
  +\mu )^2}{\lambda -\mu }\ne 0\, ,
$$
so the linear forms $\big[f-\widetilde{f} \,\big]$ and $\big[
\dfrac{4\lambda \mu }{\lambda
  -\mu }f+(\lambda -\mu )\widetilde{f}\, \big]$ are linearly independent, we conclude that in Cases $++$ and $--$
\begin{equation}\label{5.imfi2}
  \nu (\Im \phi _2)\asymp f^2+\widetilde{f}^2 \, \hbox{ on } \, \Gamma (0) \, 
  \hbox{ when } \, |\ell |, \, |k|\ll 1\,,
\end{equation}
and hence that (\ref{5.imfi1}) holds for such $\ell,\, k$.

\par\medskip
We next look at Case $+-$. In this case we have (\ref{4,5.mod1}):
\begin{equation*}
\nu =\left(\Big(k+\dfrac{\lambda +\mu }{\lambda -\mu }\Big)f-\widetilde{f}
\right)\dfrac{\partial }{\partial g}+\left(\dfrac{4\lambda \mu
  }{(\lambda -\mu )^2}f+\Big(\ell -\dfrac{\lambda +\mu }{\lambda -\mu }\Big)\widetilde{f}
\right)\dfrac{\partial }{\partial \widetilde{g}}\,,
\end{equation*}
and (\ref{1.imfi1}) reads
\begin{equation*}
\Im \phi _2=-\dfrac{\lambda \mu  }{2(\lambda -\mu )}f^2+\dfrac{\lambda
  -\mu  }{8}\widetilde{f}^2-\left(-\dfrac{\lambda \mu }{2(\lambda
    -\mu )}g^2+\dfrac{\lambda -\mu  }{8}\widetilde{g}^2 \right).
\end{equation*}
Then
$$
\nu (\Im \phi _2)=\left(\Big(k+\dfrac{\lambda +\mu }{\lambda -\mu }
  \Big)f-\widetilde{f} \right)\dfrac{\lambda \mu }{\lambda -\mu
}g-\left(\dfrac{4\lambda \mu }{(\lambda -\mu )^2}f+\Big(\ell - 
    \dfrac{\lambda +\mu }{\lambda -\mu } \Big)\widetilde{f}
\right)\dfrac{\lambda -\mu }{4}\widetilde{g}\,.
$$
In Case $+-$ we have by (\ref{Ktheta+-}) and the adjacent discussion
$$
\Gamma (0):\ \begin{cases}g=-\dfrac{\lambda +\mu }{\lambda -\mu
  }f+\widetilde{f}\\[0.5em]
\widetilde{g}=-\dfrac{4\lambda \mu }{(\lambda -\mu )^2}f+\dfrac{\lambda
  +\mu }{\lambda -\mu }\widetilde{f}
\end{cases}.
$$
Hence on $\Gamma (0)$,
\begin{equation*}
\begin{split} 
\nu (\Im \phi _2)=&\left(\left(k+\dfrac{\lambda +\mu }{\lambda -\mu }
    \right)f -\widetilde{f} \right)\dfrac{\lambda \mu }{\lambda -\mu
  }\left(\widetilde{f}-\dfrac{\lambda +\mu }{\lambda -\mu }f \right)\\[0.5em]
 & -\left(\dfrac{4\lambda \mu }{(\lambda -\mu )^2}f+\left(\ell
      -\dfrac{\lambda +\mu }{\lambda -\mu } \right)\widetilde{f}
  \right)\dfrac{\lambda -\mu }{4}\left(-\dfrac{4\lambda \mu }{(\lambda
      -\mu )^2}f+\dfrac{\lambda +\mu }{\lambda -\mu }\widetilde{f}
  \right)
  \\[0.7em]
  =&-\dfrac{\lambda \mu }{\lambda -\mu
  }\left(\widetilde{f}-\dfrac{\lambda +\mu }{\lambda -\mu }f \right)^2
  + \dfrac{\lambda -\mu }{4}\left(-\dfrac{4\lambda \mu }{(\lambda -\mu
      )^2}f+\dfrac{\lambda +\mu }{\lambda -\mu }\widetilde{f} \right)^2\\[0.5em]
  &+ k\dfrac{\lambda \mu }{\lambda -\mu
  }f\left(\widetilde{f}-\dfrac{\lambda +\mu }{\lambda -\mu }f
  \right)-\ell \dfrac{\lambda -\mu
  }{4}\widetilde{f}\left(-\dfrac{4\lambda \mu }{(\lambda -\mu
      )^2}f+\dfrac{\lambda +\mu }{\lambda -\mu } \widetilde{f}\right)\\[0.7em]
  =&
  -\dfrac{\lambda \mu }{\lambda -\mu
  }\left(\widetilde{f}-\dfrac{\lambda +\mu }{\lambda -\mu }f \right)^2
  + \dfrac{1}{4(\lambda -\mu )}\left( (\lambda +\mu
    )\widetilde{f}-\dfrac{4\lambda \mu }{\lambda -\mu }f\right)^2\\[0.5em]
  &+k\dfrac{\lambda \mu }{\lambda -\mu
  }f\left(\widetilde{f}-\dfrac{\lambda +\mu }{\lambda -\mu }f
  \right)- \dfrac{\ell}{4}\widetilde{f}\left((\lambda +\mu ) \widetilde f-\dfrac{4\lambda \mu }{\lambda -\mu
      }f\right)\,.
\end{split}
\end{equation*}
Here
$$
\det \begin{pmatrix}-\dfrac{\lambda +\mu }{\lambda -\mu } & 1\\
  -\dfrac{4\lambda \mu }{\lambda -\mu } & \lambda +\mu \end{pmatrix}
=-\dfrac{(\lambda +\mu )^2}{\lambda -\mu }+\dfrac{4\lambda \mu }{\lambda
-\mu }=-(\lambda -\mu )\ne 0\,,
$$
so the linear forms $\widetilde{f}-\dfrac{\lambda +\mu }{\lambda -\mu
}f$ and $(\lambda +\mu )\widetilde{f}-\dfrac{4\lambda \mu }{\lambda
  -\mu }f$ are linearly independent. As in the cases $++$, $--$ we
conclude that (\ref{5.imfi2}) and (\ref{5.imfi1}) hold when $|k|,\,
|\ell|\ll 1$.

\par\bigskip
We proceed to extend the estimate (\ref{5.imfi1}) to the full range $k,\ell \in [-1,1]$ in all three cases. To do this, we express the imaginary part of the phase $\phi_2$ in terms of the suitable real variables $s_\pm$, see (\ref{1.fid4}) for the parametrization of the corresponding contours in terms of these variables.
In what follows, we focus on the case ++, the treatment of the other two cases is similar. Using the parametrization (\ref{1.fid4}), Identity (\ref{3.imfi2}) becomes

\begin{equation}
\begin{aligned}\label{1.imfi2}
\nu (\Im \phi _2) =&
  -\left((k+\dfrac{\lambda -\mu }{\lambda +\mu
  })f-\dfrac{\lambda -\mu }{\lambda +\mu }\widetilde{f} \right)
\dfrac{\lambda \mu }{\lambda -\mu }g-\left(-\dfrac{4\lambda \mu
  }{\lambda ^2-\mu ^2}f+(\ell - \dfrac{\lambda -\mu }{\lambda +\mu
  })\widetilde{f} \right)\dfrac{\lambda -\mu }{4}\widetilde{g}\\
=&-\left((k+\dfrac{\lambda -\mu }{\lambda +\mu
  })s_--\dfrac{\lambda -\mu }{\lambda +\mu }
  (\widetilde s_++\dfrac{\lambda +\mu }{\lambda -\mu }s_+)
\right)
\dfrac{\lambda \mu }{\lambda -\mu }s_+\\
&-\left(-\dfrac{4\lambda \mu
   }{\lambda ^2-\mu ^2}s_-+(\ell - \dfrac{\lambda -\mu }{\lambda +\mu
   })
   (\widetilde s_++\dfrac{\lambda +\mu }{\lambda -\mu }s_+)
 \right)\dfrac{\lambda -\mu }{4}
 (\widetilde s_-+\dfrac{\lambda +\mu }{\lambda -\mu }s_-)
 \\
 =&
 -(ks_--s_+)\dfrac{\lambda \mu }{\lambda -\mu }s_+
 \\
& -\left( -\dfrac{4\lambda \mu
   }{\lambda^2 -\mu^2 }s_-
   +(\ell -\dfrac{\lambda -\mu }{\lambda +\mu })s_-
   +(\ell -\dfrac{\lambda -\mu }{\lambda +\mu })\dfrac{\lambda +\mu
   }{\lambda -\mu }s_+
 \right)\dfrac{\lambda -\mu }{4}\left(s_++\dfrac{\lambda +\mu }{\lambda
     -\mu }\, s_- \right)
\\
 = &
 (s_+ -ks_-)\dfrac{\lambda \mu }{\lambda -\mu }s_+
 \\
 & -\left(
 \ell s_- -\dfrac{4\lambda \mu +(\lambda -\mu )^2
  }{\lambda^2 -\mu^2 }s_-
   +(\ell \dfrac{\lambda +\mu }{\lambda -\mu }-1)s_+
 \right)
 \dfrac{\lambda -\mu }{4}(s_++\dfrac{\lambda +\mu }{\lambda -\mu }s_-)\\
= & (s_+-ks_-)\dfrac{\lambda \mu }{\lambda -\mu }s_+\\
 &-\left(\ell (\lambda -\mu )s_--(\lambda +\mu )s_-+\ell (\lambda +\mu
   )s_+-(\lambda -\mu )s_+ \right)\dfrac{1}{4}(s_++\dfrac{\lambda +\mu
 }{\lambda -\mu }s_-)\\
= & (s_+-ks_-)\dfrac{\lambda \mu }{\lambda -\mu }s_+\\
& +\left((\lambda +\mu -\ell(\lambda -\mu ))s_-+(\lambda -\mu
   -\ell(\lambda +\mu ))s_+ \right)
 \dfrac{1}{4}(s_++\dfrac{\lambda +\mu }{\lambda -\mu }s_-)\\
 = & A s_+^2+B s_-^2+2C s_+s_-\,,\nonumber
\end{aligned}
\end{equation}

\noindent
where
\begin{multline*}
A=\dfrac{\lambda \mu }{\lambda -\mu }+\dfrac{1}{4}(\lambda -\mu
-\ell(\lambda +\mu )) =\dfrac{\lambda \mu +\dfrac{1}{4}(\lambda -\mu
  )^2}{\lambda -\mu }-\dfrac{\ell}{4}(\lambda +\mu )=\dfrac{\lambda +\mu }{4}(\dfrac{\lambda
  +\mu }{\lambda -\mu }-\ell )>0\,,
\end{multline*}
$$
B=(\lambda +\mu -\ell (\lambda -\mu ))\dfrac{1}{4}\dfrac{\lambda +\mu
}{\lambda -\mu }=A\,,
$$
and
$$
2C=(\lambda -\mu -\ell(\lambda +\mu ))\dfrac{1}{4}\dfrac{\lambda +\mu
}{\lambda -\mu }+(\lambda +\mu -\ell (\lambda -\mu
))\dfrac{1}{4}-\dfrac{k\lambda \mu }{\lambda -\mu }.
$$

\par\medskip
Recall that $k, \ell \in ]-1, 1[$. Fix such a $k \in ]-1, 1[$ and and view $A$, $B$, and $C$ as real affine functions of $\ell\in [-1,1]$, where $A=B>0$. The
quadratic form $As_+^2+Bs_-^2+2Cs_+s_-$ is positive definite for a
given value of $\ell$ iff $|C|<A$. $\big(|C|-A\big)$  is a convex function of
$\ell$, so we get $|C|<A$ for all $\ell\in [-1,1]$ if this holds at
the end points $\ell=\pm 1$. We have
$$
A=\begin{cases}
\dfrac{\mu }{2}\, \dfrac{\lambda +\mu }{\lambda -\mu }\,,\quad
\mathrm{if}\quad  \ell=1
  \\[15pt]
  \dfrac{\lambda  }{2}\, \dfrac{\lambda +\mu }{\lambda -\mu }\,,\quad
\mathrm{if}\quad  \ell =-1
\end{cases}.
$$
\par\noindent
For $\ell =1$, we have
\begin{equation*}
\begin{split}
2C &=-\dfrac{\mu }{2}\, \dfrac{\lambda +\mu }{\lambda -\mu }+\dfrac{\mu
}{2}-\dfrac{k\lambda \mu }{\lambda -\mu }=\dfrac{\mu
}{2}(1-\dfrac{\lambda +\mu }{\lambda -\mu })-\dfrac{k\lambda \mu }{\lambda
  -\mu }\\
& =\dfrac{\mu }{2}\, \dfrac{(-2\mu )}{\lambda -\mu }-\dfrac{k\lambda \mu
}{\lambda -\mu }=-\dfrac{\mu ^2+k\lambda \mu }{\lambda -\mu }\,,
\end{split}
\end{equation*}
hence
$$
2|C|<\dfrac{\mu
^2+\lambda \mu }{\lambda -\mu }=\mu \, \dfrac{\lambda +\mu }{\lambda
-\mu }=2A,\qquad |C|<A.
$$

\par\noindent
For $\ell =-1$, we have
$$
2C=\dfrac{\lambda }{2}\, \dfrac{\lambda +\mu }{\lambda -\mu
}+\dfrac{\lambda }{2}-\dfrac{k\lambda \mu }{\lambda -\mu } =\dfrac{\lambda
}{2}(\dfrac{\lambda +\mu }{\lambda -\mu }+1)-\dfrac{k\lambda \mu
}{\lambda -\mu }=\dfrac{\lambda ^2-k\lambda \mu }{\lambda -\mu }\, ,
$$
whence
$$
2|C|<\dfrac{\lambda ^2+\lambda \mu }{\lambda -\mu }=
\dfrac{\lambda +\mu }{\lambda -\mu }\, \lambda =2A.
$$

\par\noindent
We conclude that $|C|<A$ when $\ell = 1,-1$ and hence by convexity for $-1\le
\ell\le 1$. It follows that $As_+^2+Bs_-^2+2Cs_+s_-$ is postive
definite and that
$$
\nu (\Im \phi _2)\asymp |\omega |^2+|\widetilde{\omega }|^2\hbox{ on
}\Gamma (0)\,,
$$
and we conclude that (\ref{4.imfi1}) holds uniformly for $0\le \theta \le 1$.

\end{appendices}

\printbibliography

\end{document}